\documentclass[12pt,reqno]{amsart}
\usepackage[a4paper,margin=30mm]{geometry}
\usepackage{amsmath,amssymb,amsthm,mathtools}
\usepackage{amsfonts}
\usepackage{amsmath,amssymb}
\usepackage{latexsym,mathrsfs}
\usepackage{tikz}
\definecolor{FigureBlue}{HTML}{204E9C}
\definecolor{FigureRed}{HTML}{C03A2C}
\usepackage{pgfplots}
\pgfplotsset{compat=1.18}
\usepackage{flafter}
\usepackage{array,booktabs}
\usepackage[T1]{fontenc}
\usepackage{lmodern}
\usepackage{cite}
\usepackage[colorlinks=true,citecolor=blue,linkcolor=blue,urlcolor=blue]{hyperref}
\newtheorem{theorem}{Theorem}[section]
\newtheorem{lemma}[theorem]{Lemma}
\newtheorem{proposition}[theorem]{Proposition}

\theoremstyle{definition}
\newtheorem{definition}[theorem]{Definition}
\newtheorem{example}[theorem]{Example}
\newtheorem{remark}[theorem]{Remark}
\numberwithin{equation}{section}
\newcommand{\HH}{\mathscr H}
\newcommand{\PP}{\mathscr P}
\newcommand{\R}{\mathbb R}
\newcommand{\N}{\mathbb N}
\newcommand{\E}{\mathbb E}
\newcommand{\K}{\mathcal K}
\newcommand{\Rad}{\mathcal R}
\newcommand{\CC}{\mathcal C}
\newcommand{\Dim}{\operatorname{Dim}}
\newcommand{\Del}{\Delta}
\newcommand{\rhoop}{\operatorname{spr}}
\newcommand{\dimH}{\dim_{\mathrm H}}
\newcommand{\dimP}{\dim_{\mathrm P}}

\newcommand{\diam}{\operatorname{diam}}
\newcommand{\dist}{\operatorname{dist}}
\newcommand{\supp}{\operatorname{supp}}
\newcommand{\Var}{\operatorname{Var}}
\newcommand{\Cov}{\operatorname{Cov}}
\title{Critical Measures, Measurability and Spectra in Multifractal Analysis}

\author{ Imen Bhouri} \address{Analysis, Probability and
Fractals Laboratory LR18ES17, Department of Mathematics, Faculty of Sciences
 of Monastir, University of Monastir, 5000 Monastir, Tunisia.} 
\email{bhouri.imen@gmail.com}

 \author{ Bilel Selmi} \address{Analysis, Probability and
Fractals Laboratory LR18ES17, Department of Mathematics, Faculty of Sciences
 of Monastir, University of Monastir, 5000 Monastir, Tunisia.} 
\email{bilel.selmi@fsm.rnu.tn}

\begin{document}
\maketitle
\begin{abstract}
Equality of the critical exponents of Olsen's multifractal Hausdorff and
packing measures does not imply that the critical measures are positive,
finite or comparable. Under weakened separation, we show that the critical
Hausdorff measure can vanish even under the strong open set condition and that
the original symbolic pressure can give wrong thresholds or spectra; merging
identical parallel edges repairs the formalism. Under strong separation, the
critical Hausdorff and packing measures of graph-directed self-conformal
systems are proportional for every real $q$. Without a doubling hypothesis,
the multifractal Hausdorff measure and dimension function are of Baire class~2
and the packing dimension is analytically measurable. For Sierpinski sponges
under Olsen's digit-gap condition, the Legendre transform of the packing
dimension function is the finite-scale ball-counting spectrum, although the
fine packing spectrum may differ.
\end{abstract}

\tableofcontents

\section*{Introduction}

Multifractal analysis describes how a measure $\mu$ on $\mathbb R^d$
distributes its mass across scales. For $\alpha\ge 0$, the level set
$$
E_\mu(\alpha)=\Big\{x\in\operatorname{supp}\mu:\
\lim_{r\to 0}\frac{\log\mu(B(x,r))}{\log r}=\alpha\Big\}
$$
consists of the points at which $\mu$ has local dimension $\alpha$.
The Hausdorff and packing dimensions of these sets define the two
corresponding multifractal spectra. To study these spectra, Olsen
\cite{OlsenFormalism} introduced multifractal Hausdorff and packing
measures, denoted by $\mathscr H^{q,t}_\mu$ and $\mathscr P^{q,t}_\mu$,
respectively. These constructions are based on coverings and packings
by centered balls, weighted by $\mu(B(x,r))^q(2r)^t$. Their critical
exponents, $b_\mu(q)$ and $B_\mu(q)$, define the associated multifractal
dimension functions. Their critical
exponents $b_\mu(q)$ and $B_\mu(q)$ define the multifractal dimension
functions. At the critical exponent, however, the measures themselves may be
zero or infinite: equality $b_\mu(q)=B_\mu(q)$ does not imply that the
critical measures are positive and finite, and they need not even be
comparable. Understanding when positivity,
finiteness and comparability hold is a central part of the multifractal
formalism.

These questions arise naturally for graph-directed self-conformal measures.
Under strong separation, Cole \cite[Sections~6.4--6.5]{Cole} proved that the
critical measures of finite strongly connected systems are positive and
finite. He asked whether this persists under the strong open set condition
(SOSC) or the weak separation condition (WSC) (Question~1), whether the
spectra remain the Legendre transform of the original symbolic pressure
(Question~3), and whether the critical Hausdorff and packing measures are
proportional (Question~4). Olsen's work on self-affine Sierpinski sponges
\cite{Olsen1998} raises analogous questions, together with the meaning of the
Legendre transform of the packing dimension function.

We show that the first two questions have no unrestricted affirmative answer.
For a biased dyadic Bernoulli measure satisfying SOSC, the critical Hausdorff
measure vanishes for every $q<0$, while the critical packing measure is
positive and finite on the corresponding level set (Theorem~\ref{work84:thm:sosc}). Under WSC,
the original symbolic pressure can give wrong dimension thresholds
(Example~\ref{work84:ex:cantor}) and a wrong spectrum (Example~\ref{work84:ex:distinct}). The source of the
difficulty is that, with overlaps, different presentations of the same
measure give different symbolic pressures. Merging identical parallel edges
preserves the projected measure but changes the pressure: the original
pressure is strictly larger for $q<1$ and strictly smaller for $q>1$ whenever
some class of identical edges has more than one edge (Proposition~\ref{work84:prop:order}). When
the merged branches are strongly separated, we obtain positivity, finiteness
and the spectrum formula for every real $q$ (Theorems~\ref{work84:thm:critical} and~\ref{work84:thm:spectrum}). The same
conclusions hold for multinomial measures on $[0,1]$ with touching interval
branches, provided the first and last branch probabilities are equal
(Theorem~\ref{work84:thm:balanced}). In the opposite direction, we prove that under strong
separation the critical Hausdorff and packing measures are proportional for
every real $q$ and every ambient dimension, with one constant common to all
vertices (Theorem~\ref{work85:thm:main}), which answers Cole's Question~4. The proof combines
an annular estimate with an exact transformation law for the critical
measures and an ergodicity argument.

A second issue concerns the descriptive regularity of multifractal
measure and dimension functions. Olsen \cite{OlsenMeasurability}
proved analytic measurability of the multifractal Hausdorff measure
as a function of the compact set, the measure and the parameter
$q$. He also established that the Hausdorff dimension function is
of Baire class~2 when $q\leq 0$ or when the measure is doubling.
He left open the question of whether this Baire-class property
holds throughout the full parameter domain (Question~3.9), as well
as the measurability of the packing dimension with respect to the
$\sigma$-algebra generated by analytic sets (Question~4.11).
Furthermore, he conjectured that the multifractal Hausdorff measure
is not, in general, Borel measurable (Conjecture~3.6), and formulated
a related conjecture for centered Hausdorff measures of affine
sections of closed sets (Conjecture~5.2).

We resolve these questions without imposing any doubling
assumption. Working on the space of nonempty compact subsets of
$\mathbb R^d$, endowed with the Hausdorff metric, and on the space
of positive Radon measures, endowed with the vague topology, we
prove that, for each fixed $t\in\mathbb R$, the map
$
(K,\mu,q)\longmapsto\mathscr H^{q,t}_\mu(K)
$
is of Baire class~2. The multifractal Hausdorff dimension function
also belongs to Baire class~2 (Theorems~\ref{work89:thm:H} and~\ref{work89:thm:dimH}). In addition,
the multifractal packing dimension is analytically measurable
(Theorem~\ref{work89:thm:dimP}), while the centered Hausdorff measure of affine
sections of closed sets is Borel measurable (Theorem~\ref{work89:thm:sections}).
Consequently, Questions~3.9 and~4.11 receive affirmative answers,
whereas Conjectures~3.6 and~5.2 are disproved.

Finally, we investigate deterministic Sierpinski sponges in the
light of the questions and conjectures raised by Olsen
\cite{Olsen1998}. A central distinction in this setting is that
between the finite-scale ball-counting spectrum and the fine
spectrum defined through exact local-dimension level sets.
Under Olsen's digit-gap separation condition, we prove that the
Legendre transform of the packing dimension function coincides
with the finite-scale ball-counting spectrum (Theorem~\ref{work90:thm:coarse}).
We also characterize the behaviour of the critical measures:
when their critical exponents coincide, both measures are positive
and finite and are proportional on the attractor; when the
exponents differ, both measures are infinite
(Theorems~\ref{work90:thm:critical} and~\ref{work90:thm:proportional}). Nevertheless, the fine packing spectrum
need not coincide with this Legendre transform, even under the
digit-gap condition (Example~\ref{work90:ex:packing}). Moreover, when the separation
condition is not imposed, we construct three-dimensional examples
with nonempty local-dimension level sets outside the ranges
predicted by the corresponding spectrum formulas (Theorem~\ref{work90:thm:noII}).

The paper is organized as follows. Section~1 treats critical measures and
symbolic pressure under weakened separation. Section~2 proves proportionality
under strong separation. Section~3 develops the measurability results without
doubling. Section~4 studies fine spectra, ball counting and critical measures
for Sierpinski sponges. Notation is local to each section; $\mathcal M(X)$
denotes the Borel probability measures on $X$, and all constructions use
closed Euclidean balls. The separation hypotheses are imposed only where
stated, and none restricts the full Radon-measure setting of Section~3.

\section{Critical multifractal measures and pressure under weaker separation}\label{paper:work84}

This section gives negative answers to the unrestricted extensions in Questions 1 and 3 of Cole's thesis. For a biased dyadic Bernoulli measure satisfying the strong open set condition (SOSC), the critical centered multifractal Hausdorff measure vanishes for every $q<0$, while the critical packing measure is positive and finite on the local-dimension level set with exponent $-\beta'(q)$, where $\beta$ is the original symbolic pressure. Thus the critical Hausdorff positivity assertion in Question 1 fails under SOSC. Under the weak separation condition (WSC), a system with three distinct maps violates the spectrum formula at an interior point of the range of the negative derivative of its original symbolic pressure. For a strongly separated quotient formed by merging identical parallel edges and summing their probabilities, we derive the critical-measure and level-set formulas using established separated-system methods and compare its pressure with the original symbolic pressure.

For multinomial measures on $[0,1]$ with positive weights and equal first and last branch probabilities, we also prove positivity and finiteness of both critical measures and the level-set formula for every real $q$, although adjacent cylinders meet.

\subsection{Cole's questions and the pressure convention}\label{work84:part:1}
Cole \cite[Section~6.5, pp.~70--71]{Cole} asks in Question~1 whether the dimension-threshold identities and positivity and finiteness of critical measures established under strong separation persist under SOSC or WSC. In Question~3, he asks whether the Hausdorff and packing spectra obtained under SOSC still equal the Legendre transform of the original symbolic pressure under weaker separation. The SOSC counterexample in Section~\ref{work84:sec:sosc} has zero critical Hausdorff measure for $q<0$, although its dimension thresholds still equal the original pressure by Proposition~\ref{work84:prop:dyadicdimensions}.

For each $q\in\R$, Cole's pressure function is defined as the unique $t\in\R$ satisfying $P(q\phi+t\psi)=0$, where $P$ denotes topological pressure and $\phi$ and $\psi$ are the logarithms of the assigned edge probability and derivative norm, respectively. For similarities, this is the equation $\rhoop M_{\mathrm{raw}}(q,t)=1$ in Section~\ref{work84:sec:comparison}. For a class $a$ of identical parallel edges with probabilities $p_e$, merging preserves the projected measures but replaces the probability factor $\sum_{e\in a}p_e^q$ by $(\sum_{e\in a}p_e)^q$. Section~\ref{work84:sec:comparison} compares the resulting pressure roots. Example~\ref{work84:ex:distinct} shows that distinct first-level maps can also violate the spectrum formula, at an interior point of the range of $-\beta_{\mathrm{raw}}'$.

The critical-measure and spectrum formulas for the merged system assume strong separation between distinct merged branches. They use the separated-system arguments in \cite[Lemmas~6.19--6.22 and Theorem~6.24]{Cole}. The original system may contain repeated symbols, but partial overlaps between distinct merged branches are excluded. Section~\ref{work84:sec:balanced} treats touching interval branches when the first and last branch probabilities are equal.

Lau and Ngai \cite{LN} introduced WSC for similarities. Under WSC, Feng and Lau \cite[Theorem~1.2]{FL} prove the Hausdorff multifractal formalism for a self-similar measure restricted to a suitable open ball of positive measure throughout its attainable local-dimension interval, together with a global formalism on a subinterval. For a self-conformal measure without any separation assumption, Feng \cite[Theorem~1.1]{Feng} proves the Hausdorff formalism at local dimension $\alpha=\tau'(q)$ for every $q\ge1$ at which its $L^q$-spectrum $\tau$ is differentiable. Xie \cite{Xie} derives $L^q$-spectra for graph-directed self-similar measures for $q\ge0$ under the essentially finite type condition and additional regularity and renewal hypotheses. These results concern spectra defined from the measures, rather than an unchanged symbolic pressure; none is a premise of the proofs below. Section~\ref{work84:sec:remaining} specifies the remaining questions.

\subsection{Merged graph and multifractal measures}\label{work84:part:2}\label{work84:sec:setup}
Let $V$ and $E$ be the finite vertex and edge sets of a strongly connected directed graph. Each edge $e\in E$ has initial vertex $i(e)$ and terminal vertex $t(e)$, a contracting similarity $S_e:\R^d\to\R^d$ with ratio $r_e\in(0,1)$, and a probability $p_e>0$. Assume that $\sum_{e\in E:i(e)=u}p_e=1$ for every $u\in V$. The nonempty compact sets $K_u$ and Borel probability measures $\mu_u\in\mathcal M(\R^d)$ are defined, for $u\in V$, by
\[
 K_u=\bigcup_{e\in E:i(e)=u}S_e(K_{t(e)})
\]
and
\[
 \mu_u=\sum_{e\in E:i(e)=u}p_e(S_e)_*\mu_{t(e)}.
\]
Here $B(x,r)$ denotes a closed Euclidean ball. Choose $R>\max_{e\in E}\frac{|S_e(0)|}{1-r_e}$. Then $S_e(B(0,R))\subset B(0,R)$ for every $e\in E$. Existence and uniqueness follow by contraction in the maximum Hausdorff metric and, for probabilities on this ball, in the maximum Wasserstein metric. Both contraction factors are at most $\max_{e\in E}r_e<1$.

Two edges are identified if their initial vertices, terminal vertices and similarities are equal. Let $\mathcal A$ be the set of resulting classes. For $a\in\mathcal A$ and $e\in a$, define $S_a=S_e$, $r_a=r_e$, $i(a)=i(e)$ and $t(a)=t(e)$, and put
\[
 P_a=\sum_{e\in a}p_e.
\]
Grouping equal terms leaves the compact sets unchanged and gives
\begin{equation}\label{work84:eq:merged}
 \mu_u=\sum_{a\in\mathcal A:i(a)=u}P_a(S_a)_*\mu_{t(a)}.
\end{equation}
For every $u\in V$, $\sum_{a\in\mathcal A:i(a)=u}P_a=1$.

A finite or infinite path is called admissible if consecutive edges $a_j,a_{j+1}$ satisfy $t(a_j)=i(a_{j+1})$. For a finite admissible path $w=a_1\cdots a_n$ with $n\ge1$, define $r_w=\prod_{j=1}^n r_{a_j}$, $P_w=\prod_{j=1}^n {P}_{a_j}$, $S_w=S_{a_1}\circ\cdots\circ S_{a_n}$ and $K_w=S_w(K_{t(a_n)})$. The empty path at $u$ has $r_w=P_w=1$, $S_w=\operatorname{id}$ and $K_w=K_u$. Let $\Sigma_u$ be the compact space of infinite admissible paths starting at $u$, with the product topology. For $\omega\in\Sigma_u$ and $n\ge0$, write $\omega|n$ for its first $n$ edges. The coding map $\pi_u:\Sigma_u\to K_u$ is defined by
\[
 \{\pi_u(\omega)\}=\bigcap_{n=1}^{\infty}K_{\omega|n}.
\]
The cylinders in this intersection are nested and satisfy
\[
 \operatorname{diam}K_{\omega|n}
 \le\left(\max_{a\in\mathcal A}r_a\right)^n
       \max_{v\in V}\operatorname{diam}K_v.
\]
Thus $\pi_u$ is well defined and continuous. For $x\in K_u$, applying the compact-set equation successively gives $\omega\in\Sigma_u$ with $x\in K_{\omega|n}$ for every $n\ge1$. Hence $\pi_u(\omega)=x$, so $\pi_u$ is onto.

For each $u\in V$, let $\widetilde\mu_u\in\mathcal M(\Sigma_u)$ be determined, for every admissible $w=a_1\cdots a_n$ starting at $u$, by
\[
 \widetilde\mu_u(\{\omega\in\Sigma_u:\omega|n=w\})=P_w.
\]
These values are consistent because $\sum_{a\in\mathcal A:i(a)=t(a_n)}P_{wa}=P_w$, and the outgoing probabilities at $u$ sum to $1$. For $a\in\mathcal A$ with $i(a)=u$ and $\eta\in\Sigma_{t(a)}$, the coding maps satisfy $\pi_u(a\eta)=S_a(\pi_{t(a)}(\eta))$. Conditioning on the first edge therefore gives, for every Borel set $A\subset\R^d$,
\[
 \widetilde\mu_u(\pi_u^{-1}(A))
 =\sum_{a\in\mathcal A:i(a)=u}P_a\,
   \widetilde\mu_{t(a)}\bigl(\pi_{t(a)}^{-1}(S_a^{-1}(A))\bigr).
\]
Hence the pushforward measures satisfy \eqref{work84:eq:merged}, and uniqueness gives $\mu_u=(\pi_u)_*\widetilde\mu_u$. The symbolic cylinders form a basis of $\Sigma_u$ and have positive mass, so $\operatorname{supp}\widetilde\mu_u=\Sigma_u$. Since $\pi_u$ is continuous and onto, $\operatorname{supp}\mu_u=K_u$.

For the merged-system results below, assume that $\operatorname{diam}K_u>0$ for every $u\in V$. For distinct $a,b\in\mathcal A$ with $i(a)=i(b)$, also assume that
\begin{equation}\label{work84:eq:separation}
 \operatorname{dist}\bigl(S_a(K_{t(a)}),S_b(K_{t(b)})\bigr)>0.
\end{equation}
Thus the merged system satisfies strong separation on its supports. For distinct $\omega,\eta\in\Sigma_u$, let $z$ be their longest common prefix and $a,b$ their next edges. By \eqref{work84:eq:separation},
\[
 |\pi_u(\omega)-\pi_u(\eta)|
 \ge r_z\,\operatorname{dist}\bigl(S_a(K_{t(a)}),S_b(K_{t(b)})\bigr)>0.
\]
Hence $\pi_u$ is one-to-one. For every admissible $w=a_1\cdots a_n$ starting at $u$,
\[
 \pi_u^{-1}(K_w)=\{\omega\in\Sigma_u:\omega|n=w\},
 \qquad \mu_u(K_w)=P_w.
\]
At least one vertex has two outgoing merged edges, since otherwise strong connectivity and contraction would make every $K_u$ a singleton.

We use the centered constructions in \cite[Definition~4.9]{Cole}, with $r\le\delta$ in place of $2r\le\delta$. These definitions do not require separation.
\begin{definition}\label{work84:def:measures}
Let $\mu\in\mathcal M(\R^d)$ and put $K=\operatorname{supp}\mu$. For $F\subset K$ and $\delta>0$, a family of closed Euclidean balls $(B(x_j,r_j))_{j\in J}$, indexed by a finite or countable set $J$, is called a \emph{centered $\delta$-cover} of $F$ if $x_j\in F$, $0<r_j\le\delta$ for every $j\in J$, and $F\subset\bigcup_{j\in J}B(x_j,r_j)$. With the same center and radius conditions, it is called a \emph{centered $\delta$-packing} of $F$ if the balls are pairwise disjoint.
For $q,t\in\R$, the covering and packing contents are defined by
\[
 \overline{\mathscr{H}}_{\mu,\delta}^{q,t}(F)=\inf\sum_{j\in J}\mu(B(x_j,r_j))^q(2r_j)^t
\]
and
\[
 \overline{\mathscr{P}}_{\mu,\delta}^{q,t}(F)=\sup\sum_{j\in J}\mu(B(x_j,r_j))^q(2r_j)^t,
\]
where the infimum and supremum are over centered $\delta$-covers and packings of $F$, respectively. Both values at $\varnothing$ are $0$. The limits as $\delta\to0$ exist in $[0,\infty]$ by monotonicity. Define the premeasures by
\[
 \overline{\HH}_\mu^{q,t}(E)=
 \lim_{\delta\downarrow0}\overline{\HH}_{\mu,\delta}^{q,t}(E)
\]
and
\[
 \overline{\PP}_\mu^{q,t}(E)=
 \lim_{\delta\downarrow0}\overline{\PP}_{\mu,\delta}^{q,t}(E).
\]
For $E\subset K$, the \emph{multifractal centered Hausdorff measure} and \emph{multifractal packing measure} are defined by
\begin{equation}\label{work90:eq:H}
 \HH_\mu^{q,t}(E)=\sup_{F\subset E}\overline{\HH}_\mu^{q,t}(F)
\end{equation}
and
\begin{equation}\label{work90:eq:P}
 \PP_\mu^{q,t}(E)=
 \inf_{E\subset\bigcup_{j=1}^{\infty}E_j}
       \sum_{j=1}^{\infty}\overline{\PP}_\mu^{q,t}(E_j),
\end{equation}
It follows from \cite[Proposition~4.10]{Cole} that $\HH_\mu^{q,t}$ and $\PP_\mu^{q,t}$ are metric outer measures on $K$; their restrictions to its Borel subsets are measures. For $q\in\R$, the critical exponents are defined by
\[
 b_{\mu}(q)=\inf\{t\in\R:\HH_{\mu}^{q,t}(K)=0\}
\]
and
\[
 B_{\mu}(q)=\inf\{t\in\R:\PP_{\mu}^{q,t}(K)=0\}.
\]
These infima are taken in $[-\infty,\infty]$, with $\inf\varnothing=+\infty$.
\end{definition}
For the graph-directed measures, take $\mu=\mu_u$ and $K=K_u$. For $\alpha\in\R$, the exact local-dimension level set is defined by
\[
 E_u(\alpha)=\left\{x\in K_u:\lim_{r\to0}
      \frac{\log\mu_u(B(x,r))}{\log r}=\alpha\right\}.
\]
If $n\ge1$ and $2^{-(n+1)}\le r\le2^{-n}$, monotonicity gives that
\[
 \frac{-\log\mu_u(B(x,2^{-n}))}{(n+1)\log2}
 \le \frac{\log\mu_u(B(x,r))}{\log r}
 \le \frac{-\log\mu_u(B(x,2^{-(n+1)}))}{n\log2}.
\]
Consequently,
\[
 E_u(\alpha)=\left\{x\in K_u:\lim_{n\to\infty}
      \frac{\log\mu_u(B(x,2^{-n}))}{-n\log2}=\alpha\right\}.
\]
For each $r>0$, the map $x\mapsto\mu_u(B(x,r))$ is upper semicontinuous.
The dyadic representation therefore shows that $E_u(\alpha)$ is Borel.
In a one-vertex system, write $E(\alpha)=E_u(\alpha)$.
Hausdorff and packing dimensions below are the usual Euclidean dimensions.

\subsection{Pressure and estimates for balls}\label{work84:part:3}\label{work84:sec:pressure}
For $q,t\in\R$, define the nonnegative matrix
\[
 M(q,t)_{uv}=\sum_{\substack{a\in\mathcal A\\ i(a)=u,\ t(a)=v}}P_a^q r_a^t,
\]
and write $\lambda(q,t)=\rhoop M(q,t)$ for its spectral radius. The matrix is irreducible because the graph is strongly connected. Put $r_- =\min_{a\in\mathcal A}r_a$ and $r_+=\max_{a\in\mathcal A}r_a$. For $s>0$, one has
\[
 r_-^sM(q,t)\le M(q,t+s)\le r_+^sM(q,t)
 \quad\text{and}\quad
 r_-^s\lambda(q,t)\le\lambda(q,t+s)\le r_+^s\lambda(q,t).
\]
Since $0<r_-\le r_+<1$ and $\lambda(q,t)>0$, the function $t\mapsto\lambda(q,t)$ is strictly decreasing, with limits $0$ as $t\to\infty$ and $\infty$ as $t\to-\infty$. By continuity, there is a unique $\beta(q)\in\R$ satisfying
\begin{equation}\label{work84:eq:root}
 \rhoop M(q,\beta(q))=1.
\end{equation}
It follows from Perron--Frobenius theory that $\lambda(q,t)$ is an algebraically simple eigenvalue. Since the entries of $M$ are real analytic, so is $\lambda$. At each $(q,t)$ choose positive left and right eigenvectors $l,h$, normalized by $l^{\mathsf T}h=1$. Differentiating the eigenvalue equation gives
\[
 \partial_t\lambda(q,t)
 =l^{\mathsf T}(\partial_tM(q,t))h
 =\sum_{a\in\mathcal A}l_{i(a)}P_a^q r_a^t h_{t(a)}\log r_a<0.
\]
The implicit function theorem therefore shows that $\beta$ is real analytic. Also $\beta(1)=0$, since $M(1,0)$ is stochastic.

Fix $q\in\R$ and choose a positive right eigenvector $h$ of $M(q,\beta(q))$ with eigenvalue $1$. For $a\in\mathcal A$, define
\begin{equation}\label{work84:eq:tilt}
 Q_a=P_a^q r_a^{\beta(q)}\frac{h_{t(a)}}{h_{i(a)}}.
\end{equation}
The eigenvector equation gives $\sum_{a\in\mathcal A:i(a)=u}Q_a=1$ for every $u\in V$. Let $\widetilde\nu_{u,q}\in\mathcal M(\Sigma_u)$ be the probability measure determined, for each admissible $w=a_1\cdots a_n$ starting at $u$, by
\[
 \widetilde\nu_{u,q}(\{\omega\in\Sigma_u:\omega|n=w\})
 =\prod_{j=1}^nQ_{a_j}.
\]
Define $\nu_{u,q}=(\pi_u)_*\widetilde\nu_{u,q}$, viewed as a probability measure on $\R^d$ with support $K_u$. Write $t(w)$ for the terminal vertex of $w$, with $t(w)=u$ for the empty path at $u$. Since $\pi_u$ is one-to-one, telescoping the eigenvector factors gives
\begin{equation}\label{work84:eq:cylinder}
 \nu_{u,q}(K_w)=\prod_{j=1}^nQ_{a_j}
 =P_w^q r_w^{\beta(q)}\frac{h_{t(w)}}{h_u}.
\end{equation}
The identity also holds for the empty path. Since $V$ is finite and $h$ is positive, the ratios $h_{t(w)}/h_u$ have positive upper and lower bounds independent of $u,w$.

\begin{lemma}\label{work84:lem:balls}
For each $q\in\R$ there are constants $C_q\ge1$, $D_q\ge1$ and $r_0>0$ such that, for every $u\in V$, $x\in K_u$ and $0<r<r_0$,
\begin{equation}\label{work84:eq:ballcost}
 C_q^{-1}\nu_{u,q}(B(x,r))\le
 \mu_u(B(x,r))^q(2r)^{\beta(q)}\le C_q\nu_{u,q}(B(x,r))
\end{equation}
and
\[
 \nu_{u,q}(B(x,2r))\le D_q\nu_{u,q}(B(x,r)).
\]
The analogous doubling inequality holds for $\mu_u$.
\end{lemma}
\begin{proof}
Let $D=\max_{u\in V}\operatorname{diam}K_u$, and let $\Delta>0$ be the minimum of the distances in \eqref{work84:eq:separation} over all distinct pairs with a common initial vertex. This family is finite and nonempty, and $\Delta\le D$. Choose $r_0>0$ with $2r_0<\min(\Delta,2D)$. Put $p_* =\min_{a\in\mathcal A}P_a>0$ and $Q_* =\min_{a\in\mathcal A}Q_a>0$.

Fix $u\in V$, $x\in K_u$ and $0<r<2r_0$, and let $\omega\in\Sigma_u$ be the unique address of $x$. Write $w^-$ for the prefix obtained by deleting the last edge of a nonempty path $w$. Choose $w,z$ to be the first prefixes of $\omega$ satisfying
\[
 r_w\le r/(2D)<r_{w^-}\quad\text{and}\quad r_z\le r/\Delta<r_{z^-}.
\]
Since $x\in K_w$ and $\operatorname{diam}K_w\le Dr_w\le r/2$, we have $K_w\subset B(x,r)$. If the address of $y\in K_u$ first differs from $\omega$ at position $j\le|z|$, then
\[
 |y-x|\ge\Delta r_{\omega|(j-1)}\ge\Delta r_{z^-}>r.
\]
Consequently
\[
 K_w\subset K_u\cap B(x,r)\subset K_z.
\]
The inequality $\Delta\le D$ implies that $w$ extends $z$. The stopping conditions give
\[
 \frac{r_-\Delta}{2D}\le\frac{r_w}{r_z}\le r_+^{|w|-|z|}\quad\text{and}\quad 
 |w|-|z|\le L:=\left\lceil\frac{\log(r_-\Delta/(2D))}{\log r_+}\right\rceil.
\]
Using the cylinder masses of $\mu_u$ and $\nu_{u,q}$, we obtain
\[
 1\le\frac{\mu_u(B(x,r))}{P_w}\le p_*^{-L}\quad\text{and}\quad 
 1\le\frac{\nu_{u,q}(B(x,r))}{\nu_{u,q}(K_w)}\le Q_*^{-L}.
\]
Also $r_-/(2D)\le r_w/r\le1/(2D)$. It follows from \eqref{work84:eq:cylinder} that
\[
 \frac{\mu_u(B(x,r))^q(2r)^{\beta(q)}}{\nu_{u,q}(K_w)}
 =\left(\frac{\mu_u(B(x,r))}{P_w}\right)^q
  \left(\frac{2r}{r_w}\right)^{\beta(q)}\frac{h_u}{h_{t(w)}}.
\]
All ratios on the right have positive upper and lower bounds independent of $u,x,r$. Their fixed real powers, together with the bound for $\nu_{u,q}(B(x,r))/\nu_{u,q}(K_w)$, prove \eqref{work84:eq:ballcost} for every real $q$.

To prove the doubling inequalities, let $w_1,w_2$ be the prefixes $w$ chosen at radii $r,2r$, and let $z_2$ be the prefix $z$ chosen at radius $2r$. Then $z_2$ is a prefix of $w_2$, which is a prefix of $w_1$, and
\[
 \frac{r_-}{2}\le\frac{r_{w_1}}{r_{w_2}}\le r_+^{|w_1|-|w_2|}\quad\text{and}\quad 
 |w_1|-|w_2|\le L_0:=\left\lceil\frac{\log(r_-/2)}{\log r_+}\right\rceil.
\]
Since $|w_2|-|z_2|\le L$, the cylinder inclusions at the two radii give, for $0<r<r_0$, one has
\[
 \frac{\mu_u(B(x,2r))}{\mu_u(B(x,r))}
 \le\frac{P_{z_2}}{P_{w_1}}\le p_*^{-(L+L_0)}
\]
and
\[
 \frac{\nu_{u,q}(B(x,2r))}{\nu_{u,q}(B(x,r))}
 \le\frac{\nu_{u,q}(K_{z_2})}{\nu_{u,q}(K_{w_1})}
 \le Q_*^{-(L+L_0)}.
\]
\end{proof}

\begin{lemma}\label{work84:lem:regularization}
Let $\mu,\nu\in\mathcal M(\R^d)$, where $K=\operatorname{supp}\mu$ is compact and $\nu(K)=1$. Fix $q,t\in\R$. Suppose that there are $C,D\ge1$ and $r_0>0$ such that, for every $x\in K$ and $0<r<r_0$, we have
\begin{equation}\label{work84:eq:regularizationcost}
 C^{-1}\nu(B(x,r))\le\mu(B(x,r))^q(2r)^t\le C\nu(B(x,r)),
\end{equation}
and $\nu(B(x,2r))\le D\nu(B(x,r))$. Then there are $c>0$ and $A<\infty$ such that, for every $E\subset K$,
\[
 \HH_\mu^{q,t}(E)\ge c\nu^*(E),\qquad
 \PP_\mu^{q,t}(E)\ge c\nu^*(E),
\]
\[
 \HH_\mu^{q,t}(K)\le A\quad\text{and}\quad  \PP_\mu^{q,t}(K)\le A,
\]
where the regularizations are those of Definition~\ref{work84:def:measures}, and $\nu^*$ is the outer measure induced by $\nu$.
\end{lemma}
\begin{proof}
Let $E\subset K$ and $0<\delta<r_0$. Every centered $\delta$-cover $(B(x_j,r_j))_{j\in J}$ of $E$ satisfies
\[
 \sum_{j\in J}\mu(B(x_j,r_j))^q(2r_j)^t
 \ge C^{-1}\sum_{j\in J}\nu(B(x_j,r_j))
 \ge C^{-1}\nu^*(E).
\]
Taking the cover infimum and the radius limit gives
\[
 \HH_\mu^{q,t}(E)\ge\lim_{\delta\to0}\overline{\mathscr{H}}_{\mu,\delta}^{q,t}(E)
 \ge C^{-1}\nu^*(E).
\]

For the Hausdorff upper bound, fix $F\subset K$ and $0<2r<r_0$. Since $F$ is bounded, it has a finite maximal $r$-separated subset $(x_j)_{j\in J}$. Maximality gives
\[
 F\subset\bigcup_{j\in J}B(x_j,2r).
\]
For $y\in\R^d$, put $J_y=\{j\in J:|x_j-y|\le2r\}$. The interiors of the balls $B(x_j,r/2)$ are pairwise disjoint, and
\[
 \bigcup_{j\in J_y}\operatorname{int}B(x_j,r/2)
 \subset B(y,5r/2).
\]
Comparing volumes, we obtain
\[
 |J_y|\operatorname{vol}(B(0,r/2))
 \le\operatorname{vol}(B(0,5r/2))\quad\text{and}\quad  |J_y|\le5^d.
\]
Thus \eqref{work84:eq:regularizationcost} yields
\[
 \begin{aligned}
 \overline{\mathscr{H}}_{\mu,2r}^{q,t}(F)
 &\le\sum_{j\in J}\mu(B(x_j,2r))^q(4r)^t\\
 &\le C\int_K\sum_{j\in J}\mathbf1_{B(x_j,2r)}\,d\nu
 \le5^dC.
 \end{aligned}
\]
Letting $r\to0$ and taking the supremum over $F\subset K$ proves $\HH_\mu^{q,t}(K)\le5^dC$.

For the packing lower bound, fix $\delta>0$ and choose $0<r<\min(\delta,r_0/4)$. A finite maximal $3r$-separated subset $(x_j)_{j\in J}$ of $E$ satisfies
\[
 E\subset\bigcup_{j\in J}B(x_j,3r)\quad\text{and}\quad 
 B(x_i,r)\cap B(x_j,r)=\varnothing\quad\text{for }i\ne j.
\]
Twice applying doubling and then \eqref{work84:eq:regularizationcost}, we obtain
\[
 \begin{aligned}
 \nu^*(E)&\le\sum_{j\in J}\nu(B(x_j,3r))
 \le D^2\sum_{j\in J}\nu(B(x_j,r))\\
 &\le CD^2\sum_{j\in J}\mu(B(x_j,r))^q(2r)^t
 \le CD^2P_{\mu,\delta}^{q,t}(E).
 \end{aligned}
\]
Put $c=C^{-1}D^{-2}$. Letting $\delta\to0$ gives $\lim_{\delta\to0}\overline{\mathscr{P}}_{\mu,\delta}^{q,t}(E)\ge c\nu^*(E)$. For every sequence $(E_j)_{j=1}^{\infty}$ of subsets of $K$ covering $E$,
\[
 \sum_{j=1}^{\infty}\lim_{\delta\to0}\overline{\mathscr{P}}_{\mu,\delta}^{q,t}(E_j)
 \ge c\sum_{j=1}^{\infty}\nu^*(E_j)\ge c\nu^*(E).
\]
Taking the infimum over these covers proves $\PP_\mu^{q,t}(E)\ge c\nu^*(E)$.

Finally, every centered $\delta$-packing $(B(x_j,r_j))_{j\in J}$ of $K$ with $\delta<r_0$ satisfies
\[
 \sum_{j\in J}\mu(B(x_j,r_j))^q(2r_j)^t
 \le C\sum_{j\in J}\nu(B(x_j,r_j))\le C.
\]
Hence
\[
 \PP_\mu^{q,t}(K)\le\lim_{\delta\to0}\overline{\mathscr{P}}_{\mu,\delta}^{q,t}(K)\le C.
\]
One may therefore take $A=5^dC$.
\end{proof}

For $\mu=\mu_u$, $\nu=\nu_{u,q}$ and $t=\beta(q)$, Lemma~\ref{work84:lem:balls} verifies the hypotheses with $C=C_q$ and $D=D_q$. Thus the bounds hold with $c_q=C_q^{-1}D_q^{-2}$ and $A_q=5^dC_q$, uniformly in $u\in V$.

\subsection{Comparison with the original symbolic pressure}\label{work84:part:5}\label{work84:sec:comparison}
The Legendre transform is defined by $\beta^*(\alpha)=\inf_{q\in\R}(q\alpha+\beta(q))$. For $q,t\in\R$, the matrix before merging is defined by
\[
 M_{\mathrm{raw}}(q,t)_{uv}
 =\sum_{\substack{e\in E\\i(e)=u,\ t(e)=v}}p_e^q r_e^t.
\]
It is irreducible and has a unique spectral-radius root $\beta_{\mathrm{raw}}(q)$, by the same ratio bounds used for \eqref{work84:eq:root}. For the similarity potentials $\phi(\omega)=\log p_{\omega_1}$ and $\psi(\omega)=\log r_{\omega_1}$, Cole's pressure convention uses the partition sums of \cite[Section~3.3, equation~(7)]{Cole}. Let $E^{(n)}$ be the set of admissible length-$n$ paths in the original graph, and let $\mathbf1$ be the vector with every entry equal to $1$. The partition sum is
\[
 Z_n(q,t)=\sum_{w\in E^{(n)}}p_w^q r_w^t
 =\mathbf1^{\mathsf T}M_{\mathrm{raw}}(q,t)^n\mathbf1,
\]
where $p_w$ and $r_w$ are the products of the original edge probabilities and ratios. Choose a positive right Perron eigenvector $h$ of $M_{\mathrm{raw}}(q,t)$, and put $h_- =\min_{v\in V}h_v$ and $h_+=\max_{v\in V}h_v$. Applying $M_{\mathrm{raw}}(q,t)^n$ to $h/h_+\le\mathbf1\le h/h_-$ and summing the coordinates gives that
\[
 \frac{\sum_{v\in V}h_v}{h_+}\bigl(\rhoop M_{\mathrm{raw}}(q,t)\bigr)^n
 \le Z_n(q,t)\le
 \frac{\sum_{v\in V}h_v}{h_-}\bigl(\rhoop M_{\mathrm{raw}}(q,t)\bigr)^n.
\]
The prefactors are positive and independent of $n$. Taking logarithms and dividing by $n$ therefore gives
\[
 \lim_{n\to\infty}\frac{\log Z_n(q,t)}{n}
 =\log\rhoop M_{\mathrm{raw}}(q,t).
\]
Thus $\beta_{\mathrm{raw}}(q)$ is the zero of this symbolic pressure, as in \cite[Section~6.2]{Cole}; $\beta(q)$ in \eqref{work84:eq:root} is the corresponding root for the merged presentation.

\begin{proposition}\label{work84:prop:order}
If at least one class $a\in\mathcal A$ has more than one edge, then $\beta_{\mathrm{raw}}(q)>\beta(q)$ for every $q<1$ and $\beta_{\mathrm{raw}}(q)<\beta(q)$ for every $q>1$, while $\beta_{\mathrm{raw}}(1)=\beta(1)=0$. If every class is a singleton, the two pressure functions coincide for all $q\in\R$.
\end{proposition}
\begin{proof}
For $a\in\mathcal A$ and $e\in a$, put $\lambda_e=p_e/P_a$. Then $\sum_{e\in a}\lambda_e=1$ and
\[
 \sum_{e\in a}p_e^q=P_a^q\sum_{e\in a}\lambda_e^q.
\]
If $a$ has more than one edge, each $\lambda_e\in(0,1)$. For $q<1$ we have $\lambda_e^q>\lambda_e$, and hence $\sum_{e\in a}p_e^q>P_a^q$. For $q>1$ both inequalities are reversed. A singleton class gives equality for every $q$. Since all edges in $a$ have the same ratio $r_a$, it follows that, for every $t\in\R$, $M_{\mathrm{raw}}(q,t)\ge M(q,t)$ when $q<1$, and $M_{\mathrm{raw}}(q,t)\le M(q,t)$ when $q>1$. If a non-singleton class exists, at least one entry is strict. Both matrices are irreducible with the same directed support.

If irreducible matrices $A\ge B\ge0$ satisfy $A\ne B$, choose a positive left Perron vector $l$ of $A$ and a positive right Perron vector $h$ of $B$. Then
\[
 (\rhoop A-\rhoop B)l^{\mathsf T}h
 =l^{\mathsf T}(A-B)h>0.
\]
Applying this at $t=\beta(q)$ gives $\rhoop M_{\mathrm{raw}}(q,\beta(q))>1$ for $q<1$ and $\rhoop M_{\mathrm{raw}}(q,\beta(q))<1$ for $q>1$. Since the spectral radius of $M_{\mathrm{raw}}(q,t)$ is strictly decreasing in $t$, its root is respectively greater or smaller than $\beta(q)$.

At $q=1$, grouping preserves every matrix entry and both matrices at $t=0$ are stochastic. Thus $\beta_{\mathrm{raw}}(1)=\beta(1)=0$. If every class is a singleton, the two matrices agree for every $q,t$, so their roots agree for every $q$.
\end{proof}

\begin{remark}
Under the merged-system assumptions of Section~\ref{work84:sec:setup}, Theorem~\ref{work84:thm:critical} below gives $b_{\mu_u}(q)=B_{\mu_u}(q)=\beta(q)$. Together with Proposition~\ref{work84:prop:order}, this shows that, for every $u\in V$ and $q\ne1$, each of the equalities $b_{\mu_u}(q)=\beta_{\mathrm{raw}}(q)$ and $B_{\mu_u}(q)=\beta_{\mathrm{raw}}(q)$ holds if and only if every merging class is a singleton. Merging leaves $\mu_u$ and its dimension thresholds unchanged, while the original symbolic root depends on the probabilities assigned to the repeated symbols.
\end{remark}
\begin{example}\label{work84:ex:cantor}
Consider one vertex with maps $S_1(x)=x/3$, $S_2(x)=x/3$ and $S_3(x)=(x+2)/3$, and probabilities $p_1=p_2=p_3=1/3$. The support is the middle-third Cantor set $K$. Merging the first two edges gives probabilities $P_0=2/3$ and $P_1=1/3$ for the two usual Cantor maps. The pressure roots are
\[
 \beta_{\mathrm{raw}}(q)=1-q\quad\text{and}\quad
 \beta(q)=\frac{\log((2/3)^q+(1/3)^q)}{\log3}.
\]
Theorem~\ref{work84:thm:critical} below gives that $b_\mu(0)=B_\mu(0)=\log2/\log3$, whereas $\beta_{\mathrm{raw}}(0)=1$.

We verify WSC in \cite[Definition~2.3]{FL}, which counts distinct transformations rather than words. For nonempty words $w$ over $\{1,2,3\}$, the following stronger bound uses closed balls
\[
 \sup_{x\in\R,\,0<r\le1}
 \#\{S_w:r_w<r\le r_{w^-},\ S_w(K)\cap B(x,r)\ne\varnothing\}\le5.
\]
Indeed, choose $n\ge1$ with $L=3^{-n}<r\le3L$. Every stopping word has length $n$. The distinct maps have convex hulls $[a,a+L]$, with left endpoints in
\[
 \mathcal T_n=\left\{\sum_{j=1}^n2\varepsilon_j3^{-j}:\varepsilon_j\in\{0,1\}\right\}.
\]
Distinct elements of $\mathcal T_n$ are separated by at least $2L$. If $S_w(K)$ meets $B(x,r)$, its left endpoint belongs to $[x-r-L,x+r]$. Hence
\[
 \#\bigl(\mathcal T_n\cap[x-r-L,x+r]\bigr)
 \le1+\left\lceil\frac{2r+L}{2L}\right\rceil\le5.
\]
Repeated symbols yield the same transformations and do not increase this count.

Let $x\in K$ have its unique merged address $\omega\in\{0,1\}^{\N}$, with $0$ denoting the left branch, and put $N_n(x)=\#\{1\le j\le n:\omega_j=0\}$. For $3^{-(n+1)}<r\le3^{-n}$, the stopping-prefix estimates in the proof of Lemma~\ref{work84:lem:balls} give a constant $C\ge1$, independent of $x,n,r$, such that
\[
 C^{-1}(2/3)^{N_n(x)}(1/3)^{n-N_n(x)}
 \le\mu(B(x,r))\le
 C(2/3)^{N_n(x)}(1/3)^{n-N_n(x)}.
\]
Since $n\log3\le-\log r<(n+1)\log3$, convergence of $N_n(x)/n$ to $\theta\in[0,1]$ gives local dimension
\[
 \alpha_\theta=-\frac{\theta\log(2/3)+(1-\theta)\log(1/3)}{\log3}.
\]
Conversely, apply the same bounds at $r=3^{-n}$. 
Existence of the local dimension then implies convergence of $N_n(x)/n$. For $0<\theta<1$, take $q=\log(\theta/(1-\theta))/\log2$. Then
\[
 \frac{(2/3)^q}{(2/3)^q+(1/3)^q}=\theta\quad\text{and}\quad -\beta'(q)=\alpha_\theta.
\]
Theorem~\ref{work84:thm:spectrum} gives that 
\[
 \dimH E(\alpha_\theta)=\dimP E(\alpha_\theta)
 =\frac{-\theta\log\theta-(1-\theta)\log(1-\theta)}{\log3}.
\]
The Legendre transform of the original symbolic pressure is
\[
 \beta_{\mathrm{raw}}^*(\alpha)=
 \begin{cases}
 1,&\alpha=1,\\\\
 -\infty,&\alpha\ne1.
 \end{cases}
\]
Since $\alpha_\theta<1$ for $0<\theta<1$, it does not give these interior level-set dimensions.

Figure~\ref{fig:cantor-pressure-spectra} compares the pressure roots and shows where the raw transform differs from the fine spectrum.

\input{figures/cantor-pressure-spectra.tex}

At $t=\beta_{\mathrm{raw}}(0)=1$, Theorem~\ref{work84:thm:critical} also gives that
\[
 \HH_\mu^{0,1}(K)=\PP_\mu^{0,1}(K)=0,
\]
because $1>\beta(0)$. Thus neither the actual thresholds nor the positive critical values are given by the original symbolic root.
\end{example}

\begin{example}\label{work84:ex:distinct}
Let $D=\{0,1,3\}$ and define $S_d(x)=(x+d)/3$ for $d\in D$, with probabilities
\[
 p_0=3/10,\qquad p_1=11/30\quad\text{and}\quad p_3=1/3.
\]
Let $K$ and $\mu$ be the associated compact set and probability measure. Then $K\subset[0,3/2]$, and the original symbolic pressure is
\[
 \beta_{\mathrm{raw}}(q)=\frac{\log(p_0^q+p_1^q+p_3^q)}{\log3}.
\]
The first-level maps are distinct. The relation $S_0S_3=S_1S_0$ allows us to replace $03$ by $10$ without changing the map of a word. At each fixed length, this operation strictly increases the word in lexicographic order and therefore terminates. Thus every length-$n$ map has a representative in
\[
 \mathcal W_n=\{w\in D^n:(w_j,w_{j+1})\ne(0,3)
                    \text{ for }1\le j<n\}.
\]

Figure~\ref{fig:distinct-exact-overlap} shows how the two length-two words give the same map.

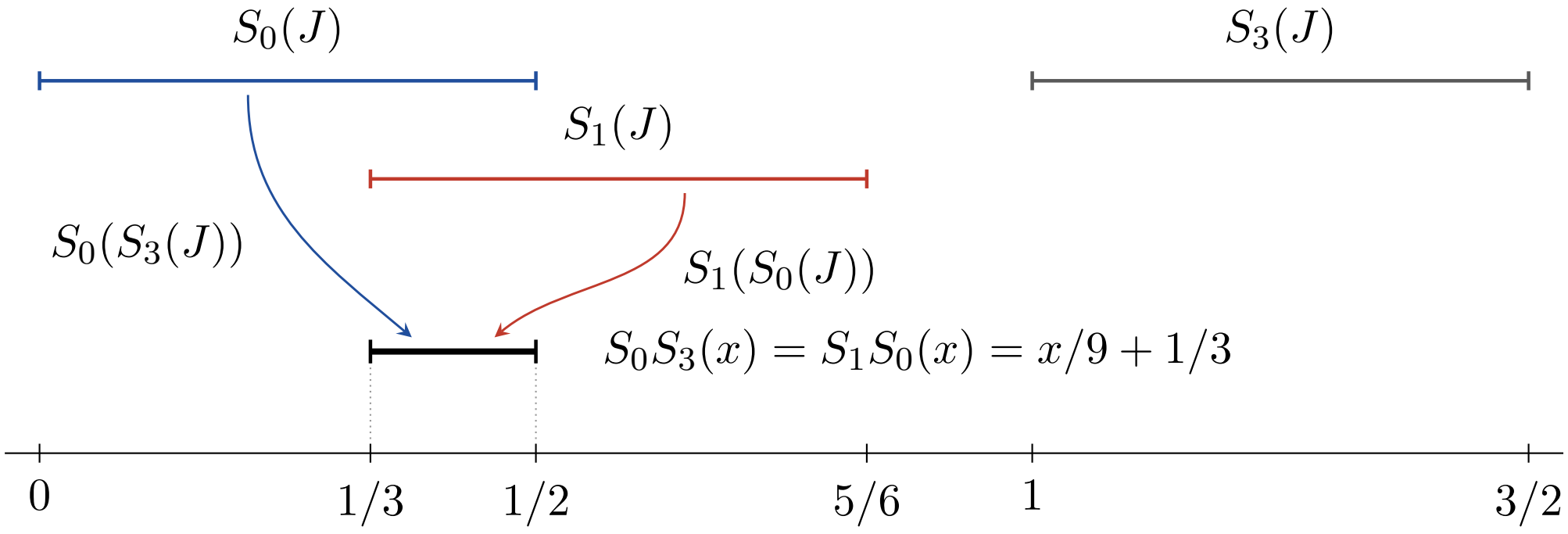
\begin{figure}[htbp]
\centering
\begin{tikzpicture}[
  x=84mm,y=10mm,font=\small,
  hull/.style={line width=.85pt},
  branch/.style={->,>=stealth,draw=black!70,line width=.55pt},
  guide/.style={densely dotted,draw=black!40,thin}
]
  \draw[hull,FigureBlue] (0,3.15) -- ({1/2},3.15);
  \draw[hull,FigureBlue] (0,3.07) -- (0,3.23)
              ({1/2},3.07) -- ({1/2},3.23);
  \node[above] at ({1/4},3.24) {$S_0(J)$};

  \draw[hull,FigureRed] ({1/3},2.32) -- ({5/6},2.32);
  \draw[hull,FigureRed] ({1/3},2.24) -- ({1/3},2.40)
              ({5/6},2.24) -- ({5/6},2.40);
  \node[above] at ({7/12},2.42) {$S_1(J)$};

  \draw[hull,black!65] (1,3.15) -- ({3/2},3.15);
  \draw[hull,black!65] (1,3.07) -- (1,3.23)
              ({3/2},3.07) -- ({3/2},3.23);
  \node[above] at ({5/4},3.24) {$S_3(J)$};

  \draw[branch,FigureBlue] (0.21,3.03) to[out=-90,in=140] (0.375,0.98);
  \draw[branch,FigureRed] (0.65,2.20) to[out=-90,in=40] (0.4583333333,0.98);
  \node[anchor=east] at (0.225,1.76) {$S_0(S_3(J))$};
  \node[anchor=west] at (0.63,1.54) {$S_1(S_0(J))$};

  \draw[guide] ({1/3},0.12) -- ({1/3},0.79)
               ({1/2},0.12) -- ({1/2},0.79);
  \draw[line width=1.5pt] ({1/3},0.86) -- ({1/2},0.86);
  \draw[hull] ({1/3},0.76) -- ({1/3},0.96)
              ({1/2},0.76) -- ({1/2},0.96);
  \node[anchor=west] at (0.55,0.86)
    {$S_0S_3(x)=S_1S_0(x)=x/9+1/3$};

  \draw[thin] (-0.035,0) -- (1.535,0);
  \foreach \position/\value in {0/0,{1/3}/{1/3},{1/2}/{1/2},{5/6}/{5/6},1/1,{3/2}/{3/2}} {
    \draw[thin] (\position,-0.08) -- (\position,0.08);
    \node[below] at (\position,-0.09) {$\value$};
  }
\end{tikzpicture}
\caption{First-level convex hulls and the common second-level convex hull in Example~\ref{work84:ex:distinct}. Here \(J=[0,3/2]\), and the arrows indicate composition.}
\label{fig:distinct-exact-overlap}
\end{figure}

The adjacency matrix, with rows and columns in the order $0,1,3$, is
\[
 A=\begin{pmatrix}1&1&0\\1&1&1\\1&1&1\end{pmatrix}\quad\text{and}\quad \lambda=\rhoop A=\frac{3+\sqrt5}{2}<3.
\]
It is irreducible. If $\mathbf1=(1,1,1)^{\mathsf T}$, comparison with a positive Perron eigenvector gives that
\[
 \#\mathcal W_n=\mathbf1^{\mathsf T}A^{n-1}\mathbf1\le C\lambda^n
\]
for a constant $C$ independent of $n$. For $w\in\mathcal W_n$, the interval $S_w([0,3/2])$ has length $(3/2)3^{-n}$, and
\[
 K\subset\bigcup_{w\in\mathcal W_n}S_w([0,3/2]).
\]
If $N(K,\varepsilon)$ denotes the least number of intervals of length $\varepsilon$ covering $K$, then $N(K,(3/2)3^{-n})\le C\lambda^n$. Consequently
\begin{equation}\label{work84:eq:distinctdimension}
 \overline{\dim}_{\mathrm B}K\le\frac{\log\lambda}{\log3}<1.
\end{equation}

For $0<r\le1$, choose $n\ge1$ with $L=3^{-n}<r\le3L$. Every word with $r_w<r\le r_{w^-}$ has length $n$. For $w\in D^n$, we have $S_w(0)\in L\mathbb Z$, and the convex hull of $S_w(K)$ is $S_w(0)+[0,3L/2]$. Distinct maps have distinct translations. If $S_w(K)$ meets $B(x,r)$, then $S_w(0)\in[x-r-3L/2,x+r]$. Hence, for every $x\in\R$, one has
\[
 \begin{aligned}
 &\#\{S_w:w\in D^n,\ S_w(K)\cap B(x,r)\ne\varnothing\}\\
 &\qquad\le\#\bigl(L\mathbb Z\cap[x-r-3L/2,x+r]\bigr)
 \le1+\left\lceil\frac{2r+3L/2}{L}\right\rceil\le9.
 \end{aligned}
\]
This proves WSC in \cite[Definition~2.3]{FL}.

We next show that $x_*=3/2$ has local dimension $1$. Use the coding map $\pi_D(\omega)=\sum_{j=1}^{\infty}\omega_j3^{-j}$ on $D^{\N}$; $\mu$ is the image of the Bernoulli probability measure with weights $p_d$. If the first digit different from $3$ occurs at position $j$, then
\[
 x_*-\pi_D(\omega)\ge3^{-(j-1)}\left(\frac32-\frac{1+3/2}{3}\right)
 =2\cdot3^{-j}.
\]
On the other hand, the hull of $S_{3^n}(K)$ has length $r_n=(3/2)3^{-n}$ and right endpoint $x_*$. Therefore
\[
 \pi_D^{-1}(B(x_*,r_n))
 =\{\omega\in D^{\N}:\omega_1=\cdots=\omega_n=3\}\quad\text{and}\quad\mu(B(x_*,r_n))=p_3^n=3^{-n}.
\]
For $r_{n+1}<r\le r_n$, monotonicity gives $3^{-(n+1)}\le\mu(B(x_*,r))\le3^{-n}$, and hence
\[
 \frac{n\log3}{-\log r_{n+1}}
 \le\frac{\log\mu(B(x_*,r))}{\log r}
 \le\frac{(n+1)\log3}{-\log r_n}.
\]
Both outer terms tend to $1$. Thus $\lim_{r\to0}\log\mu(B(x_*,r))/\log r=1$, so $E(1)\ne\varnothing$.

Put $u=\log(10/9)$ and $v=\log(11/10)$, and define the probability vector
\[
 \theta_0=\frac{2v}{3(u+v)},\qquad
 \theta_1=\frac{2u}{3(u+v)}\quad\text{and}\quad \theta_3=\frac13.
\]
It satisfies $\sum_{d\in D}\theta_d\log p_d=-\log3$. For every $q\in\R$, Jensen's inequality gives that
\[
 \log\sum_{d\in D}p_d^q
 \ge\sum_{d\in D}\theta_d\log\frac{p_d^q}{\theta_d}
 =-q\log3-\sum_{d\in D}\theta_d\log\theta_d.
\]
We have $u>v$ and $5u<6v$; the latter inequality is equivalent to $10^{11}<9^5\,11^6$. Hence each $\theta_d<4/11$, and taking the infimum over $q$ yields
\[
 \beta_{\mathrm{raw}}^*(1)
 \ge\frac{-\sum_{d\in D}\theta_d\log\theta_d}{\log3}
 >\frac{\log(11/4)}{\log3}
 >\frac{\log\lambda}{\log3}.
\]
Since $E(1)\subset K$, equation~\eqref{work84:eq:distinctdimension} implies that both $\dimH E(1)$ and $\dimP E(1)$ are strictly smaller than $\beta_{\mathrm{raw}}^*(1)$.

Finally, $p_0<1/3<p_1$, so the derivative limits satisfy
\[
 \lim_{q\to\infty}(-\beta_{\mathrm{raw}}'(q))
 =\frac{-\log p_1}{\log3}<1<\frac{-\log p_0}{\log3}
 =\lim_{q\to-\infty}(-\beta_{\mathrm{raw}}'(q)).
\]
Thus the spectrum formula fails at the interior exponent $1$ in the range of $-\beta_{\mathrm{raw}}'$, even though the first-level maps are distinct.
\end{example}

\subsection{Vanishing critical Hausdorff measure under SOSC}\label{work84:part:6}\label{work84:sec:sosc}
Let $0<p<1/2$, put $b=1-p$, and define
\[
 T_0(x)=x/2\quad\text{and}\quad T_1(x)=(x+1)/2.
\]
Let $\mu\in\mathcal M(\R)$ be the self-similar probability measure with weights $p,b$. Its support is $K=[0,1]$, and its centered multifractal measures are those of Definition~\ref{work84:def:measures}. SOSC holds with the open set $(0,1)$: its images $(0,1/2)$ and $(1/2,1)$ are disjoint subsets of $(0,1)$, which meets $K$. The one-vertex graph has two loops, and the maps are smooth conformal contractions on $\R$, satisfying Cole's self-conformal hypotheses with seed set $[0,1]$. The support cylinders meet at $1/2$, so SSC fails.

For $w=w_1\cdots w_n\in\{0,1\}^n$, define $T_w=T_{w_1}\circ\cdots\circ T_{w_n}$, $I_w=T_w([0,1])$, $L_w=2^{-n}$ and $p_w=p^{N_0(w)}b^{N_1(w)}$, where $N_i(w)=\#\{1\le j\le n:w_j=i\}$. For the empty word, put $T_\varnothing=\operatorname{id}$, $I_\varnothing=[0,1]$ and $L_\varnothing=p_\varnothing=1$. The dyadic coding map on $\{0,1\}^{\N}$ is defined by
\[
 \pi(\omega)=\sum_{j=1}^{\infty}\omega_j2^{-j}.
\]
For nondyadic $x=\pi(\omega)$, write $x|n=\omega_1\cdots\omega_n$.

Let $\lambda$ be the image under $\pi$ of a Bernoulli product probability measure with weights $d_0,d_1\in(0,1)$ and $d_0+d_1=1$. Every point has at most two binary addresses. Thus, for every $x\in[0,1]$ and $n\ge1$,
\[
 \lambda(\{x\})\le2\max(d_0,d_1)^n.
\]
Letting $n\to\infty$ gives $\lambda(\{x\})=0$. This applies to $\mu$ and to every {\it Bernoulli measure} below. Consequently cylinder endpoints have measure $0$, and $\mu(I_w)=p_w$.

Fix $q<0$ and put $Z=p^q+b^q$, $\beta=\beta(q)=\log Z/\log2$, $a=p^q/Z$ and $c=b^q/Z$. Then $a,c>0$, $a+c=1$ and $\beta>0$. Let $\widetilde\nu\in\mathcal M(\{0,1\}^{\N})$ be the Bernoulli measure with weights $a,c$, and define $\nu=\pi_*\widetilde\nu$. The pressure equation and cylinder masses are
\begin{equation}\label{work84:eq:dyadicpressure}
 (p^q+b^q)2^{-\beta}=1\quad\text{and}\quad \nu(I_w)=p_w^qL_w^\beta.
\end{equation}
Thus $\beta(q)$ is the original symbolic pressure root, with no merging. Its derivative satisfies
\[
 \alpha(q)=-\beta'(q)=-\frac{a\log p+c\log b}{\log2}.
\]
\begin{theorem}\label{work84:thm:sosc}
For the biased dyadic Bernoulli measure above and every $q<0$,
\begin{equation}\label{work84:eq:soscvalues}
 \HH_\mu^{q,\beta(q)}([0,1])=0\quad\text{and}\quad
 0<\PP_\mu^{q,\beta(q)}(E(\alpha(q)))<\infty.
\end{equation}
Moreover $\nu(E(\alpha(q)))=1$. In particular, Cole's assertion in Question~1 that the critical Hausdorff measure is positive fails under SOSC.
\end{theorem}
\begin{proof}
Put $h(x,r)=\mu(B(x,r))^q(2r)^\beta$. We first prove that, for every $A\subset[0,1]$,
\begin{equation}\label{work84:eq:dyadicdomination}
 \HH_\mu^{q,\beta}(A)\le2^\beta\nu^*(A),
\end{equation}
where $\nu^*$ is the outer measure induced by $\nu$. Fix $\varepsilon,\delta>0$. Choose an open set $U\supset A$ with $\nu(U)\le\nu^*(A)+\varepsilon$, and choose $N$ with $2^{-N}<\delta$. Let $\mathcal W$ consist of the binary words $w$ with $|w|\ge N$, $I_w\subset U$, and either $|w|=N$ or $I_{w^-}\not\subset U$. Every point of $A$ has arbitrarily small cylinders in $U$, so $A\subset\bigcup_{w\in\mathcal W}I_w$. No word of $\mathcal W$ is a prefix of another. The intervals therefore meet only at endpoints, which have $\nu$-measure $0$, and $\sum_{w\in\mathcal W}\nu(I_w)\le\nu(U)$.

For $F\subset A$, put $\mathcal W_F=\{w\in\mathcal W:I_w\cap F\ne\varnothing\}$ and choose $x_w\in F\cap I_w$ for each $w\in\mathcal W_F$. Then
\[
 F\subset\bigcup_{w\in\mathcal W_F}I_w
 \subset\bigcup_{w\in\mathcal W_F}B(x_w,L_w)\quad\text{and}\quad L_w\le2^{-N}<\delta.
\]
Since $q<0$ and $\mu(B(x_w,L_w))\ge p_w$, equation~\eqref{work84:eq:dyadicpressure} gives that
\[
 \overline{\mathscr{H}}_{\mu,\delta}^{q,\beta}(F)
 \le\sum_{w\in\mathcal W_F}h(x_w,L_w)
 \le2^\beta\sum_{w\in\mathcal W_F}\nu(I_w)
 \le2^\beta\nu(U).
\]
Taking the radius limit, the supremum over $F\subset A$, and then $\varepsilon\to0$ proves \eqref{work84:eq:dyadicdomination}.

Let $u$ be a finite binary word, possibly empty, and let $k\ge1$. If $x\in I_{u1 0^k}$, put $L=2^{-(|u|+1+k)}$. The intervals $I_{u1 0^k}$ and $I_{u0 1^k}$ are adjacent, both have length $L$, and
\[
 I_{u1 0^k}\cup I_{u0 1^k}\subset B(x,2L)\quad\text{and}\quad\mu(B(x,2L))\ge p_u p b^k.
\]
Using $q<0$ and \eqref{work84:eq:dyadicpressure}, we obtain
\begin{equation}\label{work84:eq:cheapballs}
 \begin{aligned}
 h(x,2L)&\le(p_u p b^k)^q(4L)^\beta\\
 &=4^\beta(p/b)^q\bigl((b/p)^q\bigr)^k\nu(I_{u1 0^k})\\
 &\le4^\beta(p/b)^q\bigl((b/p)^q\bigr)^k\nu(B(x,2L)).
 \end{aligned}
\end{equation}
Here $0<(b/p)^q<1$.

Let $S$ consist of the nondyadic points whose binary codes contain $10^k$ infinitely often for every $k\ge1$. The occurrence conditions are countable intersections and unions of dyadic intervals after removing their endpoints, so $S$ is Borel. For fixed $k\ge1$ and $j\ge0$, define
\[
 A_{k,j}=\{\omega\in\{0,1\}^{\N}:\omega_{j(k+1)+1}\cdots\omega_{(j+1)(k+1)}=10^k\}.
\]
For each fixed $k$, these events are independent and have $\widetilde\nu(A_{k,j})=ca^k>0$. Thus, for $J\ge0$ and $m\ge1$,
\[
 \widetilde\nu\left(\bigcap_{j=J}^{J+m-1}A_{k,j}^c\right)=(1-ca^k)^m.
\]
Since $\lim_{m\to\infty}(1-ca^k)^m=0$, the events $A_{k,j}$ occur infinitely often for $\widetilde\nu$-almost every code. Taking the countable intersection over $k$ and removing the dyadic points gives $\nu(S)=1$.

Given $\varepsilon>0$, choose $k\ge1$ with $4^\beta(p/b)^q((b/p)^q)^k\le\varepsilon$. For each $x\in S$, the occurrences of $10^k$ give arbitrarily long prefixes $u$ in \eqref{work84:eq:cheapballs}. Hence there are arbitrarily small radii $r=2L$ satisfying $h(x,r)\le\varepsilon\nu(B(x,r))$.

By using \cite[Theorem~1.20]{Cole}, there is $\zeta\in\N$ such that a bounded family of balls with one center at each point of a bounded set has a covering subfamily partitioned into at most $\zeta$ families with disjoint interiors. Fix $F\subset S$ and $\delta>0$. Choose at every $x\in F$ one of the preceding balls with $r<\delta$, and apply this theorem. It gives a finite or countable family $B_j=B(x_j,r_j)$, with $x_j\in F$, $r_j<\delta$ and $F\subset\bigcup_{j\in J}B_j$. Since $\nu$ is nonatomic, each disjoint-interior family has total $\nu$-mass at most $1$. Therefore
\[
 \overline{\mathscr{H}}_{\mu,\delta}^{q,\beta}(F)
 \le\varepsilon\sum_{j\in J}\nu(B_j)\le\zeta\varepsilon.
\]
Letting $\varepsilon\to0$ gives $\overline{\mathscr{H}}_{\mu,\delta}^{q,\beta}(F)=0$. This holds for every $F\subset S$ and $\delta>0$, so $\HH_\mu^{q,\beta}(S)=0$. Also \eqref{work84:eq:dyadicdomination} gives that
\[
 \HH_\mu^{q,\beta}([0,1]\setminus S)
 \le2^\beta\nu([0,1]\setminus S)=0.
\]
Subadditivity proves the first equality in \eqref{work84:eq:soscvalues}.

We next prove $\nu(E(\alpha(q)))=1$. For $\widetilde\nu$-almost every $\omega$, the digit frequencies are $a,c$. For $m\ge1$, define $\ell_m(\omega)=\sup\{k\ge1:\omega_{m+1}=\cdots=\omega_{m+k}\}$. For every $\eta>0$,
\[
 \widetilde\nu\{\omega:\ell_m(\omega)\ge\lceil\eta m\rceil\}
 \le a^{\lceil\eta m\rceil}+c^{\lceil\eta m\rceil}.
\]
The sum over $m\ge1$ is finite. Borel--Cantelli, applied to a countable sequence of $\eta>0$ tending to $0$, gives $\lim_{m\to\infty}\ell_m(\omega)/m=0$ on a set of full $\widetilde\nu$-measure. For such a code, put $x=\pi(\omega)$ and write $\ell_m=\ell_m(\omega)$. The change of digit at position $m+\ell_m+1$ gives that
\[
 \operatorname{dist}(x,\partial I_{x|m})\ge2^{-(m+\ell_m+1)}.
\]
Choose $n$ with $2^{-n}\le r<2^{1-n}$. Fix $0<\eta<1$ and put $m=\lfloor(1-\eta)n\rfloor$. Since $\ell_m/m\to0$, we have $m+\ell_m+1<n-1$ for all sufficiently large $n$. Thus the distance to $\partial I_{x|m}$ is greater than $2^{1-n}$, 
\[
 I_{x|n}\subset B(x,r)\cap[0,1]\subset I_{x|m}\quad\text{and}\quad p_{x|n}\le\mu(B(x,r))\le p_{x|m}.
\]
The frequency limits and the choice of $n$ give
\[
 \lim_{n\to\infty}\frac{-\log p_{x|n}}n=-a\log p-c\log b\quad\text{and}\quad \lim_{r\to0}\frac{-\log r}{n}=\log2.
\]
Consequently
\[
 (1-\eta)\alpha(q)\le
 \liminf_{r\to0}\frac{\log\mu(B(x,r))}{\log r}
 \le\limsup_{r\to0}\frac{\log\mu(B(x,r))}{\log r}
 \le\alpha(q).
\]
Letting $\eta\to0$ proves $\nu(E(\alpha(q)))=1$.

For packing finiteness, let $x\in[0,1]$ and $0<r<1$. Choose a cylinder $I$ containing $x$ with length $L\le r<2L$. Since $I\subset B(x,r)$, $q<0$ and $\beta>0$,
\[
 h(x,r)\le\mu(I)^q(2r)^\beta\le4^\beta\nu(I)\le4^\beta\nu(B(x,r)).
\]
Every disjoint packing $(B(x_j,r_j))_{j\in J}$ centered in $[0,1]$ with $r_j<1$ therefore satisfies
\[
 \sum_{j\in J}h(x_j,r_j)
 \le4^\beta\sum_{j\in J}\nu(B(x_j,r_j))\le4^\beta.
\]
Taking the supremum, radius limit and countable-cover infimum gives $\PP_\mu^{q,\beta}([0,1])\le4^\beta$.

For positivity, put $T=E(\alpha(q))\cap S$. Then $\nu(T)=1$. Every code in $T$ contains $01$ infinitely often, since it contains $10$ infinitely often. At an occurrence $x\in I_{w01}$, write $I_w=[z,z+L]$ and put $r=L/8$. Then $I_{w01}=[z+L/4,z+L/2]$ and $B(x,r)\subset I_w$. Since $q<0$, we have
\[
 h(x,r/2)\ge p_w^q(L/8)^\beta
 =8^{-\beta}\nu(I_w)\ge8^{-\beta}\nu(B(x,r)).
\]
These radii are arbitrarily small for every $x\in T$. Given $F\subset T$ and $\delta>0$, choose one such ball at every point of $F$ with $r<\delta$, and apply the same covering theorem. Among its at most $\zeta$ disjoint-interior families, choose one, indexed by $J_0$, with
\[
 \sum_{j\in J_0}\nu(B(x_j,r_j))\ge\nu^*(F)/\zeta.
\]
For distinct $i,j\in J_0$, disjoint interiors imply $|x_i-x_j|\ge r_i+r_j>(r_i+r_j)/2$. Hence the halved closed balls form a centered $\delta$-packing of $F$, and
\[
 \overline{\mathscr{P}}_{\mu,\delta}^{q,\beta}(F)
 \ge\sum_{j\in J_0}h(x_j,r_j/2)
 \ge8^{-\beta}\sum_{j\in J_0}\nu(B(x_j,r_j))
 \ge\frac{8^{-\beta}}\zeta\nu^*(F).
\]
For any sequence $(A_j)_{j=1}^{\infty}$ of subsets of $[0,1]$ covering $E(\alpha(q))$, apply this bound to $A_j\cap T$ and let $\delta\to0$. Monotonicity of the packing premeasure and outer subadditivity give
\[
 \sum_{j=1}^{\infty}\lim_{\delta\to0}\overline{\mathscr{P}}_{\mu,\delta}^{q,\beta}(A_j)
 \ge\frac{8^{-\beta}}\zeta\sum_{j=1}^{\infty}\nu^*(A_j\cap T)
 \ge\frac{8^{-\beta}}\zeta.
\]
Taking the cover infimum proves
\[
 \frac{8^{-\beta}}\zeta\le\PP_\mu^{q,\beta}(E(\alpha(q)))\le4^\beta,
\]
and completes \eqref{work84:eq:soscvalues}.
\end{proof}

\begin{proposition}\label{work84:prop:dyadicdimensions}
For the measure of Theorem~\ref{work84:thm:sosc} and every $q<0$, we have $$b_\mu(q)=B_\mu(q)=\beta(q).$$
\end{proposition}
\begin{proof}
Theorem~\ref{work84:thm:sosc} and the packing upper bound in its proof give that
\[
 0<\PP_\mu^{q,\beta(q)}([0,1])\le4^{\beta(q)}.
\]
Hence $B_\mu(q)=\beta(q)$ by the critical-exponent property. The equality $\HH_\mu^{q,\beta(q)}([0,1])=0$ also gives $b_\mu(q)\le\beta(q)$.

For $\nu$-almost every nondyadic $x$, the frequency limits in the proof of Theorem~\ref{work84:thm:sosc} give that
\[
 \lim_{n\to\infty}\frac{-\log\nu(I_{x|n})}{n}
 =-a\log a-c\log c.
\]
The run-length estimate there depends only on the address. For $2^{-n}\le r<2^{1-n}$, fix $0<\eta<1$ and put $m=\lfloor(1-\eta)n\rfloor$. The same interval inclusions give, for all sufficiently large $n$,
\[
 \nu(I_{x|n})\le\nu(B(x,r))\le\nu(I_{x|m}).
\]
Dividing logarithms by $\log r$ and then letting $\eta\to0$ yields
\[
 \lim_{r\to0}\frac{\log\nu(B(x,r))}{\log r}
 =s:=\frac{-a\log a-c\log c}{\log2}
 =q\alpha(q)+\beta(q).
\]
Thus the Borel set
\[
 T=\left\{x\in E(\alpha(q)):
       \lim_{r\to0}\frac{\log\nu(B(x,r))}{\log r}=s\right\}
\]
satisfies $\nu(T)=1$.

Fix $t<\beta(q)$. For every $x\in T$, one has
\[
 \lim_{r\to0}
 \frac{\log\bigl(\mu(B(x,r))^q(2r)^t/\nu(B(x,r))\bigr)}{\log r}
 =q\alpha(q)+t-s=t-\beta(q)<0.
\]
Since $\log r\to-\infty$, it follows that
\[
 \lim_{r\to0}\frac{\mu(B(x,r))^q(2r)^t}{\nu(B(x,r))}=\infty.
\]
Given $M>0$, define
\[
 F_N=\{x\in T:\mu(B(x,r))^q(2r)^t\ge M\nu(B(x,r))
                  \text{ for every }0<r\le1/N\}.
\]
Both measures are nonatomic on $\R$, so their ball masses are continuous in the center and radius. The conditions for $F_N$ may therefore be tested at rational radii, and $F_N$ is Borel. Moreover $F_N\subset F_{N+1}$ and $\bigcup_{N=1}^{\infty}F_N=T$. Choose $N$ with $\nu(F_N)\ge1/2$. Every centered cover $(B(x_j,r_j))_{j\in J}$ of $F_N$ with $r_j\le1/N$ satisfies
\[
 \sum_{j\in J}\mu(B(x_j,r_j))^q(2r_j)^t
 \ge M\sum_{j\in J}\nu(B(x_j,r_j))
 \ge M\nu(F_N)\ge M/2.
\]
Taking the cover infimum and the radius limit, and using $F_N\subset[0,1]$ in the subset supremum, gives
\[
 \HH_\mu^{q,t}([0,1])
 \ge\lim_{\delta\to0}\overline{\mathscr{H}}_{\mu,\delta}^{q,t}(F_N)\ge M/2.
\]
Since $M>0$ was arbitrary, $\HH_\mu^{q,t}([0,1])=\infty$. This holds for every $t<\beta(q)$, so $b_\mu(q)\ge\beta(q)$, completing the proof.
\end{proof}

\begin{remark}
    \noindent 
\begin{enumerate}

\item By Proposition~\ref{work84:prop:dyadicdimensions}, equality of the dimension thresholds under SOSC does not imply positivity of the critical Hausdorff measure, even for two distinct touching branches.

\item Proposition~5.1 of \cite{Das} compares a Vitali cover with a strong Vitali subcover, and Proposition~5.3 compares ball and cylinder constructions on subsets of the set $F_u$ defined there. The constructions in its Section~5.1 use two probability measures, with costs $\mu(B)^q\lambda(B)^t$ and a cutoff on $\lambda(B)$. For the dyadic maps, the second probability $\lambda$ may be taken as Lebesgue measure on $[0,1]$. For $x\in[0,1]$ and $0<r<1$, it satisfies $r\le\lambda(B(x,r))\le2r$ and $\lambda(I_w)=L_w$. Hence its scale factors and radius cutoffs are comparable to ours for each fixed $t$.

\item A fixed-exponent comparison cannot follow solely from logarithmic mass ratios tending to $1$. For example, if $u_n=e^{-n-\sqrt n}$ and $v_n=e^{-n}$, then
\[
 \lim_{n\to\infty}\frac{\log u_n}{\log v_n}=1
 \quad\text{and}\quad \frac{u_n^q}{v_n^q}=e^{-q\sqrt n}.
\]
For $q<0$, the second ratio is unbounded. Thus the exponent errors in the logarithmic estimates of \cite[proofs of Propositions~5.1 and~5.3]{Das} do not by themselves give uniform multiplicative bounds at the critical exponent. In the present example, the exact cylinder costs define the probability measure $\nu$ by \eqref{work84:eq:dyadicpressure}, whereas the centered ball measure vanishes by \eqref{work84:eq:soscvalues}. For every $\delta>0$, equation~\eqref{work84:eq:cheapballs} gives
\[
 \inf_{\substack{x\in[0,1]\\0<r<\delta}}
 \frac{\mu(B(x,r))^q(2r)^{\beta(q)}}{\nu(B(x,r))}=0.
\]
This distinction does not affect dimension conclusions based on logarithmic limits.
\end{enumerate}
\end{remark}

\subsection{Critical values and the spectrum}\label{work84:part:4}\label{work84:sec:spectrum}
We return to the merged system of Section~\ref{work84:sec:setup}, where each attractor $K_u$ has positive diameter and \eqref{work84:eq:separation} holds.
\begin{theorem}\label{work84:thm:critical}
Under the assumptions of Section~\ref{work84:sec:setup}, for every $u\in V$ and $q\in\R$, we have
\[
 b_{\mu_u}(q)=B_{\mu_u}(q)=\beta(q).
\]
For $\alpha(q)=-\beta'(q)$, one has
\[
 0<\HH_{\mu_u}^{q,\beta(q)}(E_u(\alpha(q)))<\infty\quad\text{and}\quad  0<\PP_{\mu_u}^{q,\beta(q)}(E_u(\alpha(q)))<\infty.
\]
Moreover $\nu_{u,q}(E_u(\alpha(q)))=1$.
\end{theorem}
\begin{proof}
Fix $u\in V$ and $q\in\R$, and write $\nu=\nu_{u,q}$. By Lemma~\ref{work84:lem:regularization}, both critical measures are positive and finite on $K_u$, since $\nu(K_u)=1$. For $t>\beta(q)$ and $\delta>0$, comparing the ball costs at radii $r\le\delta$ and taking the defining limits and regularizations gives that
\[
 \begin{aligned}
 \HH_{\mu_u}^{q,t}(K_u)
 &\le(2\delta)^{t-\beta(q)}\HH_{\mu_u}^{q,\beta(q)}(K_u),\\
 \PP_{\mu_u}^{q,t}(K_u)
 &\le(2\delta)^{t-\beta(q)}\PP_{\mu_u}^{q,\beta(q)}(K_u).
 \end{aligned}
\]
For $t<\beta(q)$, both inequalities are reversed. Letting $\delta\to0$ gives $\HH_{\mu_u}^{q,t}(K_u)=\PP_{\mu_u}^{q,t}(K_u)=0$ for $t>\beta(q)$ and $\HH_{\mu_u}^{q,t}(K_u)=\PP_{\mu_u}^{q,t}(K_u)=\infty$ for $t<\beta(q)$. Thus both critical exponents equal $\beta(q)$.

Let $h$ be the right eigenvector used in \eqref{work84:eq:tilt}, and choose a positive left eigenvector $l$ of $M(q,\beta(q))$, normalized by $\sum_{v\in V}l_vh_v=1$. Put $\theta_v=l_vh_v$. The vertex transition matrix is $T_{vw}=\sum_{a:i(a)=v,\,t(a)=w}Q_a$. For every $w\in V$, one has
\[
 \sum_{v\in V}\theta_vT_{vw}
 =h_w\sum_{a:t(a)=w}l_{i(a)}P_a^q r_a^{\beta(q)}
 =l_wh_w=\theta_w.
\]
Hence $\theta$ is its stationary probability vector. Define
\[
 A=\sum_{a\in\mathcal A}\theta_{i(a)}Q_a\log P_a\quad\text{and}\quad  L=\sum_{a\in\mathcal A}\theta_{i(a)}Q_a\log r_a<0.
\]
For $\lambda(q,t)=\rhoop M(q,t)$, the simple-eigenvalue derivative formula gives, at $t=\beta(q)$,
\[
 \partial_q\lambda=l^{\mathsf T}(\partial_qM)h=A\quad\text{and}\quad  \partial_t\lambda=l^{\mathsf T}(\partial_tM)h=L.
\]
Differentiating \eqref{work84:eq:root} therefore gives $A+\beta'(q)L=0$, so $\alpha(q)=A/L$.

The ergodic theorem for a finite irreducible Markov chain applies to bounded edge observables from every initial vertex, including when the chain is periodic. Its stationary edge probabilities are $\theta_{i(a)}Q_a$. Consequently, for $\widetilde\nu_{u,q}$-almost every $\omega\in\Sigma_u$,
\[
 \lim_{n\to\infty}\frac{\log P_{\omega|n}}n=A\quad\text{and}\quad \lim_{n\to\infty}\frac{\log r_{\omega|n}}n=L.
\]
Fix such an $\omega$ and put $x=\pi_u(\omega)$. Let $D=\max_{v\in V}\operatorname{diam}K_v$, and choose
\[
 n(r)=\min\{n\ge1:r_{\omega|n}\le r/(2D)\}\quad\text{and}\quad  w(r)=\omega|n(r).
\]
The inner-prefix estimates in the proof of Lemma~\ref{work84:lem:balls} give constants $C_0,C_1<\infty$, independent of sufficiently small $r$, such that
\[
 |\log\mu_u(B(x,r))-\log P_{w(r)}|\le C_0\quad\text{and}\quad  |\log r-\log r_{w(r)}|\le C_1.
\]
Since $n(r)\to\infty$ as $r\to0$, division by $n(r)$ and the two ergodic limits yield
\[
 \lim_{r\to0}\frac{\log\mu_u(B(x,r))}{\log r}
 =\frac{A}{L}=\alpha(q).
\]
Thus $\nu(E_u(\alpha(q)))=1$. Applying Lemma~\ref{work84:lem:regularization} to this Borel set gives the positive lower bounds. The upper bounds on $K_u$ also apply to $E_u(\alpha(q))$, completing the proof.
\end{proof}

\begin{theorem}\label{work84:thm:spectrum}
Under the merged-system assumptions of Section~\ref{work84:sec:setup}, for every $u\in V$ and $q\in\R$, we have
\[
 \dimH E_u(\alpha(q))=\dimP E_u(\alpha(q))
 =q\alpha(q)+\beta(q)=\beta^*(\alpha(q)).
\]
If $\inf_{q\in\R}\alpha(q)<\sup_{q\in\R}\alpha(q)$, the formula therefore holds for every $\alpha$ strictly between these endpoints.
\end{theorem}
\begin{proof}
Fix $u\in V$ and $q\in\R$, and put $\alpha=\alpha(q)$, $s=q\alpha+\beta(q)$ and $\nu=\nu_{u,q}$. By \eqref{work84:eq:ballcost}, for $x\in E_u(\alpha)$ and sufficiently small $r$, we have 
\[
 \bigl|\log\nu(B(x,r))-q\log\mu_u(B(x,r))-\beta(q)\log(2r)\bigr|
 \le\log C_q.
\]
Dividing by $|\log r|$ gives that
\begin{equation}\label{work84:eq:localnu}
 \lim_{r\to0}\frac{\log\nu(B(x,r))}{\log r}=s.
\end{equation}
Also $\nu(E_u(\alpha))=1$ by using Theorem~\ref{work84:thm:critical}.

Let $\theta,A,L$ be as in the proof of that theorem. For every $f:V\to\R$, stationarity gives
\begin{equation}\label{work84:eq:stationarycancellation}
 \sum_{a\in\mathcal A}\theta_{i(a)}Q_a
       \bigl(f(t(a))-f(i(a))\bigr)=0.
\end{equation}
Taking $f(v)=\log h_v$ and using \eqref{work84:eq:tilt}, we obtain
\[
 -\sum_{a\in\mathcal A}\theta_{i(a)}Q_a\log Q_a
 =-qA-\beta(q)L=-Ls\ge0.
\]
Since $L<0$, this proves $s\ge0$.

Suppose first that $s>0$. Fix $0<\varepsilon<s$ and define
\[
 G_N=\{x\in E_u(\alpha):\nu(B(x,r))\le r^{s-\varepsilon}
        \text{ for every }0<r<1/N\}.
\]
It follows from \eqref{work84:eq:localnu} that $G_N\subset G_{N+1}$ and $\bigcup_{N=1}^{\infty}G_N=E_u(\alpha)$. These sets are Borel: the radius conditions may be tested at rational radii, using continuity from above for closed balls and the Borel dependence of their masses on the center. Choose $N$ with $\nu(G_N)>0$. Let $(U_j)_{j\in J}$ be a finite or countable cover of $G_N$ with $\operatorname{diam}U_j<1/(2N)$. Omit sets disjoint from $G_N$ and choose $x_j\in U_j\cap G_N$. For each set of positive diameter, we have 
\[
 U_j\cap G_N\subset B(x_j,2\operatorname{diam}U_j)\quad\text{and}\quad  \nu(B(x_j,2\operatorname{diam}U_j))
 \le(2\operatorname{diam}U_j)^{s-\varepsilon}.
\]
Zero-diameter sets meet $G_N$ in at most one point of $\nu$-measure $0$, by the defining bound for $G_N$. Consequently
\[
 \nu(G_N)\le\sum_{j\in J}\nu(B(x_j,2\operatorname{diam}U_j))
 \le2^{s-\varepsilon}\sum_{j\in J}(\operatorname{diam}U_j)^{s-\varepsilon},
\]
where zero-diameter sets are omitted from the first sum. This proves positivity of the ordinary Hausdorff measure of $G_N$ at exponent $s-\varepsilon$. Hence $\dimH E_u(\alpha)\ge s-\varepsilon$. Letting $\varepsilon\to0$ gives $\dimH E_u(\alpha)\ge s$. If $s=0$, the same lower bound follows from $\nu(E_u(\alpha))=1$.

For the packing upper bound, fix $\varepsilon>0$ and define
\[
 F_N=\{x\in E_u(\alpha):r^{\alpha+\varepsilon}
        \le\mu_u(B(x,r))\le r^{\alpha-\varepsilon}
        \text{ for every }0<r<1/N\}.
\]
The same rational-radius test shows that $F_N$ is Borel, and $E_u(\alpha)=\bigcup_{N=1}^{\infty}F_N$. For $x\in F_N$ and $0<r<\min(r_0,1/N)$, the lower mass bound when $q\ge0$ and the upper mass bound when $q<0$ give $\mu_u(B(x,r))^q\ge r^{q\alpha+|q|\varepsilon}$. Therefore \eqref{work84:eq:ballcost} yields
\[
 (2r)^{s+|q|\varepsilon}
 \le2^{q\alpha+|q|\varepsilon}\mu_u(B(x,r))^q(2r)^{\beta(q)}
 \le2^{q\alpha+|q|\varepsilon}C_q\nu(B(x,r)).
\]
For $\eta>0$, every centered $\delta$-packing $(B(x_j,r_j))_{j\in J}$ of $F_N$ with $0<\delta<\min(r_0,1/N)$ consequently satisfies
\[
 \sum_{j\in J}(2r_j)^{s+|q|\varepsilon+\eta}
 \le2^{q\alpha+|q|\varepsilon}C_q(2\delta)^\eta
       \sum_{j\in J}\nu(B(x_j,r_j))
 \le2^{q\alpha+|q|\varepsilon}C_q(2\delta)^\eta.
\]
Taking the packing supremum and letting $\delta\to0$ gives zero ordinary prepacking measure at exponent $s+|q|\varepsilon+\eta$. Letting $\eta\to0$ gives $\dimP F_N\le s+|q|\varepsilon$. By countable stability, $\dimP E_u(\alpha)\le s+|q|\varepsilon$. Let $\varepsilon\to0$ and use $\dimH\le\dimP$ to obtain both dimension equalities.

For $q'\in\R$, let $h'$ be a positive right eigenvector of $M(q',\beta(q'))$. For $a\in\mathcal A$, define
\[
 Q'_a=P_a^{q'}r_a^{\beta(q')}\frac{h'_{t(a)}}{h'_{i(a)}}.
\]
At each vertex, $(Q_a)$ and $(Q'_a)$ are positive probability vectors on the outgoing edges. Nonnegativity of their relative entropy gives
\[
 \sum_{a\in\mathcal A}\theta_{i(a)}Q_a\log\frac{Q_a}{Q'_a}\ge0.
\]
Using \eqref{work84:eq:stationarycancellation} with $f(v)=\log h_v-\log h'_v$, this becomes
\[
 (q-q')A+(\beta(q)-\beta(q'))L\ge0.
\]
Since $L<0$ and $\alpha=A/L$, we obtain $q'\alpha+\beta(q')\ge q\alpha+\beta(q)$. Equality holds at $q'=q$, so
\[
 \beta^*(\alpha)=\inf_{q'\in\R}(q'\alpha+\beta(q'))
 =q\alpha+\beta(q).
\]
The same inequality is $\beta(q')\ge\beta(q)+\beta'(q)(q'-q)$ for every $q,q'\in\R$, so $\beta$ is convex. Thus $\alpha(q)=-\beta'(q)$ is continuous and nonincreasing. The intermediate value theorem shows that its range contains every point strictly between its infimum and supremum, completing the proof.
\end{proof}

\subsection{Touching branches with equal endpoint probabilities}
\label{work84:sec:balanced}

In Theorem~\ref{work84:thm:sosc}, adjacent cylinder masses have unbounded ratios. The condition below bounds these ratios while allowing adjacent support cylinders to meet. The spectrum formula for multinomial measures is contained in \cite[Theorem~5.1]{BBP2003}. We prove the ball estimates for the critical measures, using the centered regularizations of Definition~\ref{work84:def:measures}.

Let $m\ge2$ and let $p_0,\ldots,p_{m-1}>0$ satisfy $\sum_{j=0}^{m-1}p_j=1$. Define $S_j(x)=(x+j)/m$ for $0\le j<m$, and let $\mu\in\mathcal M(\R)$ be the associated self-similar probability measure. Its support is $K=[0,1]$. The coding map on $\{0,\ldots,m-1\}^{\N}$ is defined by
\[
 \pi_m(\omega)=\sum_{n=1}^{\infty}\omega_n m^{-n}.
\]
For $q\in\R$ and $0\le j<m$, put
\[
 Z(q)=\sum_{j=0}^{m-1}p_j^q,\qquad
 \beta(q)=\frac{\log Z(q)}{\log m}\quad\text{and}\quad 
 Q_j(q)=\frac{p_j^q}{Z(q)}.
\]
Let $\nu_q\in\mathcal M(\R)$ be the image under $\pi_m$ of the Bernoulli probability measure with weights $Q_j(q)$. It is the self-similar probability for the same maps and has support $[0,1]$. Put $\alpha(q)=-\beta'(q)$. The original symbolic pressure matrix has the single entry $Z(q)m^{-t}$, so its root is $\beta(q)$.

\begin{theorem}
\label{work84:thm:balanced}
Suppose that $p_0=p_{m-1}$. For every $q\in\R$,
\[
 b_\mu(q)=B_\mu(q)=\beta(q),
\]
\[
 0<\HH_\mu^{q,\beta(q)}(E(\alpha(q)))<\infty,
 \qquad 0<\PP_\mu^{q,\beta(q)}(E(\alpha(q)))<\infty,
\]
and
\[
 \dimH E(\alpha(q))=\dimP E(\alpha(q))
 =q\alpha(q)+\beta(q)=\beta^*(\alpha(q)).
\]
The two critical measures of the whole interval are also positive and finite. If the probabilities are nonuniform, the spectrum equality holds for every $\alpha$ strictly between the limiting values of $-\beta'(q)$ as $q\to\pm\infty$.
\end{theorem}
\begin{proof}
Fix $q\in\R$. For $w=w_1\cdots w_n\in\{0,\ldots,m-1\}^n$, put $I_w=S_w([0,1])$ and $p_w=\prod_{j=1}^np_{w_j}$. Each point has at most two addresses, and its mass is at most $2(\max_jp_j)^n$ for every $n$. Thus $\mu$ is nonatomic. The same argument with $Q_j(q)$ applies to $\nu_q$. Consequently
\[
 \mu(I_w)=p_w\quad\text{and}\quad \nu_q(I_w)=p_w^q m^{-n\beta(q)}.
\]
Adjacent generation-$n$ intervals have addresses $u a(m-1)^k$ and $u(a+1)0^k$, with $0\le a<m-1$ and $k\ge0$. Since $p_0=p_{m-1}$, we have 
\[
 \frac{\mu(I_{u(a+1)0^k})}{\mu(I_{ua(m-1)^k})}
 =\frac{p_{a+1}p_0^k}{p_a p_{m-1}^k}
 =\frac{p_{a+1}}{p_a}.
\]
Put $D=\max_jp_j/\min_jp_j$. Adjacent masses therefore have ratios between $D^{-1}$ and $D$. Also $Q_0(q)=Q_{m-1}(q)$, so adjacent $\nu_q$-masses have ratios between $D_q^{-1}$ and $D_q$, where $D_q=\max_jQ_j(q)/\min_jQ_j(q)$.

Let $x\in[0,1]$ and $0<r<1$. Choose $n\ge1$ with $L=m^{-n}\le r<mL$, and choose $I_w$ containing $x$. The generation-$n$ intervals are $I_{n,k}=[kL,(k+1)L]$ for $0\le k<m^n$, with $I_w=I_{n,k(w)}$ and $k(w)=\sum_{j=1}^nw_jm^{n-j}$. Define
\[
 J(x,r)=\{0\le k<m^n:I_{n,k}\cap B(x,r)\ne\varnothing\}.
\]
For $k\in J(x,r)$, one has $kL\in[x-r-L,x+r]$. Hence
\[
 |J(x,r)|\le\frac{2r+L}{L}+1\le2m+2.
\]
The indices are consecutive and include $k(w)$, so $|k-k(w)|\le2m+2$ for every $k\in J(x,r)$. Since $I_w\subset B(x,r)$ and $B(x,r)\cap[0,1]\subset\bigcup_{k\in J(x,r)}I_{n,k}$, the adjacent-mass bounds give that
\[
 p_w\le\mu(B(x,r))
 \le\sum_{k\in J(x,r)}\mu(I_{n,k})
 \le(2m+2)D^{2m+2}p_w
\]
and
\[
 \nu_q(I_w)\le\nu_q(B(x,r))
 \le\sum_{k\in J(x,r)}\nu_q(I_{n,k})
 \le(2m+2)D_q^{2m+2}\nu_q(I_w).
\]
The same index count at radius $2r$ gives $|J(x,2r)|\le4m+2$ and $|k-k(w)|\le4m+2$ for its indices. Thus
\[
 \nu_q(B(x,2r))\le(4m+2)D_q^{4m+2}\nu_q(I_w)
 \le(4m+2)D_q^{4m+2}\nu_q(B(x,r)).
\]
Replacing $Q_j(q)$ by $p_j$ gives the analogous doubling bound for $\mu$.

The cylinder identity gives that
\[
 \frac{\mu(B(x,r))^q(2r)^{\beta(q)}}{\nu_q(B(x,r))}
 =\left(\frac{\mu(B(x,r))}{p_w}\right)^q
 (2rm^n)^{\beta(q)}\frac{\nu_q(I_w)}{\nu_q(B(x,r))}.
\]
Since $1\le rm^n<m$, all positive ratios on the right have fixed upper and lower bounds. Their powers are bounded for either sign of $q$ and $\beta(q)$. There is therefore $C_q\ge1$ such that, for every $x\in[0,1]$ and $0<r<1$,
\begin{equation}\label{work84:eq:balancedball}
 C_q^{-1}\nu_q(B(x,r))
 \le\mu(B(x,r))^q(2r)^{\beta(q)}
 \le C_q\nu_q(B(x,r)).
\end{equation}

Apply Lemma~\ref{work84:lem:regularization} to the probabilities $\mu,\nu_q$ on $\R$, with $K=[0,1]$ and $t=\beta(q)$. Its hypotheses are \eqref{work84:eq:balancedball} and the doubling bound for $\nu_q$. Thus, for every $A\subset K$,
\[
 \HH_\mu^{q,\beta(q)}(A)\ge c_q\nu_q^*(A)\quad\text{and}\quad 
 \PP_\mu^{q,\beta(q)}(A)\ge c_q\nu_q^*(A),
\]
and both measures of $K$ are at most $A_q<\infty$. In particular they are positive and finite on $K$.

For $t>\beta(q)$ and $\delta>0$, multiplying the ball costs by $(2r)^{t-\beta(q)}$ and taking the regularizations gives
\[
 \max\{\HH_\mu^{q,t}(K),\PP_\mu^{q,t}(K)\}
 \le A_q(2\delta)^{t-\beta(q)}.
\]
For $t<\beta(q)$, the reversed comparison gives
\[
 \min\{\HH_\mu^{q,t}(K),\PP_\mu^{q,t}(K)\}
 \ge c_q(2\delta)^{t-\beta(q)}.
\]
Letting $\delta\to0$ proves that both measures are $0$ above $\beta(q)$ and $\infty$ below it. Hence $b_\mu(q)=B_\mu(q)=\beta(q)$.

For $\nu_q$-almost every $x$, its unique nonterminating address has digit frequencies $Q_j(q)$. The strong law of large numbers gives that
\[
 \lim_{n\to\infty}\frac{\log p_{x|n}}n
 =\sum_{j=0}^{m-1}Q_j(q)\log p_j.
\]
Taking logarithms in the ball-mass bounds above and using $\lim_{r\to0}(-\log r)/n=\log m$, we obtain
\[
 \lim_{r\to0}\frac{\log\mu(B(x,r))}{\log r}
 =-\frac{\sum_{j=0}^{m-1}Q_j(q)\log p_j}{\log m}
 =\alpha(q).
\]
Thus $\nu_q(E(\alpha(q)))=1$, and the regularization bounds prove the critical-value assertions on this set.

Taking logarithms in \eqref{work84:eq:balancedball}, for every $x\in E(\alpha(q))$ we get
\[
 \lim_{r\to0}\frac{\log\nu_q(B(x,r))}{\log r}
 =s:=q\alpha(q)+\beta(q)
 =-\frac{\sum_{j=0}^{m-1}Q_j(q)\log Q_j(q)}{\log m}>0.
\]
The last inequality follows from $0<Q_j(q)<1$ for every $j$. The displayed local-dimension limit and $\nu_q(E(\alpha(q)))=1$ give $\dimH E(\alpha(q))\ge s$ by the Hausdorff lower-bound argument in the proof of Theorem~\ref{work84:thm:spectrum}.

For the packing upper bound, fix $\varepsilon>0$ and define
\[
 F_N=\left\{x\in E(\alpha(q)):
 r^{\alpha(q)+\varepsilon}\le\mu(B(x,r))
 \le r^{\alpha(q)-\varepsilon}\text{ for every }0<r<1/N\right\}.
\]
These sets are Borel by continuity of the nonatomic ball masses, and $E(\alpha(q))=\bigcup_{N=1}^{\infty}F_N$. For $x\in F_N$ and $0<r<1/N$, either sign of $q$ gives $\mu(B(x,r))^q\ge r^{q\alpha(q)+|q|\varepsilon}$. For $\eta>0$ and a centered $\delta$-packing $(B(x_j,r_j))_{j\in J}$ of $F_N$ with $\delta<\min(1,1/N)$, equation~\eqref{work84:eq:balancedball} therefore yields
\[
 \sum_{j\in J}(2r_j)^{s+|q|\varepsilon+\eta}
 \le2^{q\alpha(q)+|q|\varepsilon}C_q(2\delta)^\eta
       \sum_{j\in J}\nu_q(B(x_j,r_j))
 \le2^{q\alpha(q)+|q|\varepsilon}C_q(2\delta)^\eta.
\]
Taking the packing supremum and letting $\delta\to0$ gives zero ordinary prepacking measure at exponent $s+|q|\varepsilon+\eta$. Letting $\eta\to0$ and using countable stability gives $\dimP E(\alpha(q))\le s+|q|\varepsilon$. Let $\varepsilon\to0$. Together with $\dimH\le\dimP$, this proves the two dimension equalities.

Finally, we have
\[
 \beta''(q)=\frac{\operatorname{Var}_{Q(q)}(\log p_j)}{\log m}\ge0.
\]
For every $q'\in\R$, convexity gives $q'\alpha(q)+\beta(q')\ge q\alpha(q)+\beta(q)$, with equality at $q'=q$. Hence $\beta^*(\alpha(q))=q\alpha(q)+\beta(q)$. If the probabilities are nonuniform, the variance is positive for every finite $q$, so $\alpha$ is strictly decreasing. Moreover,
\[
 \lim_{q\to\infty}\alpha(q)=-\frac{\log\max_jp_j}{\log m}\quad\text{and}\quad 
 \lim_{q\to-\infty}\alpha(q)=-\frac{\log\min_jp_j}{\log m}.
\]
These limits are distinct, and continuity gives every value strictly between them at a finite $q$.
\end{proof}

\begin{example}\label{work84:ex:balanced}
Take $m=3$ and $(p_0,p_1,p_2)=(1/4,1/2,1/4)$ for the maps $S_j(x)=(x+j)/3$. Then
\[
 \beta(q)=\frac{\log(2\,4^{-q}+2^{-q})}{\log3}\quad\text{and}\quad 
 \alpha(q)=\frac{2\,4^{-q}\log4+2^{-q}\log2}
 {(2\,4^{-q}+2^{-q})\log3}.
\]
Since $p_0=p_2$, Theorem~\ref{work84:thm:balanced} gives the critical-measure and level-set conclusions for every $q\in\R$. The derivative interval is $(\log2/\log3,\log4/\log3)$.

SOSC holds with open set $(0,1)$, whose images are the disjoint intervals $(0,1/3)$, $(1/3,2/3)$ and $(2/3,1)$. On the support $K=[0,1]$, one has $S_0(K)\cap S_1(K)=\{1/3\}$, so SSC fails. For $w=w_1\cdots w_n\in\{0,1,2\}^n$, one has
\[
 S_w(x)=3^{-n}x+3^{-n}\sum_{j=1}^nw_j3^{n-j}.
\]
Distinct words of length $n$ give distinct translations. If $L=3^{-n}<r\le3L$, each hull has length $L$ and its left endpoint lies in $L\mathbb Z$. The hull can meet $B(x,r)$ only when its left endpoint lies in $[x-r-L,x+r]$. Thus
\[
 \#\{S_w:w\in\{0,1,2\}^n,\ S_w(K)\cap B(x,r)\ne\varnothing\}
 \le\frac{2r+L}{L}+1\le8.
\]
This verifies WSC in \cite[Definition~2.3]{FL}, with $r_w<r\le r_{w^-}$ and a count of distinct maps.

The adjacent-cylinder identity in the proof of Theorem~\ref{work84:thm:balanced} gives, for any adjacent generation-$n$ intervals $I,I'$,
\[
 \frac12\le\frac{\mu(I')}{\mu(I)}\le2.
\]
The probabilities and pressure are those of the original system, and there are no repeated finite-composition maps.
\end{example}

\subsection{Answers and further questions}\label{work84:part:7}\label{work84:sec:remaining}
Theorem~\ref{work84:thm:sosc} disproves Cole's assertion in Question~1 that the critical Hausdorff measure is positive for every real $q$ under SOSC. Proposition~\ref{work84:prop:dyadicdimensions} shows that the same example still has both dimension thresholds equal to the original pressure for $q<0$. It therefore does not decide the dimension identity under SOSC for arbitrary graph-directed self-conformal measures. Under WSC, Example~\ref{work84:ex:cantor} disproves the threshold identity with the original symbolic pressure, and Example~\ref{work84:ex:distinct} disproves the spectrum formula in Question~3 at an interior derivative value with distinct first-level maps. Thus neither question has an unrestricted affirmative answer.

Theorems~\ref{work84:thm:critical} and~\ref{work84:thm:spectrum} give positive finite critical measures and the level-set formula when the merged supports satisfy strong separation and have positive diameters. Theorem~\ref{work84:thm:balanced} gives these conclusions for touching interval branches with equal endpoint probabilities, for every real $q$. Example~\ref{work84:ex:balanced} is a nonuniform system satisfying that condition. These affirmative results use the centered measures and their actual subset and countable-cover regularizations.

For general overlaps, a pressure describing the projected measures must account for the sums of probabilities of symbolic paths contributing to the same spatial region. The outgoing probabilities in \eqref{work84:eq:tilt} alone do not give such a description. In particular, a relation $S_w=S_z$ between longer paths does not by itself produce the edge classes used here; a compatible presentation and its transition probabilities require separate justification. The merged-system results exclude partial overlaps between distinct merged branches, including the obstruction in Example~\ref{work84:ex:distinct}.

\section{Proportionality of Critical Multifractal Measures under Strong Separation}\label{paper:work85}

Cole asked whether the critical multifractal centered Hausdorff and packing measures of a finite strongly connected graph-directed self-conformal system are proportional under strong separation. We answer this question affirmatively for every real parameter in every ambient dimension. We first prove an annular estimate for the original probability measures, uniformly over vertices, centers in the supports and sufficiently small radii. The proof uses normalized cylinders and $C^1$ manifolds of the smallest dimension containing the attractors. Positive mass on a sufficiently small sphere centered in an attractor would force the attractors to lie in manifolds of smaller dimension. The annular estimate gives the exact branch transformation formula for both critical measures. Ergodicity then shows that their Radon--Nikodym derivatives equal the same constant at every vertex. At $q=1$, both measures equal the original probability measure.

\subsection{The question and the results}\label{work85:part:1}
In his thesis, Cole established positive finite critical measures for finite strongly connected graph-directed self-conformal systems satisfying strong separation \cite[Section 6.4]{Cole}. His Question 4 asks whether these two Borel measures, restricted to the attractor at a vertex, are constant multiples of one another. This is stronger than comparing their total masses or proving mutual absolute continuity.

Cole's Lemmas 6.21--6.22 compare both critical measures with an auxiliary Gibbs measure. Together with the Hausdorff--packing comparison, these estimates already imply the bounded comparability asked for in Cole's Conjecture~1. They do not settle Question 4: a bounded positive Radon--Nikodym derivative need not be constant.

The precise setting and the critical exponent $\beta(q)$ are given in Section~\ref{work85:sec:setup}. Our main conclusions are as follows.

\begin{theorem}\label{work85:thm:main}
For a finite strongly connected graph-directed self-conformal system satisfying the strong separation condition of Section~\ref{work85:sec:setup}, and every $q\in\mathbb R$, there is a constant $c_q\in(0,\infty)$ such that, for every vertex $u$ and every Borel set $A\subset K_u$,
\[
\HH_{\mu_u}^{q,\beta(q)}(A)=c_q\PP_{\mu_u}^{q,\beta(q)}(A).
\]
\end{theorem}

\begin{proposition}\label{work85:prop:one}
For the systems of Theorem~\ref{work85:thm:main}, $\beta(1)=0$ and, for every vertex $u$ and every Borel set $A\subset K_u$,
\[
\HH_{\mu_u}^{1,0}(A)=\PP_{\mu_u}^{1,0}(A)=\mu_u(A).
\]
In particular, $c_1=1$.
\end{proposition}

For $q\le0$, monotonicity of the mass factor permits direct transport of covers and packings through a conformal map. For positive $q$, the same inclusions give the opposite mass inequalities. The annular estimate~\eqref{work85:eq:annular}, proved in Section~\ref{work85:sec:annular}, supplies the required estimates with factors tending to one. Its proof also handles attractors contained in lower-dimensional manifolds, so no geometric irreducibility condition is added. Section~\ref{work85:sec:covariance} establishes the exact transformation law and proves Theorem~\ref{work85:thm:main}.

\subsection{Definitions and preliminary estimates}\label{work85:part:2}\label{work85:sec:setup}

Fix $d\ge1$. Let $G=(V,E)$ be a finite strongly connected directed multigraph, so there is a directed path from any vertex to any other vertex. The initial and terminal vertices of $e\in E$ are denoted by $i(e)$ and $t(e)$, and $E_u=\{e\in E:i(e)=u\}$. For $u\in V$, choose an open connected set $U_u\subset\R^d$ and a nonempty compact seed set $J_u\subset U_u$ with $J_u=\overline{\operatorname{int}J_u}$. We use the finite conformal systems of \cite[Section 6.1]{Cole}: each $T_e:U_{t(e)}\to U_{i(e)}$ is a contracting conformal $C^{1+\gamma}$ diffeomorphism onto its image, for a common $0<\gamma<1$, and $T_e(J_{t(e)})\subset J_{i(e)}$. Norms and balls are Euclidean, and $|T'_e|$ denotes the derivative operator norm. On compact neighborhoods of the seed sets, these norms have common bounds $0<r_{\min}\le |T'_e|\le r_{\max}<1$. Choose $p_e\in(0,1)$ with $\sum_{e\in E_u}p_e=1$ for every $u\in V$.

Let $K_u\subset J_u$ be the nonempty compact attractors and let $\mu_u\in\mathcal M(\R^d)$ be their probability measures, characterized by
\[
K_u=\bigcup_{e\in E_u}T_e(K_{t(e)})
\quad\text{and}\quad
\mu_u=\sum_{e\in E_u}p_e(T_e)_*\mu_{t(e)}.
\]
Here $(T_e)_*\mu_{t(e)}(A)=\mu_{t(e)}(T_e^{-1}A)$ for Borel $A\subset\R^d$, and $\supp\mu_u=K_u$. We assume Cole's \emph{strong separation condition} (SSC): for every $u\in V$ and distinct $e,e'\in E_u$, one has
\[
\dist\bigl(T_e(J_{t(e)}),T_{e'}(J_{t(e')})\bigr)>0.
\]
In particular, the corresponding first-level attractor images have positive distance.

A finite or infinite path $e_1e_2\cdots$ is \emph{admissible} if $t(e_j)=i(e_{j+1})$ whenever both edges occur. For a finite admissible path $\tau=e_1\cdots e_n$ with $n\ge1$, write $|\tau|=n$, $i(\tau)=i(e_1)$ and $t(\tau)=t(e_n)$. Set $T_\tau=T_{e_1}\circ\cdots\circ T_{e_n}$, $p_\tau=\prod_{j=1}^np_{e_j}$, and $K_\tau=T_\tau(K_{t(\tau)})$. At length zero at $u$, take the identity map on $U_u$, weight $1$, and cylinder $K_u$.

For an infinite admissible path $\omega=e_1e_2\cdots$, put $i(\omega)=i(e_1)$ and $\omega|n=e_1\cdots e_n$ for $n\ge1$. Write $\Sigma$ for the space of these paths, $\Sigma_u=\{\omega\in\Sigma:i(\omega)=u\}$, and $[\tau]=\{\omega\in\Sigma:\omega|{\lvert\tau\rvert}=\tau\}$. Give $\Sigma$ the product topology, metrized for distinct paths by $d_\Sigma(\omega,\omega')=2^{-\ell(\omega,\omega')}$, where $\ell(\omega,\omega')$ is their common-prefix length, and set $d_\Sigma(\omega,\omega)=0$. The shift is $\sigma(e_1e_2\cdots)=e_2e_3\cdots$. For $\omega\in\Sigma_u$, the coding map $\pi_u:\Sigma_u\to K_u$ is defined by
\[
\{\pi_u(\omega)\}=\bigcap_{n=1}^{\infty}K_{\omega|n}.
\]
Under SSC, each $\pi_u$ is a homeomorphism.
SSC and the probability equations give, for every finite admissible path $\tau$ and every Borel $A\subset K_{t(\tau)}$,
\begin{equation}\label{work85:eq:cylindermass}
\mu_{i(\tau)}(T_\tau A)=p_\tau\mu_{t(\tau)}(A).
\end{equation}
For a single edge $e$, all other summands in the equation for $\mu_{i(e)}$ vanish on $T_e(K_{t(e)})$, since the branch supports are disjoint. Iteration gives the identity for paths.

For $\omega=e_1e_2\cdots\in\Sigma$, define $\phi(\omega)=\log p_{e_1}$ and $\psi(\omega)=\log|T'_{e_1}(\pi_{t(e_1)}(\sigma\omega))|$. These functions are H\"older continuous. For a continuous $f:\Sigma\to\R$ and $n\ge1$, write $S_nf(\omega)=\sum_{j=0}^{n-1}f(\sigma^j\omega)$. Its pressure is defined by
\[
P(f)=\lim_{n\to\infty}\frac1n\log\sum_{|\tau|=n}
\exp\bigl(\sup_{\omega\in[\tau]}S_nf(\omega)\bigr),
\]
where the sum is over admissible paths. In this finite setting the limit exists. For fixed $q\in\R$ and $t_1<t_2$, the bounds $\log r_{\min}\le\psi\le\log r_{\max}<0$ give
\[
(t_2-t_1)\log r_{\min}
\le P(q\phi+t_2\psi)-P(q\phi+t_1\psi)
\le(t_2-t_1)\log r_{\max}.
\]
Thus $t\mapsto P(q\phi+t\psi)$ is continuous and strictly decreasing, with limits $+\infty$ and $-\infty$ as $t\to-\infty$ and $t\to\infty$, respectively. The \emph{critical exponent} $\beta(q)$ is defined as the unique solution of $P(q\phi+\beta(q)\psi)=0$.

By \cite[Theorem 3.7 and Section 6.2]{Cole}, there are an invariant ergodic probability measure $\widehat\nu_q$ on $\Sigma$ and a constant $C_q\ge1$ with the following property. For every finite admissible path $\tau$ and $\omega\in[\tau]$, put $x=\pi_{t(\tau)}(\sigma^{|\tau|}\omega)$. Then
\begin{equation}\label{work85:eq:gibbs}
C_q^{-1}p_\tau^q|T'_\tau(x)|^{\beta(q)}
\le\widehat\nu_q([\tau])
\le C_qp_\tau^q|T'_\tau(x)|^{\beta(q)}.
\end{equation}
Strong connectivity suffices for ergodicity. For a graph of period $k$, let $\Sigma^{(0)},\ldots,\Sigma^{(k-1)}$ be its cyclic components, labelled so that $\sigma$ maps each onto the next, with indices modulo $k$. Apply the primitive finite-state Gibbs theorem to $\sigma^k$ on $\Sigma^{(0)}$ with potential $S_k(q\phi+\beta(q)\psi)$, and regard its invariant ergodic Gibbs probability $\lambda_q$ as a measure on $\Sigma$ supported on $\Sigma^{(0)}$. The cyclic average is
\[
\widehat\nu_q=\frac1k\sum_{j=0}^{k-1}(\sigma^j)_*\lambda_q.
\]
It is $\sigma$-invariant because $(\sigma^k)_*\lambda_q=\lambda_q$. If a Borel set $A\subset\Sigma$ satisfies $\sigma^{-1}A=A$, then $\widehat\nu_q(A)=\lambda_q(A)\in\{0,1\}$, so the average is ergodic.

To verify the Gibbs estimate for this average, put $f_q=q\phi+\beta(q)\psi$. The induced pressure on each cyclic component is $kP(f_q)=0$. For $\omega\in\Sigma^{(0)}$ and $n\ge1$, choose consecutive multiples $n_-,n_+$ of $k$ with $n_-\le n\le n_+$ and $n_+-n_-\le k$. Then
\[
[\omega|n_+]\subset[\omega|n]\subset[\omega|n_-]\quad\text{and}\quad
|S_{n_\pm}f_q(\omega)-S_nf_q(\omega)|\le k\|f_q\|_\infty.
\]
Here the length-zero cylinder is $\Sigma^{(0)}$ and $S_0f_q=0$. The Gibbs estimates at multiples of $k$ therefore give $B_q\ge1$ such that
\[
B_q^{-1}e^{S_nf_q(\omega)}
\le\lambda_q([\omega|n])\le B_qe^{S_nf_q(\omega)}.
\]
If $[\tau]\subset\Sigma^{(j)}$ and $\omega\in[\tau]$, let $\mathcal A_j(\tau)$ be the admissible paths $\alpha$ of length $j$ starting in cyclic class $0$ and satisfying $t(\alpha)=i(\tau)$. For $j=0$, use the single empty prefix. Every vertex has an incoming edge, so $1\le|\mathcal A_j(\tau)|\le |E|^j$, and
\[
\widehat\nu_q([\tau])
=\frac1k\sum_{\alpha\in\mathcal A_j(\tau)}\lambda_q([\alpha\tau]).
\]
For every $\alpha\in\mathcal A_j(\tau)$, we have 
\[
S_{j+|\tau|}f_q(\alpha\omega)=S_jf_q(\alpha\omega)+S_{|\tau|}f_q(\omega)\quad\text{and}\quad|S_jf_q(\alpha\omega)|\le k\|f_q\|_\infty.
\]
Thus
\[
\frac{e^{-k\|f_q\|_\infty}}{kB_q}e^{S_{|\tau|}f_q(\omega)}
\le\widehat\nu_q([\tau])
\le\frac{|E|^{k-1}B_qe^{k\|f_q\|_\infty}}k e^{S_{|\tau|}f_q(\omega)}.
\]
Since $S_{|\tau|}\phi(\omega)=\log p_\tau$ and $S_{|\tau|}\psi(\omega)=\log|T'_\tau(x)|$ for the terminal point $x$ in \eqref{work85:eq:gibbs}, this proves that estimate with an adjusted constant independent of $\tau$.

For $u\in V$ and Borel $A\subset\R^d$, define the finite measure
\[
\nu_{q,u}(A)=\widehat\nu_q\{\omega\in\Sigma_u:\pi_u(\omega)\in A\}.
\]
For every nonempty finite path $\tau$ with $i(\tau)=u$, injective coding and \eqref{work85:eq:gibbs} give $\nu_{q,u}(K_\tau)=\widehat\nu_q([\tau])>0$. The cylinders form a basis of $K_u$, so $\supp\nu_{q,u}=K_u$ and $\nu_{q,u}(K_u)=\widehat\nu_q(\Sigma_u)>0$. The measures $\nu_{q,u}$ are not normalized separately.

\begin{definition}\label{work85:def:measures}
We use the multifractal measures of Definition~\ref{work84:def:measures}.
For $q\in\R$ and $u\in V$, write
\[
H_u=\HH_{\mu_u}^{q,\beta(q)}|_{K_u}\quad\text{and}\quad
P_u=\PP_{\mu_u}^{q,\beta(q)}|_{K_u}
\]
for the critical restrictions.
\end{definition}

The following estimates compare distances and cylinder diameters with derivative norms and give a lower bound for the distance between distinct child cylinders; see \cite[Lemma 6.5, Corollary 6.6 and Lemma 6.19]{Cole}. We give a proof using local differential estimates.

\begin{lemma}\label{work85:lem:geometry}
There are constants $D\ge1$, $c_0>0$ and $C_0\ge1$ such that, for every finite admissible path $\tau$, every $x,y,z\in K_{t(\tau)}$ and every admissible extension $\alpha$ of $\tau$,
\begin{equation}\label{work85:eq:distortion}
\begin{gathered}
D^{-1}|T'_\tau(z)|\,|x-y|\le |T_\tau(x)-T_\tau(y)|\le D|T'_\tau(z)|\,|x-y|,\\
c_0r_{\min}^{|\alpha|}\diam K_\tau\le\diam K_{\tau\alpha}
\le C_0r_{\max}^{|\alpha|}\diam K_\tau.
\end{gathered}
\end{equation}
There is also $a\in(0,1)$ such that, for every $\tau$ and distinct $e,e'\in E_{t(\tau)}$, one has
\begin{equation}\label{work85:eq:separation}
\dist(K_{\tau e},K_{\tau e'})\ge a\diam K_\tau.
\end{equation}
\end{lemma}
\begin{proof}
Choose $\rho>0$ so that each compact neighborhood $J_u^\rho=\{x:\dist(x,J_u)\le\rho\}$ lies in $U_u$. Finiteness and $C^{1+\gamma}$ regularity give $m>0$, $\theta<1$ and $L<\infty$ such that, for every $e\in E$ and $x,y\in J_{t(e)}^\rho$,
\[
m\le |T'_e(x)|\le\theta\quad\text{and}\quad
\|T'_e(x)-T'_e(y)\|\le L|x-y|^\gamma.
\]
Choose $0<\delta\le\rho$ with $(L/m)\delta^\gamma\le1/2$. The finite contracting system has uniformly shrinking cylinders, so choose $n_0\ge1$ such that $\diam K_\alpha\le\delta$ for every $|\alpha|=n_0$.

Let $C\subset K_{t(e)}$ have diameter $s\le\delta$, and let $x,y,z\in C$ with $x\ne y$. The segment $[x,y]$ lies in $J_{t(e)}^\rho$. Integrating $T'_e-T'_e(z)$ along $[x,y]$ gives that 
\[
|T_e(x)-T_e(y)-T'_e(z)(x-y)|\le Ls^\gamma|x-y|.
\]
Since $T'_e(z)$ is conformal, we have 
\[
1-\frac Lm s^\gamma
\le\frac{|T_e(x)-T_e(y)|}{|T'_e(z)|\,|x-y|}
\le1+\frac Lm s^\gamma.
\]
The upper derivative bound also gives $\diam T_e(C)\le\theta s$.

For the finitely many paths $\alpha$ of length at most $n_0$, there is $D_0\ge1$ such that, for $x,y,z\in K_{t(\alpha)}$ with $x\ne y$,
\[
D_0^{-1}\le
\frac{|T_\alpha(x)-T_\alpha(y)|}{|T'_\alpha(z)|\,|x-y|}
\le D_0.
\]
Indeed, uniform differentiability and the positive minimum derivative norm give the bounds near $x=y$. For pairs bounded away from the diagonal, they follow from injectivity and compactness. The derivative norm at $z$ has positive finite bounds on the compact support.

Now let $|\tau|=n_0+k$ with $k\ge1$. After applying the length-$n_0$ suffix of $\tau$, the successive images have diameters at most $\delta\theta^j$ for $0\le j<k$. Put $a_j=(L/m)\delta^\gamma\theta^{j\gamma}$. Multiplying the single-edge inequalities along the preceding edges and using multiplicativity of conformal derivative norms gives that 
\[
D_0^{-1}\prod_{j=0}^{k-1}(1-a_j)
\le\frac{|T_\tau(x)-T_\tau(y)|}{|T'_\tau(z)|\,|x-y|}
\le D_0\prod_{j=0}^{k-1}(1+a_j).
\]
Here $0\le a_j\le1/2$ and $\sum_{j=0}^{k-1}a_j\le(L/m)\delta^\gamma/(1-\theta^\gamma)$. The inequalities $\log(1-a_j)\ge-2a_j$ and $\log(1+a_j)\le a_j$ show that one may take
\[
D=D_0\exp\left(\frac{2(L/m)\delta^\gamma}{1-\theta^\gamma}\right).
\]
This proves the first line of \eqref{work85:eq:distortion}; for $x=y$ it is immediate, and paths of length at most $n_0$ are already covered by $D_0$.

Each attractor $K_u$ has positive diameter: $p_e<1$ and $\sum_{e\in E_u}p_e=1$ give $|E_u|\ge2$, and the nonempty first-level attractor images are separated. For an admissible extension $\alpha$ of $\tau$, apply the first line of \eqref{work85:eq:distortion} on $K_{t(\tau)}$ and its subcylinder $K_\alpha$ to obtain
\[
D^{-2}\frac{\diam K_\alpha}{\diam K_{t(\tau)}}
\le\frac{\diam K_{\tau\alpha}}{\diam K_\tau}
\le D^2\frac{\diam K_\alpha}{\diam K_{t(\tau)}}.
\]
For $|\alpha|\ge1$, the derivative bounds along $\alpha$ and the same distance estimate give
\[
D^{-1}r_{\min}^{|\alpha|}\diam K_{t(\alpha)}
\le\diam K_\alpha
\le Dr_{\max}^{|\alpha|}\diam K_{t(\alpha)}.
\]
Since the finitely many attractors $K_u$ have positive diameters, we can choose $c_0,C_0$ in the second line of \eqref{work85:eq:distortion}; the case $|\alpha|=0$ follows from $K_{\tau\alpha}=K_\tau$.

Finally, for distinct $e,e'\in E_{t(\tau)}$, the first line of \eqref{work85:eq:distortion} gives that
\[
\frac{\dist(K_{\tau e},K_{\tau e'})}{\diam K_\tau}
\ge D^{-2}\frac{\dist(K_e,K_{e'})}{\diam K_{t(\tau)}}.
\]
Choose $a\in(0,1)$ no larger than the minimum of the finitely many positive ratios on the right. This proves \eqref{work85:eq:separation}.
\end{proof}

\begin{lemma}\label{work85:lem:ball}
For each fixed $q\in\R$, there are $C\ge1$ and $r_0>0$ such that, for every $u\in V$, $x\in K_u$ and $0<r<r_0$,
\begin{equation}\label{work85:eq:ballcost}
C^{-1}\nu_{q,u}(B(x,r))\le\mu_u(B(x,r))^q(2r)^{\beta(q)}
\le C\nu_{q,u}(B(x,r)).
\end{equation}
Both $\mu_u$ and $\nu_{q,u}$ are doubling on their supports, uniformly over vertices. Moreover, for every $u\in V$ and Borel $A\subset K_u$, we have 
\begin{equation}\label{work85:eq:comparison}
C^{-1}\nu_{q,u}(A)\le H_u(A)\le P_u(A)\le C\nu_{q,u}(A).
\end{equation}
\end{lemma}
\begin{proof}
Fix $q\in\R$, put $t=\beta(q)$ and $p_{\min}=\min_{e\in E}p_e>0$, and take $C_q$ from \eqref{work85:eq:gibbs}. For $k\ge1$, set
\[
b_k=C_q^{-2}\min\{1,p_{\min}^{kq}\}\min\{1,r_{\min}^{kt}\}>0.
\]
Let $\alpha$ be a nonempty admissible extension of $\tau$ with $|\alpha|\le k$. For $\omega\in[\tau\alpha]$, put $y=\pi_{t(\alpha)}(\sigma^{|\tau\alpha|}\omega)$. For $\tau$ and the same $\omega$, the terminal point is $T_\alpha(y)$, and the chain rule gives $|T'_{\tau\alpha}(y)|=|T'_\tau(T_\alpha(y))|\,|T'_\alpha(y)|$. Applying \eqref{work85:eq:gibbs} to $\tau\alpha$ and $\tau$ therefore gives
\[
\frac{\widehat\nu_q([\tau\alpha])}{\widehat\nu_q([\tau])}
\ge C_q^{-2}p_\alpha^q|T'_\alpha(y)|^t\ge b_k.
\]
The last inequality uses $p_{\min}^k\le p_\alpha\le1$ and $r_{\min}^k\le|T'_\alpha(y)|\le1$, and allows either sign of $q,t$. For an empty extension the ratio is $1$, so the same bound holds.

Choose $0<r_0<a\min_{u\in V}\diam K_u$. For $u\in V$, $x=\pi_u(\omega)$ and $0<r<r_0$, write $B=B(x,r)$ and let $n$ be the first index with $\diam K_{\omega|n}\le r/a$. If $y\in K_u$ lies outside this cylinder, its code first differs from $\omega$ after a common prefix of length $j<n$. It follows from \eqref{work85:eq:separation} that $|x-y|\ge a\diam K_{\omega|j}>r$. Consequently
\[
K_u\cap B\subset K_{\omega|n}\quad\text{and}\quad
\frac{c_0r_{\min}}a r\le\diam K_{\omega|n}\le\frac ra.
\]
The lower diameter bound follows by applying \eqref{work85:eq:distortion} to this cylinder and its parent.

Choose $N\ge1$ with $C_0r_{\max}^N\le a$, and let $m$ be the first index with $\diam K_{\omega|m}\le r$. Since
\[
\diam K_{\omega|(n+N)}
\le C_0r_{\max}^N\diam K_{\omega|n}\le r,
\]
the stopping choices give $n\le m\le n+N$. Put $\tau=\omega|n$. The inner and outer cylinders give
\[
K_{\omega|m}\subset B\cap K_u\subset K_\tau,
\quad 
p_{\min}^N\le\frac{\mu_u(B)}{p_\tau}\le1\quad\text{and}\quad
b_N\le\frac{\nu_{q,u}(B)}{\widehat\nu_q([\tau])}\le1.
\]
The bounds for the two mass ratios follow from \eqref{work85:eq:cylindermass}, injective coding, and the extension bound above.

Set $z=\pi_{t(\tau)}(\sigma^n\omega)$ and $\lambda_\tau=|T'_\tau(z)|$. The distance estimate in \eqref{work85:eq:distortion} gives that 
\[
D^{-1}\frac{\diam K_\tau}{\diam K_{t(\tau)}}
\le\lambda_\tau\le D\frac{\diam K_\tau}{\diam K_{t(\tau)}}.
\]
The stopping bounds and the positive diameters of the finitely many attractors therefore give positive upper and lower bounds for $\lambda_\tau/r$. Now
\[
\frac{\mu_u(B)^q(2r)^t}{\nu_{q,u}(B)}
=\left(\frac{\mu_u(B)}{p_\tau}\right)^q
 \left(\frac{2r}{\lambda_\tau}\right)^t
 \frac{p_\tau^q\lambda_\tau^t}{\widehat\nu_q([\tau])}
 \frac{\widehat\nu_q([\tau])}{\nu_{q,u}(B)}.
\]
Every factor has positive upper and lower bounds independent of $u,x,r$, by the preceding estimates and \eqref{work85:eq:gibbs}. This proves \eqref{work85:eq:ballcost} for every real $q$.

To prove doubling for $2r<r_0$, let $n_2$ be the first index with $\diam K_{\omega|n_2}\le2r/a$. Choose $N_2\ge1$ with $C_0r_{\max}^{N_2}\le1/2$. Then $n_2\le n\le n_2+N_2$, since $\diam K_{\omega|(n_2+N_2)}\le C_0r_{\max}^{N_2}(2r/a)\le r/a$. Since $m-n\le N$ and $n-n_2\le N_2$, we have $p_{\omega|m}\ge p_{\min}^{N+N_2}p_{\omega|n_2}$ and
\[
\widehat\nu_q([\omega|m])
\ge b_N\widehat\nu_q([\omega|n])
\ge b_Nb_{N_2}\widehat\nu_q([\omega|n_2]).
\]
The inclusions $K_{\omega|m}\subset B(x,r)\cap K_u$ and $B(x,2r)\cap K_u\subset K_{\omega|n_2}$ give
\[
\frac{\mu_u(B(x,2r))}{\mu_u(B(x,r))}
\le p_{\min}^{-(N+N_2)}\quad\text{and}\quad
\frac{\nu_{q,u}(B(x,2r))}{\nu_{q,u}(B(x,r))}
\le(b_Nb_{N_2})^{-1}.
\]
By compactness, full support and the finiteness of $V$,
\[
\inf_{u\in V,\,x\in K_u}
\min\{\mu_u(B(x,r_0/2)),\nu_{q,u}(B(x,r_0/2))\}>0.
\]
Their total masses are finite, so the doubling bounds extend to $r\ge r_0/2$ as well.

For every Borel $A\subset K_u$ and every centered cover $(B(x_j,r_j))_{j\in I}$ of $A$ with $r_j<r_0$, \eqref{work85:eq:ballcost} gives that 
\[
\sum_{j\in I}\mu_u(B(x_j,r_j))^q(2r_j)^t
\ge C^{-1}\sum_{j\in I}\nu_{q,u}(B(x_j,r_j))
\ge C^{-1}\nu_{q,u}(A).
\]
Taking the covering infimum and the limit as $\delta\to0$, we obtain $\overline{\mathscr{H}}_{\mu_u}^{q,t}(A)\ge C^{-1}\nu_{q,u}(A)$. The first inequality in \eqref{work85:eq:comparison} follows by taking the subset supremum. The inequality $H_u\le P_u$ is the Hausdorff--packing comparison for doubling probability measures \cite[Theorem 4.12]{Cole}; for $q\le0$ it does not require doubling.

For compact $A\subset K_u$ and $0<\delta<r_0$, set $A_\delta=\{y\in\R^d:\dist(y,A)\le\delta\}$. Every centered $\delta$-packing $(B(x_j,r_j))_{j\in I}$ satisfies $\bigcup_{j\in I}B(x_j,r_j)\subset A_\delta$. Disjointness and \eqref{work85:eq:ballcost} give
\[
\begin{aligned}
\sum_{j\in I}\mu_u(B(x_j,r_j))^q(2r_j)^t
&\le C\sum_{j\in I}\nu_{q,u}(B(x_j,r_j))\\
&=C\nu_{q,u}\!\left(\bigcup_{j\in I}B(x_j,r_j)\right)
\le C\nu_{q,u}(A_\delta).
\end{aligned}
\]
Thus $\overline{\mathscr{P}}_{\mu_u,\delta}^{q,t}(A)\le C\nu_{q,u}(A_\delta)$ and
\[
P_u(A)\le\overline{\mathscr{P}}_{\mu_u}^{q,t}(A)
\le C\lim_{\delta\to0}\nu_{q,u}(A_\delta)=C\nu_{q,u}(A).
\]
In particular $P_u(K_u)<\infty$. Inner regularity of finite Borel measures on the compact metric space $K_u$ extends the last bound to every Borel $A\subset K_u$. This proves \eqref{work85:eq:comparison}.
\end{proof}

\subsection{Uniform estimates for annuli}\label{work85:part:3}\label{work85:sec:annular}

The proof uses normalized cylinders and tangent planes, as in \cite[Lemma 2.2 and Theorem 2.3]{Kaenmaki}. Here the density argument applies to the original graph-directed probability measures through the exact cylinder identity \eqref{work85:eq:cylindermass}. It assumes neither that these are Hausdorff measures nor that the attractors are geometrically irreducible.

\begin{definition}\label{work85:def:annular}
For the family $(\mu_u)_{u\in V}$, consider the following condition: there are $r_0>0$ and a function $\eta:(0,1/2)\to[0,\infty)$ with $\lim_{\varepsilon\to0}\eta(\varepsilon)=0$ such that, for every $u\in V$, $x\in K_u$, $0<r<r_0$ and $0<\varepsilon<1/2$, one has
\begin{equation}\label{work85:eq:annular}
\mu_u\bigl(B(x,(1+\varepsilon)r)\setminus B(x,(1-\varepsilon)r)\bigr)
\le\eta(\varepsilon)\mu_u(B(x,r)).
\end{equation}
\end{definition}

\begin{lemma}\label{work85:lem:normalized}
For every vertex $v$, there is a neighborhood $W_v$ of $K_v$ with the following property. Let $\tau_n$ be paths terminating at $v$, set $s_n=\diam K_{\tau_n}$, and choose $b_n\in K_{\tau_n}$. For $x\in W_v$, define
\[
F_n(x)=\frac{T_{\tau_n}(x)-b_n}{s_n}.
\]
A subsequence converges in $C^1$ on $W_v$ to a map $F$ which is a $C^1$ diffeomorphism on a neighborhood of $K_v$. Its derivative is conformal and nonzero there.
\end{lemma}
\begin{proof}
Write $K_v^h=\{x:\dist(x,K_v)\le h\}$. Choose $\rho>0$ so that the compact sets $K_v^{2\rho}$ lie in the map domains. On these sets, the derivatives have common bounds $0<m\le|T'_e|\le\theta<1$ and a common $\gamma$-H\"older constant $L$. For $x\in K_{t(e)}^\rho$, choose a nearest $z\in K_{t(e)}$. Integration on $[x,z]$ gives that 
\[
\dist(T_e(x),K_{i(e)})\le|T_e(x)-T_e(z)|
\le\theta\dist(x,K_{t(e)}).
\]
Thus every composition terminating at $v$ is defined on $K_v^\rho$. If $x,y\in K_v^\rho$ and $|x-y|<\rho$, each segment joining their images under the rightmost edges lies in the corresponding $2\rho$-neighborhood. After $j$ such edges the distance is at most $\theta^j|x-y|$.

For $\tau=e_1\cdots e_n$, set $A_0(x)=T'_{e_n}(x)$. For $1\le j<n$, put
\[
A_j(x)=T'_{e_{n-j}}\!\left(T_{e_{n-j+1}}\circ\cdots\circ T_{e_n}(x)\right).
\]
For $0\le j<n$, write $\lambda_j(x)=|A_j(x)|$. For the close pairs just considered,
\[
|A_j(x)-A_j(y)|\le L\theta^{j\gamma}|x-y|^\gamma
\]
and
\[
|\log\lambda_j(x)-\log\lambda_j(y)|
\le\frac Lm\theta^{j\gamma}|x-y|^\gamma.
\]
Since $T'_\tau(x)=A_{n-1}(x)\cdots A_0(x)$, subtraction of the two products gives that 
\[
\begin{aligned}
T'_\tau(x)-T'_\tau(y)
=\sum_{j=0}^{n-1}&A_{n-1}(x)\cdots A_{j+1}(x)\bigl(A_j(x)-A_j(y)\bigr)\cdot A_{j-1}(y)\cdots A_0(y).
\end{aligned}
\]
Empty products are identity maps. Divide by $|T'_\tau(y)|$ and use multiplicativity of conformal derivative norms to obtain
\begin{equation}\label{work85:eq:normalizedderivative}
\begin{aligned}
\frac{|T'_\tau(x)-T'_\tau(y)|}{|T'_\tau(y)|}
&\le\sum_{j=0}^{n-1}
 \frac{|A_j(x)-A_j(y)|}{\lambda_j(y)}
 \prod_{h=j+1}^{n-1}\frac{\lambda_h(x)}{\lambda_h(y)}\\
&\le\exp\left(\frac{L|x-y|^\gamma}{m(1-\theta^\gamma)}\right)
 \frac Lm|x-y|^\gamma\sum_{j=0}^{n-1}\theta^{j\gamma}
 \le C|x-y|^\gamma.
\end{aligned}
\end{equation}

By the distance estimate in \eqref{work85:eq:distortion} and the positivity of the finitely many diameters $\diam K_u$, there are $c,C>0$ such that, for every path $\tau$ terminating at $v$ and $z\in K_v$,
\[
c\le\frac{|T'_\tau(z)|}{\diam K_\tau}\le C.
\]
Choose $0<h<\rho/2$ small enough that the right side of \eqref{work85:eq:normalizedderivative} is at most $1/2$ whenever $|x-y|\le h$. Comparison with a nearest point of $K_v$ gives positive upper and lower bounds for $|T'_\tau(x)|/\diam K_\tau$ on $K_v^h$, uniformly in $\tau$. Equation~\eqref{work85:eq:normalizedderivative} then gives uniform H\"older bounds for the normalized derivatives at close pairs in $K_v^h$; their uniform norm bound handles the remaining pairs.

For $z\in K_v$, $|F_n(z)|\le1$ because $b_n,T_{\tau_n}(z)\in K_{\tau_n}$. Since $2h<\rho$, comparison with a nearest support point in \eqref{work85:eq:normalizedderivative} also bounds $|T'_\tau(x)|/\diam K_\tau$ above uniformly on $K_v^{2h}$. If $x,y\in K_v^h$ and $|x-y|<h$, then $[x,y]\subset K_v^{2h}$, so segment integration gives $|F_n(x)-F_n(y)|\le C|x-y|$. Integration from a nearest support point also gives $|F_n(x)|\le1+Ch$ on $K_v^h$. The maps and their derivatives are therefore uniformly bounded and equicontinuous on $K_v^h$. Arzel\`a--Ascoli, followed by restriction to $W_v=\{x:\dist(x,K_v)<h/2\}$, gives a subsequence converging in $C^1$ on $W_v$.

The limit derivative is conformal and bounded away from $0$, so $F$ is locally a diffeomorphism. The first line of \eqref{work85:eq:distortion} also gives $|F(x)-F(y)|\ge c|x-y|$ for $x,y\in K_v$. Hence $F$ is injective on $K_v$. If it were not injective on any neighborhood of $K_v$, there would be distinct $x_j,y_j\in W_v$ with distances to $K_v$ tending to $0$ and $F(x_j)=F(y_j)$. After passing to a subsequence, we would have $x_j\to x$ and $y_j\to y$ for some $x,y\in K_v$, with $F(x)=F(y)$ and hence $x=y$. This contradicts local injectivity near $x$. Thus $F$ is a $C^1$ diffeomorphism on some neighborhood of $K_v$.
\end{proof}

\begin{lemma}\label{work85:lem:carrier}
Suppose that, at one vertex $u$, a Borel subset of $K_u$ of positive $\mu_u$-measure lies in an embedded $C^1$ manifold of dimension $\ell$. Then, for every vertex $v$, $K_v$ lies in an embedded $C^1$ manifold of dimension $\ell$ defined on a neighborhood of $K_v$.
\end{lemma}
\begin{proof}
Choose a manifold chart in which the given Borel subset has positive measure, and denote its intersection with this chart by $A$. The cylinder partitions generate the Borel sets of $K_u$, since their diameters tend to $0$ and SSC gives injective coding. The martingale density theorem therefore gives $x\in A$, with code $\omega$, such that
\begin{equation}\label{work85:eq:cylinderdensity}
\lim_{n\to\infty}\frac{\mu_u(A\cap K_{\omega|n})}{p_{\omega|n}}=1.
\end{equation}
Choose $n_j\to\infty$ for which all paths $\omega|n_j$ terminate at the same vertex $v$, and put $s_j=\diam K_{\omega|n_j}$. By Lemma~\ref{work85:lem:normalized}, a further subsequence of the maps
\[
F_j(y)=\frac{T_{\omega|n_j}(y)-x}{s_j}
\]
converges in $C^1$ near $K_v$ to a diffeomorphism $F$.

Let $L$ be the linear tangent $\ell$-plane to the manifold at $x$. For each $j$, define the Borel set
\[
A_j=\{y\in K_v:T_{\omega|n_j}(y)\in A\}.
\]
It follows from \eqref{work85:eq:cylindermass} and \eqref{work85:eq:cylinderdensity} that
\[
\mu_v(A_j)=\frac{\mu_u(A\cap K_{\omega|n_j})}{p_{\omega|n_j}},\quad\text{and}\quad \lim_{j\to\infty}\mu_v(A_j)=1.
\]
Set
\[
d_j=\frac1{s_j}\sup_{z\in A\cap B(x,s_j)}\dist(z-x,L).
\]
The local $C^1$ graph at $x$ and $s_j\to0$ give $\lim_{j\to\infty}d_j=0$. For every $y\in A_j$, $T_{\omega|n_j}(y)\in A\cap B(x,s_j)$, so
\[
\dist(F_j(y),L)
=\frac{\dist(T_{\omega|n_j}(y)-x,L)}{s_j}\le d_j.
\]

For $\delta>0$, set $E_\delta=\{y\in K_v:\dist(F(y),L)\le\delta\}$. Uniform convergence on $K_v$ gives $A_j\subset E_\delta$ whenever $d_j+\sup_{y\in K_v}|F_j(y)-F(y)|\le\delta$. Hence
\[
1\ge\mu_v(E_\delta)\ge\lim_{j\to\infty}\mu_v(A_j)=1.
\]
The sets $E_\delta$ decrease to $K_v\cap F^{-1}L$ as $\delta\to0$. Continuity from above gives $\mu_v(K_v\cap F^{-1}L)=1$. Since $\mu_v$ has full support and $F^{-1}L$ is closed relative to the domain of $F$, it follows that $F(K_v)\subset L$.

Choose a neighborhood $W$ of $K_v$ on which $F$ is a diffeomorphism. For any other vertex $w$, choose an admissible path $\alpha$ from $v$ to $w$. The open set $T_\alpha^{-1}(W)$ contains $K_w$, because $T_\alpha(K_w)\subset K_v$. On this set, define
\[
M_w=\{y\in T_\alpha^{-1}(W):F(T_\alpha(y))\in L\}.
\]
The map $F\circ T_\alpha$ is a diffeomorphism on its domain, so $M_w$ is an embedded $C^1$ $\ell$-manifold containing $K_w$. At $v$ itself, use $F^{-1}L\cap W$. This proves the conclusion at every vertex.
\end{proof}

\begin{lemma}\label{work85:lem:allannular}
The probability measures $(\mu_u)_{u\in V}$ satisfy Definition~\ref{work85:def:annular} in every ambient dimension.
\end{lemma}
\begin{proof}
Let $k\in\{0,\ldots,d\}$ be the smallest dimension for which every $K_u$ is contained in an embedded $C^1$ $k$-manifold $M_u$ defined near $K_u$. Such a dimension exists because $k=d$ satisfies this condition. For $u\in V$, $\omega\in\Sigma_u$ and $n\ge1$,
\[
\mu_u(\{\pi_u(\omega)\})\le p_{\omega|n}\le p_{\max}^n\quad\text{and}\quad p_{\max}=\max_{e\in E}p_e<1.
\]
Letting $n\to\infty$ shows that every $\mu_u$ is nonatomic. A compact subset of a $0$-dimensional embedded manifold is finite, so $\mu_u(K_u)=1$ implies $k\ge1$.

For $x\in M_u$, regard $T_xM_u$ as a linear subspace through the origin. Finitely many $C^1$ graph charts covering the compact supports give $R_*>0$ and a nondecreasing modulus $\omega$ with $\lim_{h\to0}\omega(h)=0$ such that, for $u\in V$ and $x,z\in K_u$ with $0<|z-x|<2R_*$,
\begin{equation}\label{work85:eq:chordtangent}
\begin{gathered}
\dist(z-x,T_xM_u)\le\omega(|z-x|)|z-x|,\\
|\operatorname{proj}_{T_zM_u}(z-x)|\ge\tfrac12|z-x|.
\end{gathered}
\end{equation}
Here $\operatorname{proj}$ denotes orthogonal projection. In a graph chart $a\mapsto(a,g(a))$, write $x=(a,g(a))$ and $z=(b,g(b))$, with $[a,b]$ in the chart domain. Since $(b-a,Dg(a)(b-a))\in T_xM_u$,
\[
\begin{aligned}
\dist(z-x,T_xM_u)
&\le |g(b)-g(a)-Dg(a)(b-a)|\\
&\le \sup_{0\le s\le1}\|Dg(a+s(b-a))-Dg(a)\|\,|b-a|.
\end{aligned}
\]
Choose finitely many such charts with smaller domains covering the compact supports. Uniform continuity of their derivatives and $|b-a|\le|z-x|$ give the first estimate for all sufficiently close pairs. Interchanging $x,z$, and shrinking $R_*$ so that $\omega(2R_*)\le1/2$, gives
\[
\begin{aligned}
|\operatorname{proj}_{T_zM_u}(z-x)|^2
&=|z-x|^2-\dist(z-x,T_zM_u)^2\\
&\ge(1-\omega(|z-x|)^2)|z-x|^2\ge\tfrac14|z-x|^2.
\end{aligned}
\]

Fix $x\in K_u$ and $0<R<2R_*$. For $z\in K_u\cap\partial B(x,R)$, the derivative of the squared distance restricted to $M_u$ satisfies
\[
\left\|D\bigl(|\cdot-x|^2|_{M_u}\bigr)_z\right\|
=2|\operatorname{proj}_{T_zM_u}(z-x)|\ge R>0.
\]
By the implicit function theorem, $M_u\cap\partial B(x,R)$ is a $(k-1)$-manifold near each such support point. If the sphere had positive $\mu_u$-measure, one of these charts would have positive measure. By Lemma~\ref{work85:lem:carrier}, every attractor would then lie in a $(k-1)$-manifold, contrary to the choice of $k$. Thus, for every $u\in V$, $x\in K_u$ and $0<R<2R_*$,
\begin{equation}\label{work85:eq:spherenull}
\mu_u(\partial B(x,R))=0.
\end{equation}

Choose $r_0<R_*$ below half the radius cutoff of Lemma~\ref{work85:lem:ball}. For $0<\varepsilon<1/2$, set
\[
\eta(\varepsilon)=\sup_{\substack{u\in V,\ x\in K_u\\0<r<r_0}}
\frac{\mu_u(B(x,(1+\varepsilon)r)\setminus B(x,(1-\varepsilon)r))}
{\mu_u(B(x,r))}.
\]
The denominators are positive. Doubling gives $0\le\eta(\varepsilon)\le C$, and the shell inclusions make $\eta$ nondecreasing. Suppose that $\lim_{\varepsilon\to0}\eta(\varepsilon)>0$. Since $V$ is finite, we can choose $c>0$, a vertex $u$, centers $x_n\in K_u$, radii $0<r_n<r_0$, and $\varepsilon_n\in(0,1/2)$ with $\varepsilon_n\to0$ such that
\[
E_n=B(x_n,(1+\varepsilon_n)r_n)\setminus B(x_n,(1-\varepsilon_n)r_n)\quad\text{and}\quad\mu_u(E_n)\ge c\mu_u(B(x_n,r_n)).
\]
Compactness permits a further subsequence with $x_n\to x\in K_u$ and $r_n\to r\in[0,r_0]$.

If $r>0$, then $B(x,r/2)\subset B(x_n,r_n)$ for large $n$. Put $e_n=|x_n-x|+|r_n-r|+\varepsilon_nr_n$, so $\lim_{n\to\infty}e_n=0$ and
\[
E_n\subset\{z\in\R^d:||z-x|-r|\le e_n\}.
\]
Consequently, we have 
\[
\mu_u(\partial B(x,r))
=\lim_{h\to0}\mu_u\{z\in\R^d:||z-x|-r|\le h\}
\ge c\mu_u(B(x,r/2))>0,
\]
contradicting \eqref{work85:eq:spherenull}.

Suppose $r=0$. Discard finitely many terms so that $2r_n<a\min_{w\in V}\diam K_w$. Write $x_n=\pi_u(\omega^{(n)})$, and choose the stopping prefixes
\[
m_n=\min\{m\ge1:\diam K_{\omega^{(n)}|m}\le2r_n/a\}\quad\text{and}\quad \tau_n=\omega^{(n)}|m_n.
\]
The separation argument in Lemma~\ref{work85:lem:ball} gives $K_u\cap B(x_n,2r_n)\subset K_{\tau_n}$. Put $s_n=\diam K_{\tau_n}$. By the stopping choice and \eqref{work85:eq:distortion}, we have 
\[
\frac{2c_0r_{\min}}a\le\frac{s_n}{r_n}\le\frac2a.
\]
Choose $N_0\ge1$ with $C_0r_{\max}^{N_0}\le a/2$, and extend $\tau_n$ by $N_0$ edges along $\omega^{(n)}$ to obtain $\tau_n\alpha_n$. Then
\[
\diam K_{\tau_n\alpha_n}\le C_0r_{\max}^{N_0}s_n\le r_n\quad\text{and}\quad K_{\tau_n\alpha_n}\subset B(x_n,r_n).
\]
By \eqref{work85:eq:cylindermass}, one may take $c_1=(\min_{e\in E}p_e)^{N_0}>0$ in
\begin{equation}\label{work85:eq:shellancestor}
K_u\cap B(x_n,2r_n)\subset K_{\tau_n}\quad\text{and}\quad
\mu_u(B(x_n,r_n))\ge p_{\tau_n\alpha_n}\ge c_1p_{\tau_n}.
\end{equation}

Pass to a subsequence for which every $\tau_n$ terminates at the same vertex $v$. Lemma~\ref{work85:lem:normalized} gives a further subsequence for which the maps, defined near $K_v$ by
\[
F_n(y)=\frac{T_{\tau_n}(y)-x_n}{s_n},
\]
converge in $C^1$ to a diffeomorphism $F$ near $K_v$. The bounds on $s_n/r_n$ allow us to pass to a further subsequence such that $R=\lim_{n\to\infty}r_n/s_n\in(0,\infty)$. Let $L_n=T_{x_n}M_u$ and $L=T_xM_u$. Since $x_n\to x$ and $M_u$ is $C^1$, the orthogonal projections onto $L_n$ converge to the projection onto $L$. Moreover, \eqref{work85:eq:chordtangent} gives that
\[
\sup_{y\in K_v}\dist(F_n(y),L_n)\le\omega(s_n),
\]
because $|T_{\tau_n}(y)-x_n|\le s_n$. Since $|F_n(y)|\le1$ on $K_v$,
\[
\begin{aligned}
\sup_{y\in K_v}\dist(F(y),L)
\le{}\sup_{y\in K_v}|F(y)-F_n(y)|+\omega(s_n)+\|\operatorname{proj}_{L_n}-\operatorname{proj}_L\|.
\end{aligned}
\]
All three terms tend to $0$, so $F(K_v)\subset L$.

For large $n$, define $A_n=K_v\cap T_{\tau_n}^{-1}(E_n)$. Then
\[
A_n=\{y\in K_v:(1-\varepsilon_n)r_n/s_n<|F_n(y)|
\le(1+\varepsilon_n)r_n/s_n\}.
\]
Since $E_n\cap K_u\subset K_{\tau_n}$, \eqref{work85:eq:shellancestor} and \eqref{work85:eq:cylindermass} give
\[
\mu_v(A_n)=\frac{\mu_u(E_n)}{p_{\tau_n}}
\ge c\frac{\mu_u(B(x_n,r_n))}{p_{\tau_n}}\ge cc_1.
\]
Put $h_n=\sup_{y\in K_v}|F_n(y)-F(y)|+|r_n/s_n-R|+\varepsilon_nr_n/s_n$. Then $\lim_{n\to\infty}h_n=0$. Given $\delta>0$, choose $N_\delta$ such that $h_n\le\delta$ for $n\ge N_\delta$. For these $n$,
\[
A_n\subset\{y\in K_v:||F(y)|-R|\le h_n\}
\subset\{y\in K_v:||F(y)|-R|\le\delta\}.
\]
Continuity from above therefore gives that
\[
\mu_v\{y\in K_v:|F(y)|=R\}
=\lim_{\delta\to0}\mu_v\{y\in K_v:||F(y)|-R|\le\delta\}
\ge cc_1>0.
\]
Since $F(K_v)\subset L$, $\mu_v$ assigns positive measure to the inverse image under $F$ of the sphere $\{z\in L:|z|=R\}$. This sphere has dimension $k-1$; for $k=1$ it consists of two points. Its inverse image is an embedded $C^1$ $(k-1)$-manifold near $\{y\in K_v:|F(y)|=R\}$. Lemma~\ref{work85:lem:carrier} again contradicts the minimality of $k$.

Both cases are impossible. Hence $\lim_{\varepsilon\to0}\eta(\varepsilon)=0$, so $\eta$ and $r_0$ satisfy Definition~\ref{work85:def:annular}.
\end{proof}

\subsection{Exact transformation of the critical measures}\label{work85:part:4}\label{work85:sec:covariance}

\begin{lemma}\label{work85:lem:covariance}
Fix $q\in\R$, put $t=\beta(q)$, and let $M$ be either $H$ or $P$. For every edge $e:u\to v$ and every Borel $A\subset K_v$, we have
\begin{equation}\label{work85:eq:covariance}
M_u(T_eA)=p_e^q\int_A|T'_e(x)|^t\,dM_v(x).
\end{equation}
\end{lemma}
\begin{proof}
Set $f=T_e$, $b=p_e$ and $\lambda(x)=|f'(x)|$. By \eqref{work85:eq:cylindermass}, $\mu_u(fA)=b\mu_v(A)$ for Borel $A\subset K_v$. SSC and compactness give $R_e>0$ such that, for $x\in K_v$ and $0<R<R_e$, the target ball meets no other first-level branch and
\begin{equation}\label{work85:eq:branchmass}
\mu_u(B(fx,R))=b\mu_v(f^{-1}B(fx,R)).
\end{equation}
All radii below are taken small enough that the source balls lie in the domain of $f$ and the target balls lie in the domain of its inverse.

Fix $0<\varepsilon<1/12$. Since $\lambda$ is continuous and positive on the compact set $K_v$, choose $s_1,\ldots,s_{m_\varepsilon}>0$ such that
\[
\lambda(K_v)\subset\bigcup_{j=1}^{m_\varepsilon}
[s_j(1-\varepsilon),s_j(1+\varepsilon)].
\]
For $1\le j\le m_\varepsilon$, define the Borel partition sets
\[
D_j=\{x\in K_v:s_j(1-\varepsilon)\le\lambda(x)\le s_j(1+\varepsilon)\}
\setminus\bigcup_{i=1}^{j-1}D_i,
\]
and put $l_j=s_j(1-2\varepsilon)$ and $L_j=s_j(1+2\varepsilon)$. Uniform differentiability of $f$ and its inverse gives a common cutoff such that, for every $x\in D_j$ and every smaller radius $r$,
\begin{equation*}
B(fx,l_jr)\subset f(B(x,r))\subset B(fx,L_jr).
\end{equation*}
The outer inclusion follows by integration of the derivative. For the inner one, the uniform local inverse estimate puts $f^{-1}B(fx,l_jr)$ in $B(x,r)$.

Write $\rho_\varepsilon=(1+2\varepsilon)/(1-2\varepsilon)$. The ball inclusions and \eqref{work85:eq:branchmass} give that 
\[
\begin{aligned}
b\mu_v(B(x,r))&\le\mu_u(B(fx,L_jr))
 \le b\mu_v(B(x,\rho_\varepsilon r)),\\
b\mu_v(B(x,r/\rho_\varepsilon))&\le\mu_u(B(fx,l_jr))
 \le b\mu_v(B(x,r)).
\end{aligned}
\]

Figure~\ref{fig:conformal-ball-pullback} shows the source and target inclusions used in these estimates.

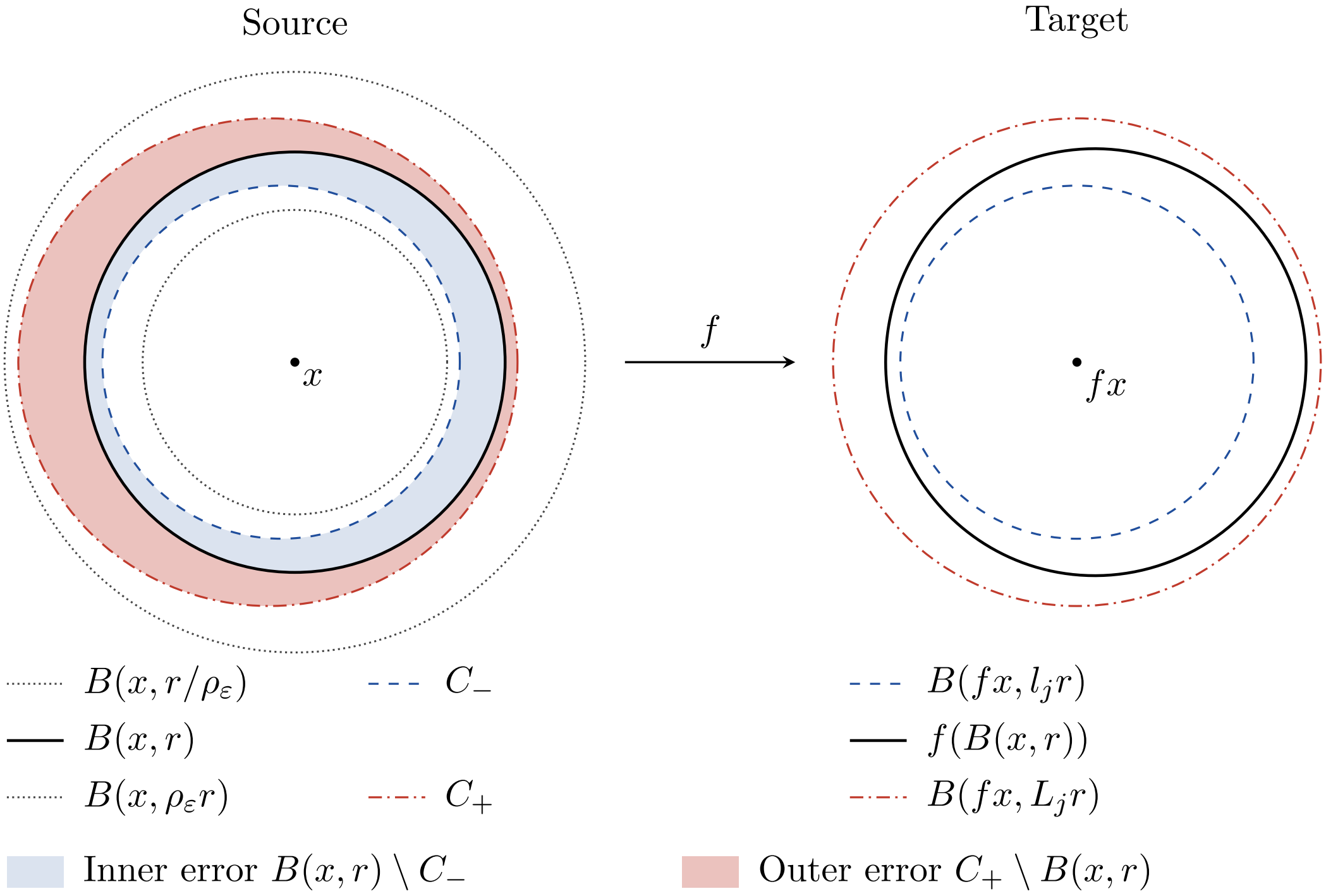
\begin{figure}[htbp]
\centering
\begin{tikzpicture}[
  x=22mm,y=22mm,font=\small,>=stealth,
  central/.style={black,line width=.85pt},
  inner/.style={FigureBlue,line width=.60pt,dashed},
  outer/.style={FigureRed,line width=.60pt,dash pattern=on 4pt off 1.6pt on .7pt off 1.6pt},
  bound/.style={black!72,line width=.58pt,densely dotted},
  key/.style={anchor=west,inner sep=0pt}
]
  \def\InnerRadius{0.84}
  \def\OuterRadius{1.16}
  \def\InnerBound{21/29}
  \def\OuterBound{29/21}
  \pgfmathdeclarefunction{cbprealroot}{2}{%
    \pgfmathparse{sqrt((sqrt(1+0.72*#1*cos(#2)+(0.36*#1)^2)
                            +1+0.36*#1*cos(#2))/2)}%
  }
  \pgfmathdeclarefunction{cbpx}{2}{\pgfmathparse{(cbprealroot(#1,#2)-1)/0.18}}
  \pgfmathdeclarefunction{cbpy}{2}{\pgfmathparse{#1*sin(#2)/cbprealroot(#1,#2)}}
  \def\PullbackBoundary#1{%
    plot[variable=\ang,domain=0:360,samples=181]
      ({cbpx(#1,\ang)},{cbpy(#1,\ang)}) -- cycle%
  }

  \node at (0,1.62) {Source};
  \path[fill=FigureBlue!16,even odd rule]
    (0,0) circle[radius=1] \PullbackBoundary{\InnerRadius};
  \path[fill=FigureRed!31,even odd rule]
    \PullbackBoundary{\OuterRadius} (0,0) circle[radius=1];
  \draw[bound] (0,0) circle[radius={\InnerBound}];
  \draw[bound] (0,0) circle[radius={\OuterBound}];
  \draw[inner] \PullbackBoundary{\InnerRadius};
  \draw[outer] \PullbackBoundary{\OuterRadius};
  \draw[central] (0,0) circle[radius=1];
  \fill (0,0) circle[radius=1.35pt];
  \node[below right,inner sep=2pt] at (0,0) {$x$};

  \draw[->,line width=.65pt] (1.57,0) -- node[above] {$f$} (2.38,0);
  \begin{scope}[shift={(3.72,0)}]
    \node at (0,1.62) {Target};
    \draw[inner] (0,0) circle[radius={\InnerRadius}];
    \draw[outer] (0,0) circle[radius={\OuterRadius}];
    \draw[central]
      plot[variable=\ang,domain=0:360,samples=181]
        ({cos(\ang)+.09*cos(2*\ang)},{sin(\ang)+.09*sin(2*\ang)}) -- cycle;
    \fill (0,0) circle[radius=1.35pt];
    \node[below right,inner sep=2pt] at (0,0) {$fx$};
  \end{scope}

  \draw[bound] (-1.37,-1.53) -- (-1.10,-1.53);
  \node[key] at (-1.01,-1.53) {$B(x,r/\rho_\varepsilon)$};
  \draw[central] (-1.37,-1.80) -- (-1.10,-1.80);
  \node[key] at (-1.01,-1.80) {$B(x,r)$};
  \draw[bound] (-1.37,-2.07) -- (-1.10,-2.07);
  \node[key] at (-1.01,-2.07) {$B(x,\rho_\varepsilon r)$};
  \draw[inner] (.35,-1.53) -- (.62,-1.53);
  \node[key] at (.71,-1.53) {$C_-$};
  \draw[outer] (.35,-2.07) -- (.62,-2.07);
  \node[key] at (.71,-2.07) {$C_+$};

  \draw[inner] (2.64,-1.53) -- (2.91,-1.53);
  \node[key] at (3.00,-1.53) {$B(fx,l_jr)$};
  \draw[central] (2.64,-1.80) -- (2.91,-1.80);
  \node[key] at (3.00,-1.80) {$f(B(x,r))$};
  \draw[outer] (2.64,-2.07) -- (2.91,-2.07);
  \node[key] at (3.00,-2.07) {$B(fx,L_jr)$};

  \fill[FigureBlue!16] (-1.37,-2.50) rectangle (-1.10,-2.35);
  \node[key] at (-1.01,-2.425) {Inner error $B(x,r)\setminus C_-$};
  \fill[FigureRed!31] (1.84,-2.50) rectangle (2.11,-2.35);
  \node[key] at (2.20,-2.425) {Outer error $C_+\setminus B(x,r)$};
\end{tikzpicture}
\caption{Planar schematic with source unit $r$ and target unit $s_jr$. The target inner and outer balls pull back to $C_-$ and $C_+$, respectively, and $\rho_\varepsilon=L_j/l_j$. The shaded error regions lie in $B(x,r)\setminus B(x,r/\rho_\varepsilon)$ and $B(x,\rho_\varepsilon r)\setminus B(x,r)$, respectively.}
\label{fig:conformal-ball-pullback}
\end{figure}

Let $\eta$ be supplied by Lemma~\ref{work85:lem:allannular}, and set
\[
\zeta(\varepsilon)=\max\left\{
\eta\left(\frac{4\varepsilon}{1-2\varepsilon}\right),
\eta\left(\frac{4\varepsilon}{1+2\varepsilon}\right)\right\}.
\]
The two arguments are $\rho_\varepsilon-1$ and $1-\rho_\varepsilon^{-1}$. Applying \eqref{work85:eq:annular} at the source radius $r$ gives
\[
\begin{aligned}
\mu_v(B(x,\rho_\varepsilon r))-\mu_v(B(x,r))
&\le\eta(\rho_\varepsilon-1)\mu_v(B(x,r)),\\
\mu_v(B(x,r))-\mu_v(B(x,r/\rho_\varepsilon))
&\le\eta(1-\rho_\varepsilon^{-1})\mu_v(B(x,r)).
\end{aligned}
\]
Together with the two ball-mass bounds, this gives, for $\theta=l_j$ and $\theta=L_j$,
\[
1-\zeta(\varepsilon)
\le\frac{\mu_u(B(fx,\theta r))}{b\mu_v(B(x,r))}
\le1+\zeta(\varepsilon).
\]
Shrink $\varepsilon$ so that $\zeta(\varepsilon)<1$. Define $a_\varepsilon$ and $A_\varepsilon$ as the minimum and maximum of $\xi^q\vartheta^t$ over
\[
(\xi,\vartheta)\in
[1-\zeta(\varepsilon),1+\zeta(\varepsilon)]
\times[1-2\varepsilon,1+2\varepsilon].
\]
They are positive and satisfy $\lim_{\varepsilon\to0}a_\varepsilon=\lim_{\varepsilon\to0}A_\varepsilon=1$. For either $\theta=l_j$ or $\theta=L_j$, the actual ball costs therefore satisfy
\[
\begin{aligned}
a_\varepsilon b^qs_j^t\mu_v(B(x,r))^q(2r)^t
&\le\mu_u(B(fx,\theta r))^q(2\theta r)^t\\
&\le A_\varepsilon b^qs_j^t\mu_v(B(x,r))^q(2r)^t.
\end{aligned}
\]
This uses positive bounded ratios and is valid for every real $q,t$.

Let $F\subset D_j$ and choose $\delta>0$ below the common cutoff and small enough that the rescaled radii below also satisfy this restriction. A centered $\delta$-cover $(B(x_i,r_i))_{i\in I}$ of $F$ gives that 
\[
fF\subset\bigcup_{i\in I}f(B(x_i,r_i))
\subset\bigcup_{i\in I}B(fx_i,L_jr_i).
\]
Conversely, a centered $\delta$-cover $(B(fx_i,R_i))_{i\in I}$ of $fF$ gives
\[
F\subset\bigcup_{i\in I}\bigl(f^{-1}B(fx_i,R_i)\cap K_v\bigr)
\subset\bigcup_{i\in I}B(x_i,R_i/l_j).
\]
The cost bounds, with $r=r_i$ in the first case and $r=R_i/l_j$ in the second, imply
\[
\begin{aligned}
\overline{\mathscr{H}}_{\mu_u,L_j\delta}^{q,t}(fF)
&\le A_\varepsilon b^qs_j^t\overline{\mathscr{H}}_{\mu_v,\delta}^{q,t}(F),\\
\overline{\mathscr{H}}_{\mu_v,\delta/l_j}^{q,t}(F)
&\le(a_\varepsilon b^qs_j^t)^{-1}\overline{\mathscr{H}}_{\mu_u,\delta}^{q,t}(fF).
\end{aligned}
\]
Letting $\delta\to0$ and then taking the suprema over subsets of $A\cap D_j$ gives both bounds for $H_u(f(A\cap D_j))$ in terms of $H_v(A\cap D_j)$.

For a centered $\delta$-packing $(B(x_i,r_i))_{i\in I}$ of $F$ and distinct $i,h\in I$,
\[
B(fx_i,l_jr_i)\cap B(fx_h,l_jr_h)
\subset f\bigl(B(x_i,r_i)\cap B(x_h,r_h)\bigr)=\varnothing.
\]
For a centered $\delta$-packing $(B(fx_i,R_i))_{i\in I}$ of $fF$, the outer ball inclusion gives $B(x_i,R_i/L_j)\subset f^{-1}B(fx_i,R_i)$, so
\[
B(x_i,R_i/L_j)\cap B(x_h,R_h/L_j)
\subset f^{-1}\bigl(B(fx_i,R_i)\cap B(fx_h,R_h)\bigr)=\varnothing.
\]
Use the lower cost bound with $r=r_i$ in the first case and the upper bound with $r=R_i/L_j$ in the second. Taking packing suprema gives
\[
\begin{aligned}
\overline{\mathscr{P}}_{\mu_u,l_j\delta}^{q,t}(fF)
&\ge a_\varepsilon b^qs_j^t\overline{\mathscr{P}}_{\mu_v,\delta}^{q,t}(F),\\
\overline{\mathscr{P}}_{\mu_v,\delta/L_j}^{q,t}(F)
&\ge(A_\varepsilon b^qs_j^t)^{-1}\overline{\mathscr{P}}_{\mu_u,\delta}^{q,t}(fF).
\end{aligned}
\]
For a countable cover $(G_i)_{i\ge1}$ of $f(A\cap D_j)$, put $F_i=f^{-1}(G_i\cap f(A\cap D_j))$. Then $F_i\subset A\cap D_j$ and $A\cap D_j\subset\bigcup_{i=1}^{\infty}F_i$. Since $fF_i=G_i\cap f(A\cap D_j)\subset G_i$, $\overline{\mathscr{P}}_{\mu_u}^{q,t}(fF_i)\le\overline{\mathscr{P}}_{\mu_u}^{q,t}(G_i)$. Conversely, if $(F_i)_{i\ge1}$ covers $A\cap D_j$ by its subsets, then $f(A\cap D_j)\subset\bigcup_{i=1}^{\infty}fF_i$. The infimum below is over all such covers. Letting $\delta\to0$ in the two bounds for the packing contents and then taking this infimum, we obtain
\[
\begin{aligned}
a_\varepsilon b^qs_j^tP_v(A\cap D_j)
&\le\inf\sum_{i=1}^{\infty}\overline{\mathscr{P}}_{\mu_u}^{q,t}(fF_i)\\
&=P_u(f(A\cap D_j))
\le A_\varepsilon b^qs_j^tP_v(A\cap D_j).
\end{aligned}
\]

Consequently, for $M=H,P$,
\[
a_\varepsilon b^qs_j^tM_v(A\cap D_j)
\le M_u(f(A\cap D_j))
\le A_\varepsilon b^qs_j^tM_v(A\cap D_j).
\]
Both measures are finite by Lemma~\ref{work85:lem:ball}. Summing over the finite Borel partition gives
\[
a_\varepsilon b^q\sum_{j=1}^{m_\varepsilon}s_j^tM_v(A\cap D_j)
\le M_u(fA)
\le A_\varepsilon b^q\sum_{j=1}^{m_\varepsilon}s_j^tM_v(A\cap D_j).
\]
Since $\lambda(x)/s_j\in[1-\varepsilon,1+\varepsilon]$ on $D_j$, one has
\[
\left|\sum_{j=1}^{m_\varepsilon}s_j^tM_v(A\cap D_j)
-\int_A\lambda(x)^t\,dM_v(x)\right|
\le\max\{|(1-\varepsilon)^{-t}-1|,|(1+\varepsilon)^{-t}-1|\}
\int_A\lambda(x)^t\,dM_v(x).
\]
The integral is finite and the maximum tends to $0$. Thus
\[
\lim_{\varepsilon\to0}\sum_{j=1}^{m_\varepsilon}s_j^tM_v(A\cap D_j)
=\int_A\lambda(x)^t\,dM_v(x).
\]
Letting $\varepsilon\to0$ in the bounds for $M_u(fA)$ proves \eqref{work85:eq:covariance}.
\end{proof}

\begin{lemma}\label{work85:lem:constant}
Fix $q\in\mathbb R$. If both critical measures satisfy \eqref{work85:eq:covariance}, there is one constant $c_q\in(0,\infty)$ with $H_u=c_qP_u$ for every $u$.
\end{lemma}
\begin{proof}
Write $t=\beta(q)$ and choose Borel versions $h_u=dH_u/dP_u$. By \eqref{work85:eq:comparison}, each $h_u$ is finite and strictly positive $P_u$-almost everywhere. For an edge $e:u\to v$ and a Borel set $A\subset K_v$, the two covariance identities give that 
\[
\int_A h_u(T_ex)p_e^q|T'_e(x)|^t\,dP_v(x)
=H_u(T_eA)
=\int_A h_v(x)p_e^q|T'_e(x)|^t\,dP_v(x).
\]
The common weight is positive. Hence the Borel set
\[
N_e=\{x\in K_v:h_u(T_ex)\ne h_v(x)\}
\]
has $P_v(N_e)=0$, and \eqref{work85:eq:comparison} gives $\nu_{q,v}(N_e)=0$.

Define $h(\omega)=h_{i(\omega)}(\pi_{i(\omega)}\omega)$. If $\omega\in[e]$, then
\[
\pi_u\omega=T_e(\pi_v(\sigma\omega)).
\]
The invariance of the global Gibbs probability $\widehat\nu_q$ therefore yields
\[
\begin{aligned}
\widehat\nu_q\{\omega\in[e]:h(\omega)\ne h(\sigma\omega)\}
&\le\widehat\nu_q\bigl(\sigma^{-1}(\pi_v^{-1}N_e)\bigr)\\
&=\widehat\nu_q(\pi_v^{-1}N_e)
=\nu_{q,v}(N_e)=0.
\end{aligned}
\]
There are finitely many edges, so $h(\omega)=h(\sigma\omega)$ for $\widehat\nu_q$-almost every $\omega\in\Sigma$. Ergodicity gives one constant $c_q\in(0,\infty)$ such that $h(\omega)=c_q$ for $\widehat\nu_q$-almost every $\omega\in\Sigma$. Each $\nu_{q,u}$ is the coding image of the restriction of this same global measure to $\Sigma_u$. Thus $h_u(x)=c_q$ for $\nu_{q,u}$-almost every $x\in K_u$ and, by \eqref{work85:eq:comparison}, for $P_u$-almost every $x\in K_u$. It follows that $H_u=c_qP_u$ at every vertex.
\end{proof}

\begin{proof}[Proof of Theorem~\ref{work85:thm:main}]
Fix $q\in\mathbb R$. By Lemma~\ref{work85:lem:covariance}, both critical restrictions $H_u$ and $P_u$ satisfy \eqref{work85:eq:covariance}. Lemma~\ref{work85:lem:constant} therefore gives $H_u=c_qP_u$ for every $u\in V$, with one constant $c_q\in(0,\infty)$.
\end{proof}

\subsection{The parameter \texorpdfstring{$q=1$}{q=1}}\label{work85:part:5}

\begin{proof}[Proof of Proposition~\ref{work85:prop:one}]
For every $u\in V$ and $n\ge1$,
$\sum_{|\tau|=n,\ i(\tau)=u}p_\tau=1$, where the sum is over admissible paths. Since $S_n\phi$ is constant on each cylinder,
\[
P(\phi)=\lim_{n\to\infty}\frac1n\log\sum_{u\in V}
\sum_{|\tau|=n,\ i(\tau)=u}p_\tau
=\lim_{n\to\infty}\frac{\log|V|}{n}=0.
\]
Hence $\beta(1)=0$. Fix $u$, and write $\mu=\mu_u$ and $K=K_u$. For any centered cover $\{B(x_j,r_j)\}_{j\in I}$ of a Borel $A\subset K$, countable subadditivity gives $\mu(A)\le\sum_{j\in I}\mu(B(x_j,r_j))$. Therefore $\mu(A)\le\HH_\mu^{1,0}(A)$.

For compact $A\subset K$, set $A_\delta=\{y\in\R^d:\dist(y,A)\le\delta\}$. A disjoint centered $\delta$-packing $(B(x_j,r_j))_{j\in I}$ satisfies
\[
\sum_{j\in I}\mu(B(x_j,r_j))
=\mu\!\left(\bigcup_{j\in I}B(x_j,r_j)\right)
\le\mu(A_\delta).
\]
Taking the supremum over packings and letting $\delta\to0$ gives that
\[
\PP_\mu^{1,0}(A)\le\overline{\mathscr{P}}_\mu^{1,0}(A)
\le\lim_{\delta\to0}\mu(A_\delta)=\mu(A).
\]
Since $\PP_\mu^{1,0}(K)\le1$, regularity extends the inequality to Borel $A\subset K$. The comparison in \eqref{work85:eq:comparison} gives $\HH_\mu^{1,0}(A)\le\PP_\mu^{1,0}(A)$, so
\[
\mu(A)\le\HH_\mu^{1,0}(A)\le\PP_\mu^{1,0}(A)\le\mu(A).
\]
\end{proof}

\subsection{Relation to other geometric measure results}\label{work85:part:6}

Thin-annuli results give a related conclusion with different quantifiers. Pawelec, Urba\'nski and Zdunik prove a thin-annuli property for geometrically irreducible conformal IFSs and symbolic probability measures in their class $\mathcal M_E$, defined by weak independence and the summability condition (B) of their Section 3.3 \cite[Theorem 3.15]{PUZ}. Write $\lambda$ for the projected measure. For every fixed $\kappa>1$ and $\lambda$-almost every center $x$, one has
\[
\lim_{r\to0}\frac{\lambda(B(x,r+r^\kappa)\setminus B(x,r))}{\lambda(B(x,r))}=0.
\]
Their geometric irreducibility condition excludes containment in a conformal image of a proper affine hyperspace or a round sphere \cite[Definition 3.13]{PUZ}; it differs from strong connectivity of a graph. Lemma~\ref{work85:lem:allannular} gives~\eqref{work85:eq:annular} for the original graph-directed measures, uniformly over vertices, support centers and $0<r<r_0$ as $\varepsilon\to0$. This uniformity allows the estimate to be used in arbitrary centered covers and packings. No transfer of an exceptional set from $\mu_u$ to the possibly singular $\nu_{q,u}$ is needed.

Roy and Urba\'nski distinguish the conformal measure on the limit set, obtained by projecting a symbolic eigenmeasure, from the invariant Gibbs measure on the symbolic space \cite[Section 3]{RoyUrbanski}. The conformal measure satisfies an exact integral transformation law. Comparing cylinder weights with Gibbs weights does not by itself identify a geometric measure with that conformal measure. Their finitely primitive incidence condition requires admissible bridges of one common fixed length between any two symbols, which is stronger than finite strong connectivity when the graph has a period. Lemma~\ref{work85:lem:constant} instead uses the exact law for both critical measures and an ergodic invariant Gibbs measure; it does not require a separate conformal uniqueness theorem.

\section{Measurability of Multifractal Measure and Dimension Functions without Doubling}\label{paper:work89}

We study Olsen's multifractal measure and dimension functions as functions
of a nonempty compact subset of $\R^d$, a positive Radon measure with the
vague topology, and an exponent $q\in\R$. For every fixed $t\in\R$, the
multifractal Hausdorff measure evaluation is of Baire class $2$ on this full
domain. Its dimension function is also of Baire class $2$, without a doubling
hypothesis. The inverse images of upper closed rays under the multifractal
packing dimension are analytic on the same domain. We also prove Borel
measurability of the centered Hausdorff measure of affine sections of every
closed Euclidean set. These results answer Questions 3.9 and 4.11 and refute
Conjectures 3.6 and 5.2 in Olsen's paper \cite{OlsenMeasurability}.

In \cite{OlsenMeasurability}, Olsen studied these functions on compact sets
and positive Radon measures. He proved that the Hausdorff measure
evaluation is analytically measurable and that its dimension function is of
Baire class $2$ when $q\le0$ or the measure is doubling. He asked whether the Hausdorff
dimension remains of Baire class $2$ on the whole domain (Question 3.9),
and whether the packing dimension remains measurable for the sigma-algebra
generated by analytic sets (Question 4.11). He also conjectured that the
Hausdorff measure evaluation is in general non-Borel (Conjecture 3.6),
and made the corresponding conjecture for centered Hausdorff measures of
closed affine sections (Conjecture 5.2).

We use the compact-subset representation in
\cite[Lemma 3.2]{OlsenMeasurability} to interchange the subset supremum and
the covering-scale supremum. By compactness of the family of compact
subsets, the regularized content at each fixed scale is upper semicontinuous
on $q>0$, on $q<0$, and on the slice $q=0$. It follows that the regularized
Hausdorff measure evaluation and its dimension function are of Baire class $2$. For packing, a finite family of
disjoint closed balls has a positive separation margin. Moving its centers
to a dense subset and adjusting the radii according to the sign of $q$
proves closure invariance without doubling. The argument using compact
subsets and Baire category in \cite[Lemmas 4.4--4.5]{OlsenMeasurability}
then applies on the whole domain.

The ordinary Hausdorff and packing evaluation functions were studied by
Mattila and Mauldin \cite{MattilaMauldin}. Their distinction between Borel
measurability of Hausdorff evaluation and measurability of packing evaluation
with respect to the sigma-algebra generated by analytic sets remains useful here.
Zyoudi's relative multifractal treatment \cite{Zyoudi} concerns probability
measures and retains doubling restrictions for its dimension conclusions.
We use the full Radon domain and the original closed-ball constructions.
Section~\ref{work89:part:2} fixes these objects.
Section~\ref{work89:part:3} treats the Hausdorff functions,
Section~\ref{work89:part:4} treats the packing dimension, and
Section~\ref{work89:part:5} treats closed affine sections.

\subsection{Measures, dimensions and parameter spaces}\label{work89:part:2}
Let $\K(\R^d)$ denote the family of nonempty compact subsets of $\R^d$,
with the Hausdorff metric, and let $\Rad(\R^d)$ denote the space of positive
Radon measures on $\R^d$. The latter space has the vague topology: $\mu_j\to\mu$ if
$\int f\,d\mu_j\to\int f\,d\mu$ for every continuous compactly supported
function $f$. This is the topology called weak in
\cite[Section 2.2]{OlsenMeasurability}. Both spaces are Polish. We write
$S_d=\K(\R^d)\times\Rad(\R^d)\times\R$.

For $x\in\R^d$ and $r>0$, write
$B(x,r)=\{y\in\R^d:|y-x|\le r\}$ and
$U(x,r)=\{y\in\R^d:|y-x|<r\}$.
We call $U(z,r)$ a rational ball if $z\in\mathbb Q^d$ and
$r\in\mathbb Q$, $r>0$.
Each cover or packing below is a finite or countable family indexed by
$I\subset\mathbb N$.
For $\mu\in\Rad(\R^d)$, $q,t\in\R$, $E\subset\R^d$.
The multifractal dimensions are defined by
\[
\dim_\mu^q(E)=\inf\{t\in\R:\HH_\mu^{q,t}(E)=0\},
\]
\[
\Dim_\mu^q(E)=\inf\{t\in\R:\PP_\mu^{q,t}(E)=0\},
\]
\[
\Del_\mu^q(E)=\inf\{t\in\R:\overline\PP_\mu^{q,t}(E)=0\}.
\]
These infima are taken in $[-\infty,\infty]$, with
$\inf\varnothing=+\infty$. The corresponding measure or premeasure has
value $\infty$ below its threshold and $0$ above it; no critical value is
prescribed. The threshold of the empty set is $-\infty$.
For $s<t$ and $0<\delta<1/2$, comparison of the radius powers gives that 
\begin{equation}\label{work89:eq:exponent}
\begin{gathered}
\overline\HH_{\mu,\delta}^{q,t}(E)
\le(2\delta)^{t-s}\overline\HH_{\mu,\delta}^{q,s}(E),\\
\overline\PP_{\mu,\delta}^{q,t}(E)
\le(2\delta)^{t-s}\overline\PP_{\mu,\delta}^{q,s}(E).
\end{gathered}
\end{equation}
If $\overline\PP_\mu^{q,s}(E)<\infty$, choose $0<\delta_0<1/2$ with
$\overline\PP_{\mu,\delta_0}^{q,s}(E)<\infty$.
For $0<\delta<\delta_0$, \eqref{work89:eq:exponent} gives
\[
\overline\PP_{\mu,\delta}^{q,t}(E)
\le(2\delta)^{t-s}\overline\PP_{\mu,\delta_0}^{q,s}(E).
\]
Letting $\delta\to0$, we obtain
\[
\overline\PP_\mu^{q,t}(E)
\le\lim_{\delta\to0}(2\delta)^{t-s}
\overline\PP_{\mu,\delta_0}^{q,s}(E)=0.
\]
If $\HH_\mu^{q,s}(E)<\infty$, then for every $F\subset E$ and
$0<\delta<1/2$, the covering comparison gives
\[
\overline\HH_{\mu,\delta}^{q,t}(F)
\le(2\delta)^{t-s}\HH_\mu^{q,s}(E).
\]
Letting $\delta\to0$ and taking the supremum over $F\subset E$ gives
\[
\HH_\mu^{q,t}(E)
=\sup_{F\subset E}\lim_{\delta\to0}\overline\HH_{\mu,\delta}^{q,t}(F)=0.
\]
If $\PP_\mu^{q,s}(E)<\infty$, choose a cover
$E\subset\bigcup_{i=1}^\infty E_i$ with
$\sum_{i=1}^\infty\overline\PP_\mu^{q,s}(E_i)<\infty$.
The packing-premeasure limit just proved gives
$\overline\PP_\mu^{q,t}(E_i)=0$ for every $i\ge1$, so we have 
\[
\PP_\mu^{q,t}(E)\le\sum_{i=1}^\infty\overline\PP_\mu^{q,t}(E_i)=0.
\]
These implications prove the stated threshold transitions, including
when the thresholds are infinite.

For $\mu\in\mathcal M(\R^d)$ with compact support $K$, $E\subset K$,
$q,t\in\R$ and $\delta>0$, comparison of the admissible covers and packings gives
\begin{equation}\label{work89:eq:cutoff}
\begin{gathered}
\overline{\mathscr{H}}_{\mu,\delta}^{q,t}(E)
\le\overline\HH_{\mu,\delta}^{q,t}(E)
\le \overline{\mathscr{H}}_{\mu,\delta/2}^{q,t}(E),\\
\overline{\mathscr{P}}_{\mu,\delta/2}^{q,t}(E)
\le\overline\PP_{\mu,\delta}^{q,t}(E)
\le \overline{\mathscr{P}}_{\mu,\delta}^{q,t}(E),
\end{gathered}
\end{equation}
where $\overline{\mathscr{H}}_{\mu,\delta}^{q,t}$ and $\overline{\mathscr{P}}_{\mu,\delta}^{q,t}$ are the contents
of Definition~\ref{work84:def:measures}. Thus their radius limits agree.
Any cover $E\subset\bigcup_{j=1}^{\infty}E_j$ also gives
$E\subset\bigcup_{j=1}^{\infty}(E_j\cap K)$, and
$\overline\PP_\mu^{q,t}(E_j\cap K)\le\overline\PP_\mu^{q,t}(E_j)$.
Hence the regularizations agree as well. In particular, the notation in
Sections~\ref{paper:work84} and~\ref{paper:work90} satisfies
$\dim_\mu^q(K)=b_\mu(q)$ and $\Dim_\mu^q(K)=B_\mu(q)$.
These are thresholds for the multifractal measures, not the ordinary
dimensions $\dimH K$ and $\dimP K$.

For a Polish space $S$, let $\mathscr A(S)$ denote its family of analytic
subsets. A map on $S$ is said to be of Baire class $2$ if its inverse images
of open sets belong to $\Sigma^0_3(S)$, the countable unions of $G_\delta$ sets.
The extended-real ranges have their order topology.
Analytic measurability below means measurability for $\sigma(\mathscr A(S))$.

\subsection{Multifractal Hausdorff measure and dimension}\label{work89:part:3}
\begin{lemma}\label{work89:lem:coverusc}
Fix $t\in\R$ and $\delta>0$. The map
$(K,\mu,q)\mapsto\overline\HH_{\mu,\delta}^{q,t}(K)$ is upper
semicontinuous on $q>0$, on $q<0$, and on the slice $q=0$.
\end{lemma}
\begin{proof}
Let $c\in\R$ and suppose that
$\overline\HH_{\mu,\delta}^{q,t}(K)<c$.
Choose a closed-ball cover $(B(z_i,r_i))_{i\in J}$ of $K$, indexed by
$J\subset\mathbb N$, with $z_i\in K$ and $0<r_i<\delta$ for every $i\in J$,
such that
\[
\sum_{i\in J}\mu(B(z_i,r_i))^q(2r_i)^t<c.
\]
Fix $\eta>0$ smaller than the difference between $c$ and this sum.
If $q>0$, continuity from above of the closed-ball masses allows us to choose
$\varepsilon_i>0$ for every $i\in J$ so that $r_i+3\varepsilon_i<\delta$
and
\begin{equation}\label{work89:eq:inflatecover}
\sum_{i\in J}\mu(B(z_i,r_i+3\varepsilon_i))^q
\bigl(2(r_i+2\varepsilon_i)\bigr)^t<c.
\end{equation}
Indeed, each enlarged term can be made at most its original value plus
$\eta2^{-i}$. If $q\le0$, choose $\varepsilon_i>0$ with
$r_i+3\varepsilon_i<\delta$ and
\[
\sum_{i\in J}\mu(B(z_i,r_i))^q
\bigl(2(r_i+2\varepsilon_i)\bigr)^t<c.
\]
 When $q<0$, every
original ball has positive mass because the original cover has finite
cost; when $q=0$, all mass factors equal $1$.

In each case the open balls $U(z_i,r_i+\varepsilon_i)$ cover $K$.
By compactness of $K$, choose a finite subcover indexed by $I\subset J$.
Let $(K_j,\mu_j,q_j)\to(K,\mu,q)$ within the same strict sign domain,
or within $q=0$. For each $i\in I$, choose $z_{j,i}\in K_j$ with
$z_{j,i}\to z_i$. For all sufficiently large $j$, one has
\[
K_j\subset\bigcup_{i\in I}U(z_i,r_i+\varepsilon_i)
\subset\bigcup_{i\in I}B(z_{j,i},r_i+2\varepsilon_i).
\]
The first inclusion follows because the finite union is an open
neighborhood of $K$. The second follows from
$|z_{j,i}-z_i|<\varepsilon_i$. These balls form a centered
$\delta$-cover of $K_j$.

If $q>0$, then for every $i\in I$ and all sufficiently large $j$,
$B(z_{j,i},r_i+2\varepsilon_i)\subset B(z_i,r_i+3\varepsilon_i)$.
Vague convergence on this fixed compact ball gives that
\[
\limsup_{j\to\infty}\mu_j(B(z_{j,i},r_i+2\varepsilon_i))
\le\mu(B(z_i,r_i+3\varepsilon_i)).
\]
The map $(a,p)\mapsto a^p$ is continuous on
$[0,\infty)\times(0,\infty)$, including at $a=0$.
Since $q_j\to q>0$ and $I$ is finite, \eqref{work89:eq:inflatecover} gives that
\[
\limsup_{j\to\infty}\overline\HH_{\mu_j,\delta}^{q_j,t}(K_j)
\le\sum_{i\in I}\mu(B(z_i,r_i+3\varepsilon_i))^q
\bigl(2(r_i+2\varepsilon_i)\bigr)^t<c.
\]

If $q<0$, then for every $i\in I$,
$U(z_i,r_i+\varepsilon_i)\subset B(z_{j,i},r_i+2\varepsilon_i)$
for all sufficiently large $j$. Vague convergence on the fixed open
ball therefore gives
\[
\liminf_{j\to\infty}\mu_j(B(z_{j,i},r_i+2\varepsilon_i))
\ge\mu(U(z_i,r_i+\varepsilon_i))\ge\mu(B(z_i,r_i))>0.
\]
For $0<\theta<\mu(B(z_i,r_i))$, the displayed lower limit gives
$\mu_j(B(z_{j,i},r_i+2\varepsilon_i))\ge\mu(B(z_i,r_i))-\theta$
for all sufficiently large $j$. Since $q_j<0$ eventually, we have 
\[
\limsup_{j\to\infty}
\mu_j(B(z_{j,i},r_i+2\varepsilon_i))^{q_j}
\le\bigl(\mu(B(z_i,r_i))-\theta\bigr)^q.
\]
Letting $\theta\to0$ and using the finite centered covers, we obtain
\[
\limsup_{j\to\infty}\overline\HH_{\mu_j,\delta}^{q_j,t}(K_j)
\le\sum_{i\in I}\mu(B(z_i,r_i))^q
\bigl(2(r_i+2\varepsilon_i)\bigr)^t<c.
\]

On the slice $q=0$, we have $q_j=0$, so the same centered covers give
\[
\limsup_{j\to\infty}\overline\HH_{\mu_j,\delta}^{0,t}(K_j)
\le\sum_{i\in I}\bigl(2(r_i+2\varepsilon_i)\bigr)^t<c.
\]
Thus each strict sublevel set is open in its respective domain.
\end{proof}

\begin{lemma}\label{work89:lem:compactcover}
For every compact $K\subset\R^d$, $\mu\in\Rad(\R^d)$, and $q,t\in\R$, we have
\begin{equation}\label{work89:eq:compactcover}
\HH_\mu^{q,t}(K)
=\sup_{L\subset K,\ L\text{ compact}}\overline\HH_\mu^{q,t}(L).
\end{equation}
\end{lemma}
\begin{proof}
We use the closure argument in \cite[Lemma 3.2]{OlsenMeasurability},
with the zero-mass conventions above. Fix a nonempty $E\subset\R^d$
and $\delta>0$. If
$\overline\HH_{\mu,\delta}^{q,t}(\overline E)=\infty$, the inequality
$\overline\HH_{\mu,\delta}^{q,t}(E)
\le\overline\HH_{\mu,\delta}^{q,t}(\overline E)$ is immediate.
Otherwise, take a finite-cost closed-ball cover
$(B(z_i,r_i))_{i\in J}$ of $\overline E$, indexed by $J\subset\mathbb N$,
with $z_i\in\overline E$ and $0<r_i<\delta$ for every $i\in J$.
Given $\eta>0$, choose $\varepsilon_i>0$ for every $i\in J$ with
$r_i+2\varepsilon_i<\delta$ as follows. For $q>0$, continuity from above
of the closed-ball masses allows us to require
\[
\mu(B(z_i,r_i+2\varepsilon_i))^q
\bigl(2(r_i+\varepsilon_i)\bigr)^t
\le\mu(B(z_i,r_i))^q(2r_i)^t+\eta2^{-i}.
\]
For $q\le0$, continuity of the radius power allows us to require
\[
\mu(B(z_i,r_i))^q\bigl(2(r_i+\varepsilon_i)\bigr)^t
\le\mu(B(z_i,r_i))^q(2r_i)^t+\eta2^{-i}.
\]
Here the original masses are positive when $q<0$, because the cover has
finite cost; when $q=0$, their powers equal $1$.
Now choose $y_i\in E$ with $|y_i-z_i|<\varepsilon_i$ for every $i\in J$.
The balls satisfy
\[
B(z_i,r_i)\subset B(y_i,r_i+\varepsilon_i)
\subset B(z_i,r_i+2\varepsilon_i).
\]
For $q>0$, the second inclusion gives that 
\[
\mu(B(y_i,r_i+\varepsilon_i))^q
\le\mu(B(z_i,r_i+2\varepsilon_i))^q,
\]
including when $\mu(B(z_i,r_i))=0$. For $q<0$, the first inclusion gives
$\mu(B(y_i,r_i+\varepsilon_i))^q\le\mu(B(z_i,r_i))^q$.
For $q=0$, both mass factors equal $1$. Consequently, we have 
\[
E\subset\bigcup_{i\in J}B(y_i,r_i+\varepsilon_i)
\]
and 
\[
\sum_{i\in J}\mu(B(y_i,r_i+\varepsilon_i))^q
\bigl(2(r_i+\varepsilon_i)\bigr)^t
\le\sum_{i\in J}\mu(B(z_i,r_i))^q(2r_i)^t+\eta.
\]
Taking the infimum over the original covers and letting $\eta\to0$ gives
$\overline\HH_{\mu,\delta}^{q,t}(E)
\le\overline\HH_{\mu,\delta}^{q,t}(\overline E)$.
The inequality also holds for $E=\varnothing$.
Letting $\delta\to0$, we obtain
\[
\overline\HH_\mu^{q,t}(E)
\le\overline\HH_\mu^{q,t}(\overline E).
\]
If $E\subset K$, then $\overline E$ is a compact subset of $K$. Hence
\[
\HH_\mu^{q,t}(K)
=\sup_{E\subset K}\overline\HH_\mu^{q,t}(E)
\le\sup_{L\subset K,\ L\text{ compact}}\overline\HH_\mu^{q,t}(L)
\le\HH_\mu^{q,t}(K).
\]
This proves \eqref{work89:eq:compactcover}.
\end{proof}

For $K\in\K(\R^d)$, $\mu\in\Rad(\R^d)$, $q,t\in\R$ and $\delta>0$,
define the auxiliary regularized content by
\[
\HH_{\mu,\delta}^{q,t}(K)
=\sup_{\varnothing\ne L\subset K,\ L\text{ compact}}
\overline\HH_{\mu,\delta}^{q,t}(L).
\]
\begin{lemma}\label{work89:lem:envelope}
Fix $\delta>0$ and $t\in\R$. The map
$(K,\mu,q)\mapsto\HH_{\mu,\delta}^{q,t}(K)$ is upper semicontinuous
on each of the three domains in Lemma~\ref{work89:lem:coverusc}.
Moreover, for every $(K,\mu,q)\in S_d$, we have 
\begin{equation}\label{work89:eq:envelope}
\HH_\mu^{q,t}(K)=\sup_{n\ge1}\HH_{\mu,1/n}^{q,t}(K).
\end{equation}
\end{lemma}
\begin{proof}
Suppose upper semicontinuity fails along a sequence
$(K_j,\mu_j,q_j)\to(K,\mu,q)$ within one of the three domains.
Choose $c\in\R$ and pass to a subsequence such that
$\HH_{\mu,\delta}^{q,t}(K)<c<\HH_{\mu_j,\delta}^{q_j,t}(K_j)$
for every $j\ge1$.
For each $j$, choose a nonempty compact $L_j\subset K_j$ with
$\overline\HH_{\mu_j,\delta}^{q_j,t}(L_j)>c$.

Since $K_j\to K$ in the Hausdorff metric, there is $R>0$ such that
$K\cup\bigcup_{j=1}^{\infty}K_j\subset B(0,R)$.
The nonempty compact subsets of the compact ball $B(0,R)$ form a
compact hyperspace. Passing to a further subsequence, we may therefore
assume that $L_j$ converges to a nonempty compact set $L$.
Since $L_j\subset K_j$ and $K_j\to K$, we have $L\subset K$.
Lemma~\ref{work89:lem:coverusc} now gives that
\[
c\le\limsup_{j\to\infty}\overline\HH_{\mu_j,\delta}^{q_j,t}(L_j)
\le\overline\HH_{\mu,\delta}^{q,t}(L)
\le\HH_{\mu,\delta}^{q,t}(K)<c,
\]
a contradiction.

By Lemma~\ref{work89:lem:compactcover} and monotonicity of the covering
content as $\delta$ decreases to $0$, we have
\begin{align*}
\HH_\mu^{q,t}(K)
&=\sup_{L\subset K}\sup_{n\ge1}\overline\HH_{\mu,1/n}^{q,t}(L)\\
&=\sup_{n\ge1}\sup_{L\subset K}\overline\HH_{\mu,1/n}^{q,t}(L)
=\sup_{n\ge1}\HH_{\mu,1/n}^{q,t}(K),
\end{align*}
where both suprema over $L$ are taken over the nonempty compact subsets
of $K$. This proves \eqref{work89:eq:envelope}.
\end{proof}

\begin{theorem}\label{work89:thm:H}
For every $d\ge1$ and every fixed $t\in\R$, the map
$S_d\to[0,\infty]$, $(K,\mu,q)\mapsto\HH_\mu^{q,t}(K)$,
is of Baire class $2$. In particular, Conjecture 3.6 of
\cite{OlsenMeasurability} is false.
\end{theorem}
\begin{proof}
Let $D$ be one of the three subsets of $S_d$ given by $q>0$, $q<0$
and $q=0$. For $n\ge1$, define
$f_n(K,\mu,q)=\HH_{\mu,1/n}^{q,t}(K)$ on $D$.
By Lemma~\ref{work89:lem:envelope}, these functions are nonnegative
and upper semicontinuous, and \eqref{work89:eq:envelope} gives
$\HH_\mu^{q,t}(K)=\sup_{n\ge1}f_n(K,\mu,q)$.
For every real $c\ge0$, one has
\[
\{\HH_\mu^{q,t}(K)>c\}
=\bigcup_{n,k\ge1}\{f_n\ge c+1/k\}.
\]
Each set on the right is closed in $D$, so this inverse image is
$F_\sigma$ in $D$. For every real $c>0$, we have 
\[
\{\HH_\mu^{q,t}(K)<c\}
=\bigcup_{k\ge1}\bigcap_{n\ge1}\{f_n\le c-1/k\}.
\]
For every $a\in\R$ and $n\ge1$, we get
\[
\{f_n\le a\}=\bigcap_{\ell\ge1}\{f_n<a+1/\ell\}
\]
is $G_\delta$ in $D$. Thus the lower-ray inverse image is
$\Sigma^0_3$ in $D$.

Each of the three choices of $D$ is both $F_\sigma$ and $G_\delta$ in
the metrizable space $S_d$: the strict sign domains are open and the
zero slice is closed. A set closed in $D$ has the form $D\cap F$ for
some closed $F\subset S_d$, and is therefore $F_\sigma$ in $S_d$.
A $G_\delta$ set in $D$ has the form $D\cap G$ for some
$G_\delta$ set $G$ in $S_d$, and is therefore $G_\delta$ in $S_d$.
Consequently, $\{(K,\mu,q)\in D:\HH_\mu^{q,t}(K)>c\}$ is
$F_\sigma$ in $S_d$, and $\{(K,\mu,q)\in D:\HH_\mu^{q,t}(K)<c\}$ is
$\Sigma^0_3$ in $S_d$.
Taking the union over the three domains gives the same classifications
for the inverse images on $S_d$.
The rays with finite rational endpoints form a subbasis for the order
topology on $[0,\infty]$, proving the assertion.
\end{proof}

\begin{theorem}\label{work89:thm:dimH}
The map $S_d\to[-\infty,\infty]$,
$(K,\mu,q)\mapsto\dim_\mu^q(K)$, is of Baire class $2$.
Thus Question 3.9 of \cite{OlsenMeasurability} has an affirmative answer.
\end{theorem}
\begin{proof}
Fix $s\in\R$. On each of the three domains $q>0$, $q<0$ and $q=0$,
Lemma~\ref{work89:lem:envelope} and nonnegativity give that 
\[
\{\HH_\mu^{q,s}(K)=0\}
=\bigcap_{n,k\ge1}\{\HH_{\mu,1/n}^{q,s}(K)<1/k\}.
\]
Each set on the right is open relative to the domain, so the zero set is
relatively $G_\delta$. Each of the three domains is $G_\delta$ in $S_d$,
so the zero set in each domain is $G_\delta$ in $S_d$.
The global zero set is the union of these three zero sets and is therefore
$G_\delta$.
The proof of Theorem~\ref{work89:thm:H} shows that
$\{\HH_\mu^{q,s}(K)>0\}$ is globally $F_\sigma$.

For every $a\in\R$, the threshold transition obtained from
\eqref{work89:eq:exponent} gives that 
\[
\{\dim_\mu^q(K)<a\}
=\bigcup_{s\in\mathbb Q,\ s<a}\{\HH_\mu^{q,s}(K)=0\}
\]
and 
\[
\{\dim_\mu^q(K)>a\}
=\bigcup_{s\in\mathbb Q,\ s>a}\{\HH_\mu^{q,s}(K)>0\}.
\]
The first inverse image is $\Sigma^0_3$ and the second is $F_\sigma$.
These identities also hold when the threshold is $-\infty$ or $+\infty$.
The rays with rational endpoints $a$ form a subbasis for the order topology
on $[-\infty,\infty]$, which proves the assertion.
\end{proof}

\begin{remark}
The covering content need not be upper semicontinuous across $q=0$ on
the full parameter domain. Let $K=\{0\}$ and $\mu=\delta_{2e_1}$, where
$e_1$ is the first coordinate vector, and fix $0<\delta<1$ and $t>0$.
For every $0<r<\delta$, we have $\mu(B(0,r))=0$, while
$\inf_{0<r<\delta}(2r)^t=0$. Thus, for $q\le0$, we have 
\[
\overline\HH_{\mu,\delta}^{q,t}(K)
=\begin{cases}
\infty,&q<0,\\\\
0,&q=0.
\end{cases}
\]
Taking $q_j=-1/j$ shows the failure of upper semicontinuity at $q=0$.
The preceding evaluation proofs combine the Borel ranks on the three
separate domains. They do not compare the regularized measure with its
premeasure by a doubling constant.
\end{remark}

\begin{proposition}\label{work89:prop:supportusc}
Fix $t\in\R$ and $\delta>0$. The covering content in
Lemma~\ref{work89:lem:coverusc} is jointly upper semicontinuous at every
$(K,\mu,0)\in S_d$ with $K\subset\supp\mu$.
\end{proposition}
\begin{proof}
Let $(K_n,\mu_n,q_n)\to(K,\mu,0)$ and choose $c\in\R$ with
$c>\overline\HH_{\mu,\delta}^{0,t}(K)$.
The construction in the proof of Lemma~\ref{work89:lem:coverusc} for $q=0$
gives a finite set $I$, centers $x_i\in K$, and $r_i,\varepsilon_i>0$
with $r_i+3\varepsilon_i<\delta$ for every $i\in I$, such that
\[
K\subset\bigcup_{i\in I}U(x_i,r_i+\varepsilon_i)\quad\text{and}\quad
\sum_{i\in I}\bigl(2(r_i+2\varepsilon_i)\bigr)^t<c.
\]
For every $i\in I$, choose $x_{n,i}\in K_n$ with $x_{n,i}\to x_i$.
Since the union of the open balls contains $K$, Hausdorff convergence gives,
for all sufficiently large $n$,
\[
K_n\subset\bigcup_{i\in I}U(x_i,r_i+\varepsilon_i)
\subset\bigcup_{i\in I}B(x_{n,i},r_i+2\varepsilon_i).
\]
These balls form a centered $\delta$-cover of $K_n$. For every $i\in I$
and all sufficiently large $n$, we also have
\[
U(x_i,r_i+\varepsilon_i)\subset B(x_{n,i},r_i+2\varepsilon_i)
\subset B(x_i,r_i+3\varepsilon_i).
\]
Vague convergence on the fixed open and compact balls gives
\[
\begin{aligned}
0<\mu(U(x_i,r_i+\varepsilon_i))
&\le\liminf_{n\to\infty}\mu_n(B(x_{n,i},r_i+2\varepsilon_i)),\\
\limsup_{n\to\infty}\mu_n(B(x_{n,i},r_i+2\varepsilon_i))
&\le\mu(B(x_i,r_i+3\varepsilon_i))<\infty.
\end{aligned}
\]
The positive lower bound follows from $x_i\in\supp\mu$, and the finite
upper bound follows from the Radon property.
For each $i\in I$, the masses therefore stay in a compact subinterval
of $(0,\infty)$ for all sufficiently large $n$. Since $q_n\to0$, we have 
\[
\lim_{n\to\infty}\mu_n(B(x_{n,i},r_i+2\varepsilon_i))^{q_n}=1.
\]
Using the finite centered covers, we obtain
\[
\limsup_{n\to\infty}\overline\HH_{\mu_n,\delta}^{q_n,t}(K_n)
\le\sum_{i\in I}\bigl(2(r_i+2\varepsilon_i)\bigr)^t<c.
\]
Since $c$ was arbitrary, the asserted upper semicontinuity follows.
\end{proof}

\subsection{Multifractal Packing dimension}\label{work89:part:4}
\begin{lemma}\label{work89:lem:packingclosure}
For every $\mu\in\Rad(\R^d)$, $E\subset\R^d$, $q,t\in\R$ and $\delta>0$, one has
\[
\overline\PP_{\mu,\delta}^{q,t}(\overline E)
=\overline\PP_{\mu,\delta}^{q,t}(E).
\]
\end{lemma}
\begin{proof}
The assertion is immediate for $E=\varnothing$. Suppose $E\ne\varnothing$.
Every countable nonnegative packing sum is the supremum of its finite
partial sums. Consider a finite centered $\delta$-packing
$(B(x_i,r_i))_{i=1}^N$ of $\overline E$.
For $N\ge2$, put
$g=\min_{1\le i<k\le N}(|x_i-x_k|-r_i-r_k)>0$;
for $N=1$, choose any $g>0$.
Choose $\varepsilon>0$ such that $6\varepsilon<g$,
$2\varepsilon<\min_{1\le i\le N}r_i$ and
$3\varepsilon<\min_{1\le i\le N}(\delta-r_i)$.
For every $1\le i\le N$, choose $y_i\in E$ with
$|y_i-x_i|<\varepsilon$.

If $q>0$, put $s_i=r_i+2\varepsilon$. Then
$B(x_i,r_i)\subset B(y_i,s_i)$, and for distinct $i,k$,
\[
|y_i-y_k|-s_i-s_k>g-6\varepsilon>0.
\]
If $q<0$, put $s_i=r_i-2\varepsilon$. Now
$B(y_i,s_i)\subset B(x_i,r_i)$, and for distinct $i,k$,
\[
|y_i-y_k|-s_i-s_k>g+2\varepsilon>0.
\]

Figure~\ref{fig:packing-centre-shift} shows both radius adjustments for a pair of balls.

\begin{figure}[htbp]
\centering
\begin{tikzpicture}[
  x=9.4mm,y=9.4mm,font=\small,>=stealth,
  old ball/.style={draw=black!65,densely dashed,line width=.65pt},
  new ball/.style={draw=FigureBlue,line width=.75pt},
  leader/.style={draw=black!75,line width=.4pt},
  gap/.style={<->,line width=.5pt,shorten <=.6pt,shorten >=.6pt}
]
  \foreach \panelshift/\newradius/\radiuslabel/\gaplabel/\qsign in
      {0/1.5/{3/2}/{3/4}/{>},8/0.5/{1/2}/{11/4}/{<}} {
    \begin{scope}[shift={(\panelshift,0)}]
      \node at (2,1.80) {$q\qsign 0,\quad s_i=\radiuslabel$};
      \foreach \oldx/\newx/\index/\direction in
          {0/0.125/1/1,4/3.875/2/-1} {
        \draw[old ball] (\oldx,0) circle[radius=1];
        \draw[new ball] (\newx,0) circle[radius=\newradius];
        \draw[leader] (\oldx,0) -- ({\oldx+.065*\direction},-.17);
        \draw[leader] (\newx,0) -- ({\newx+.015*\direction},.17);
        \draw[fill=white,line width=.5pt] (\oldx,0) circle[radius=1.35pt];
        \fill[FigureBlue] (\newx,0) circle[radius=1.15pt];
        \node[inner sep=1pt] at ({\oldx+.065*\direction},-.29) {$x_\index$};
        \node[inner sep=1pt] at ({\newx+.015*\direction},.29) {$y_\index$};
      }
      \draw[gap] ({.125+\newradius},0) -- ({3.875-\newradius},0);
      \node[inner sep=1pt] at (2,.25) {$\gaplabel$};
    \end{scope}
  }

  \draw[old ball] (1.25,-2.00) -- (2.10,-2.00);
  \draw[fill=white,line width=.5pt] (1.675,-2.00) circle[radius=1.35pt];
  \node[right] at (2.16,-2.00) {$B(x_i,r_i),\quad x_i\in\overline E$};
  \draw[new ball] (7.25,-2.00) -- (8.10,-2.00);
  \fill[FigureBlue] (7.675,-2.00) circle[radius=1.15pt];
  \node[right] at (8.16,-2.00) {$B(y_i,s_i),\quad y_i\in E$};
\end{tikzpicture}
\caption{Moving the centres of two closed packing balls, with $r_i=1$,
$\varepsilon=1/4$ and $\delta=2$. The solid balls contain the dashed balls
when $q>0$ and are contained in them when $q<0$. The arrows show
the gaps between the new balls.}
\label{fig:packing-centre-shift}
\end{figure}
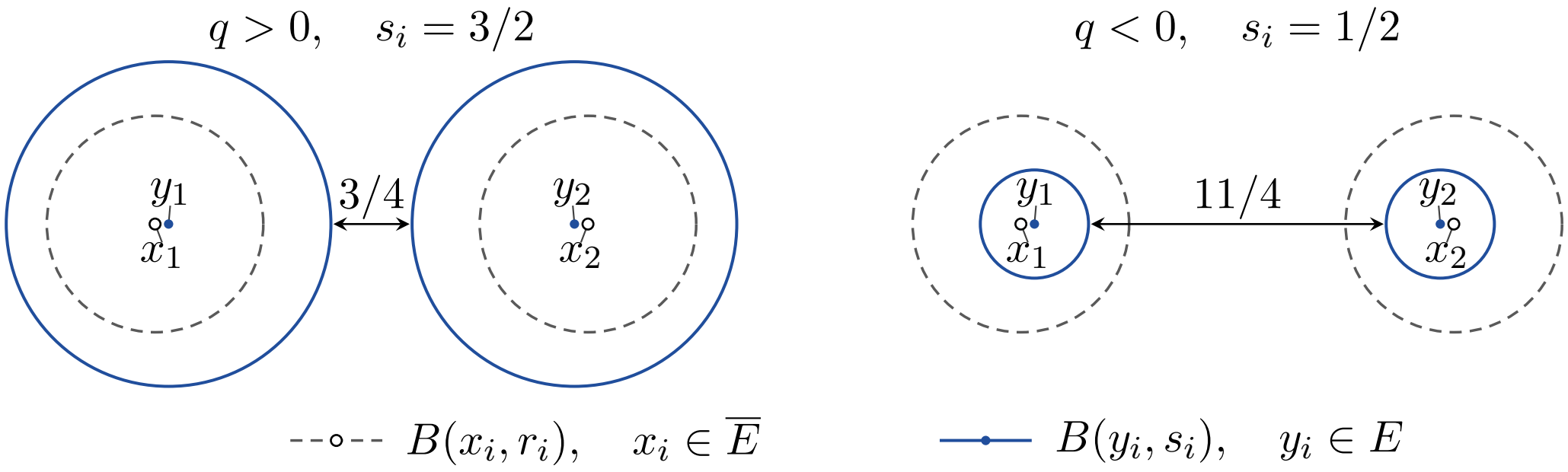

In either case the new balls form a centered $\delta$-packing of $E$,
and the sign of $q$ gives
\[
\overline\PP_{\mu,\delta}^{q,t}(E)
\ge\sum_{i=1}^N\mu(B(y_i,s_i))^q(2s_i)^t
\ge\sum_{i=1}^N\mu(B(x_i,r_i))^q(2s_i)^t.
\]
If $q<0$ and an original ball has mass $0$, the corresponding
contained ball also has mass $0$, so both packing contents are $\infty$.
Otherwise all terms in the last sum are finite. Letting
$\varepsilon\to0$, we obtain
\[
\overline\PP_{\mu,\delta}^{q,t}(E)
\ge\lim_{\varepsilon\to0}\sum_{i=1}^N
\mu(B(x_i,r_i))^q(2s_i)^t
=\sum_{i=1}^N\mu(B(x_i,r_i))^q(2r_i)^t.
\]

If $q=0$, keep $s_i=r_i$. For distinct $i,k$, we have
$|y_i-y_k|-r_i-r_k>g-2\varepsilon>0$.
Thus the moved balls form a centered $\delta$-packing of $E$, with
unchanged cost:
\[
\overline\PP_{\mu,\delta}^{0,t}(E)\ge\sum_{i=1}^N(2r_i)^t.
\]
Taking the supremum over the original finite packings gives
$\overline\PP_{\mu,\delta}^{q,t}(E)
\ge\overline\PP_{\mu,\delta}^{q,t}(\overline E)$.
The reverse inequality follows from $E\subset\overline E$.
\end{proof}

\begin{lemma}\label{work89:lem:packingBorel}
The map $(K,\mu,q)\mapsto\Del_\mu^q(K)$ is Borel on $S_d$.
\end{lemma}
\begin{proof}
Fix $\delta>0$ and $t\in\R$. We first prove that the packing content
is lower semicontinuous on $q>0$, on $q<0$ and on the slice $q=0$.
Let $(K_j,\mu_j,q_j)\to(K,\mu,q)$ within one of these domains, and
let $c\ge0$ be finite with $\overline\PP_{\mu,\delta}^{q,t}(K)>c$.
Choose a finite centered $\delta$-packing $(B(x_i,r_i))_{i=1}^N$ of $K$
such that
\[
\sum_{i=1}^N\mu(B(x_i,r_i))^q(2r_i)^t>c.
\]
For $N\ge2$, put
$g=\min_{1\le i<k\le N}(|x_i-x_k|-r_i-r_k)>0$;
for $N=1$, choose any $g>0$.
Choose $\varepsilon>0$ with $6\varepsilon<g$,
$2\varepsilon<\min_{1\le i\le N}r_i$ and
$3\varepsilon<\min_{1\le i\le N}(\delta-r_i)$.
For every $1\le i\le N$, define
\[
s_i=\begin{cases}
r_i+2\varepsilon,&q>0,\\\\
r_i-2\varepsilon,&q<0,\\\\
r_i,&q=0.
\end{cases}
\]
By decreasing $\varepsilon$ before choosing the nearby centers, we may
also require
\[
\sum_{i=1}^N\mu(B(x_i,r_i))^q(2s_i)^t>c.
\]
This follows from continuity of the radius powers when the sum is finite;
an infinite original term remains infinite.

Choose $y_{j,i}\in K_j$ with $y_{j,i}\to x_i$ for each $1\le i\le N$.
For all sufficiently large $j$, the balls $B(y_{j,i},s_i)$ have radii
in $(0,\delta)$, and for distinct $i,k$,
\[
|y_{j,i}-y_{j,k}|-s_i-s_k>g-6\varepsilon>0.
\]
Thus they form a centered $\delta$-packing of $K_j$.
When $q>0$, we have
$U(x_i,r_i+\varepsilon)\subset B(y_{j,i},r_i+2\varepsilon)$
for all sufficiently large $j$, and vague convergence gives that
\[
\liminf_{j\to\infty}\mu_j(B(y_{j,i},r_i+2\varepsilon))
\ge\mu(U(x_i,r_i+\varepsilon))\ge\mu(B(x_i,r_i)).
\]
When $q<0$, the inclusion
$B(y_{j,i},r_i-2\varepsilon)\subset B(x_i,r_i-\varepsilon)$
gives
\[
\limsup_{j\to\infty}\mu_j(B(y_{j,i},r_i-2\varepsilon))
\le\mu(B(x_i,r_i-\varepsilon))\le\mu(B(x_i,r_i)).
\]
Write $a_{j,i}=\mu_j(B(y_{j,i},s_i))$ and
$b_i=\mu(B(x_i,r_i))$. If $q>0$ and $b_i>0$, then for
$0<\eta<b_i$ the lower mass bound gives $a_{j,i}\ge b_i-\eta$
for all sufficiently large $j$. Hence
\[
\liminf_{j\to\infty}a_{j,i}^{q_j}\ge(b_i-\eta)^q.
\]
Letting $\eta\to0$ gives
$\liminf_{j\to\infty}a_{j,i}^{q_j}\ge b_i^q$; if $b_i=0$,
this inequality follows from nonnegativity.
If $q<0$, then for every $\eta>0$ the upper mass bound gives
$a_{j,i}\le b_i+\eta$ for all sufficiently large $j$. Since
$q_j<0$ eventually, we have 
\[
\liminf_{j\to\infty}a_{j,i}^{q_j}\ge(b_i+\eta)^q.
\]
Letting $\eta\to0$ again gives
$\liminf_{j\to\infty}a_{j,i}^{q_j}\ge b_i^q$, including
$\lim_{j\to\infty}a_{j,i}^{q_j}=\infty$ when $b_i=0$.
On the zero slice, $q_j=0$ and $a_{j,i}^{q_j}=b_i^q=1$.
In all three cases, we obtain 
\begin{align*}
\liminf_{j\to\infty}\overline\PP_{\mu_j,\delta}^{q_j,t}(K_j)
\ge\liminf_{j\to\infty}\sum_{i=1}^N
\mu_j(B(y_{j,i},s_i))^{q_j}(2s_i)^t\ge\sum_{i=1}^N\mu(B(x_i,r_i))^q(2s_i)^t>c.
\end{align*}
This proves lower semicontinuity on each of the three domains.

Since these domains are Borel in $S_d$, the packing content is Borel
on $S_d$. Its radius limit is therefore Borel as well:
\[
\overline\PP_\mu^{q,t}(K)
=\lim_{n\to\infty}\overline\PP_{\mu,1/n}^{q,t}(K)
=\inf_{n\ge1}\overline\PP_{\mu,1/n}^{q,t}(K).
\]
For every $a\in\R$, the threshold transition from
\eqref{work89:eq:exponent} gives that 
\[
\{\Del_\mu^q(K)<a\}
=\bigcup_{s\in\mathbb Q,\ s<a}\{\overline\PP_\mu^{q,s}(K)=0\}
\]
and 
\[
\{\Del_\mu^q(K)>a\}
=\bigcup_{s\in\mathbb Q,\ s>a}\{\overline\PP_\mu^{q,s}(K)=\infty\}.
\]
These sets are Borel, including when the threshold is infinite.
The rays with rational endpoints $a$ form a subbasis for the extended-real
order topology, proving the assertion.
\end{proof}

\begin{lemma}\label{work89:lem:compactpacking}
For every $(K,\mu,q)\in S_d$, one has
\begin{equation}\label{work89:eq:compactpacking}
\Dim_\mu^q(K)
=\inf_{K\subset\bigcup_{i=1}^\infty K_i,\ K_i\text{ compact}}
\sup_{i\ge1}\Del_\mu^q(K_i).
\end{equation}
\end{lemma}
\begin{proof}
First allow arbitrary covering sets $E_i\subset\R^d$.
If $K\subset\bigcup_{i=1}^\infty E_i$ and
$s>\sup_{i\ge1}\Del_\mu^q(E_i)$, then
$\overline\PP_\mu^{q,s}(E_i)=0$ for every $i\ge1$, and
\[
\PP_\mu^{q,s}(K)
\le\sum_{i=1}^\infty\overline\PP_\mu^{q,s}(E_i)=0.
\]
Since this holds for every such real $s$, we obtain
$\Dim_\mu^q(K)\le\sup_{i\ge1}\Del_\mu^q(E_i)$.
When the supremum is $+\infty$, this bound is automatic.
Conversely, for every real $s>\Dim_\mu^q(K)$ we have
$\PP_\mu^{q,s}(K)=0$. Choose a countable cover
$K\subset\bigcup_{i=1}^\infty E_i$ with
\[
\sum_{i=1}^\infty\overline\PP_\mu^{q,s}(E_i)<1.
\]
Each summand is finite, so the exponent transition gives
$\Del_\mu^q(E_i)\le s$ for every $i\ge1$.
These two comparisons yield
\[
\Dim_\mu^q(K)
=\inf_{K\subset\bigcup_{i=1}^\infty E_i}
\sup_{i\ge1}\Del_\mu^q(E_i),
\]
also when either side is infinite.

For any such cover, put $K_i=\overline{E_i\cap K}$.
These sets are compact and satisfy
\[
K=\bigcup_{i=1}^\infty(E_i\cap K)
\subset\bigcup_{i=1}^\infty K_i.
\]
It follows from Lemma~\ref{work89:lem:packingclosure} and monotonicity that
\[
\Del_\mu^q(K_i)=\Del_\mu^q(E_i\cap K)\le\Del_\mu^q(E_i).
\]
Thus every cover can be replaced by a compact cover without increasing
the supremum. Since compact covers are included among all covers,
\eqref{work89:eq:compactpacking} follows.
\end{proof}

Fix $\mu\in\Rad(\R^d)$ and $q,t\in\R$.
The countable-cover definition gives $\PP_\mu^{q,t}(\varnothing)=0$.
If $A\subset B$, every cover of $B$ also covers $A$, so
$\PP_\mu^{q,t}(A)\le\PP_\mu^{q,t}(B)$.
To prove countable subadditivity, let $A_j\subset\R^d$ for $j\ge1$.
Suppose $\sum_{j=1}^\infty\PP_\mu^{q,t}(A_j)<\infty$, and fix $\eta>0$.
For every $j\ge1$, choose a cover
$A_j\subset\bigcup_{k=1}^\infty E_{j,k}$ such that
\[
\sum_{k=1}^\infty\overline\PP_\mu^{q,t}(E_{j,k})
\le\PP_\mu^{q,t}(A_j)+\eta2^{-j}.
\]
Since $\bigcup_{j=1}^\infty A_j\subset\bigcup_{j,k\ge1}E_{j,k}$, we have 
\[
\PP_\mu^{q,t}\Bigl(\bigcup_{j=1}^\infty A_j\Bigr)
\le\sum_{j=1}^\infty\sum_{k=1}^\infty\overline\PP_\mu^{q,t}(E_{j,k})
\le\sum_{j=1}^\infty\PP_\mu^{q,t}(A_j)+\eta.
\]
Letting $\eta\to0$ proves countable subadditivity. If the sum of the
measures of the $A_j$ is infinite, countable subadditivity is immediate.
Thus $\PP_\mu^{q,t}$ is an outer measure. It follows from \cite{OlsenFormalism} that $\PP_\mu^{q,t}$ is a metric outer measure on $\R^d$.
Every Borel set is therefore measurable for this outer measure, and
its restriction to Borel sets is a measure.

\begin{lemma}\label{work89:lem:certificate}
Let $(K,\mu,q)\in S_d$ and $c\in\R$.
Then $\Dim_\mu^q(K)\ge c$ if and only if, for every $a<c$,
there is a nonempty compact $L\subset K$ such that
\begin{equation}\label{work89:eq:certificate}
\Del_\mu^q(L\cap\overline U)\ge a
\quad\text{for every bounded open rational ball $U$ meeting $L$.}
\end{equation}
\end{lemma}
\begin{proof}
We follow the support and Baire category argument in
\cite[Lemmas 4.4--4.5]{OlsenMeasurability}, using
Lemma~\ref{work89:lem:compactpacking} for compact covers.
Suppose $a<c\le\Dim_\mu^q(K)$. Then $\PP_\mu^{q,a}(K)=\infty$.
Let $\nu$ be the Borel measure on $\R^d$ defined by
$\nu(A)=\PP_\mu^{q,a}(A\cap K)$ for every Borel $A\subset\R^d$.
Enumerate the bounded open rational balls as $(U_j)_{j\ge1}$ and define
\[
L=\R^d\setminus\bigcup_{\substack{j\ge1\\\nu(U_j)=0}}U_j.
\]
By countable subadditivity, we have 
\[
\nu(\R^d\setminus L)
\le\sum_{\substack{j\ge1\\\nu(U_j)=0}}\nu(U_j)=0.
\]
Every point outside the closed set $K$ lies in some $U_j$ contained
in $\R^d\setminus K$, and such a ball has $\nu$-measure $0$.
Thus $L\subset K$. Since $L$ is closed and
$\nu(L)=\nu(K)=\infty$, it is nonempty and compact.

Every bounded open rational ball $U$ meeting $L$ has $\nu(U)>0$ by
the definition of $L$. Consequently, we have 
\[
\PP_\mu^{q,a}(L\cap U)=\nu(L\cap U)=\nu(U)>0.
\]
For every $E\subset\R^d$, the cover consisting of $E$ alone gives
$\Dim_\mu^q(E)\le\Del_\mu^q(E)$. It follows from the  monotonicity that 
\[
\Del_\mu^q(L\cap\overline U)
\ge\Dim_\mu^q(L\cap\overline U)
\ge\Dim_\mu^q(L\cap U)\ge a.
\]
This proves the required condition.

Conversely, suppose the condition holds and $\Dim_\mu^q(K)<c$.
Choose $a\in\R$ with $\Dim_\mu^q(K)<a<c$.
By \eqref{work89:eq:compactpacking}, there are compact sets $K_i$
covering $K$ such that $\sup_{i\ge1}\Del_\mu^q(K_i)<a$.
Let $L\subset K$ be a nonempty compact set satisfying the assumed
condition for this $a$.
The closed sets $L\cap K_i$ cover $L$. By the Baire category theorem,
there are an open set $V$ meeting $L$ and an index $i$ such that
$L\cap V\subset K_i$.
Choose $x\in L\cap V$ and a bounded open rational ball $U$ with
$x\in U$ and $\overline U\subset V$. Then
$L\cap\overline U\subset K_i$, and hence
\[
\Del_\mu^q(L\cap\overline U)\le\Del_\mu^q(K_i)<a,
\]
contradicting \eqref{work89:eq:certificate}.
\end{proof}

\begin{theorem}\label{work89:thm:dimP}
For every $c\in\R$, the set
$\{(K,\mu,q)\in S_d:\Dim_\mu^q(K)\ge c\}$ is analytic.
Consequently the packing dimension is
$\sigma(\mathscr A(S_d))$-measurable, answering Question 4.11 of
\cite{OlsenMeasurability} affirmatively on its full domain.
\end{theorem}
\begin{proof}
Adjoin the empty set as an isolated point to $\K(\R^d)$, and extend
$\Del_\mu^q$ by $\Del_\mu^q(\varnothing)=-\infty$.
For a fixed compact $C\subset\R^d$, the map $L\mapsto L\cap C$ into
this enlarged hyperspace is Borel. Indeed, for an open $U\ne\R^d$
and $m\ge1$, define
\[
C_m=C\cap\{z\in\R^d:\dist(z,\R^d\setminus U)\ge1/m\}.
\]
These sets are compact and $C\cap U=\bigcup_{m=1}^\infty C_m$, so
\[
\{L:L\cap C\cap U\ne\varnothing\}
=\bigcup_{m=1}^\infty\{L:L\cap C_m\ne\varnothing\}.
\]
Each set on the right is closed. For $U=\R^d$, the set
$\{L:L\cap C\ne\varnothing\}$ is also closed.
The set $\{L:L\cap C\subset U\}$ is open because its complement is
$\{L:L\cap(C\setminus U)\ne\varnothing\}$, which is closed.
The sets $\{M:M\cap U\ne\varnothing\}$ and $\{M:M\subset U\}$,
where $M\in\K(\R^d)\cup\{\varnothing\}$ and $U\subset\R^d$ is open,
form a subbasis for the topology of the enlarged hyperspace. Thus
$L\mapsto L\cap C$ is Borel.

Enumerate the bounded open rational balls as $(U_j)_{j\ge1}$.
For $a\in\R$, define $B_a\subset S_d\times\K(\R^d)$ to consist of
the points $(K,\mu,q,L)$ with $L\subset K$ such that, for every $j\ge1$,
\[
L\cap U_j=\varnothing
\quad\text{or}\quad
\Del_\mu^q(L\cap\overline U_j)\ge a.
\]
The relation $L\subset K$ is closed, and each condition
$L\cap U_j=\varnothing$ is closed. The extension of the map in
Lemma~\ref{work89:lem:packingBorel} to the isolated empty set is Borel.
Composing it with the Borel intersection map shows that each remaining
condition is Borel. Hence $B_a$ is Borel.
Let $A_a$ be its projection onto $S_d$. Suppose a witness exists for
every $c-1/m$, $m\ge1$. Given $a<c$, choose $m\ge1$ with $1/m<c-a$.
The witness for
$c-1/m$ then satisfies
$\Del_\mu^q(L\cap\overline U)\ge c-1/m>a$ for every bounded open
rational ball $U$ meeting $L$. Conversely, the condition for every
$a<c$ includes each $a=c-1/m$. Lemma~\ref{work89:lem:certificate}
therefore gives that 
\[
\{\Dim_\mu^q(K)\ge c\}=\bigcap_{m\ge1}A_{c-1/m}.
\]
This intersection is the projection onto $S_d$ of the Borel set
\[
\{(K,\mu,q,(L_m)_{m\ge1}):
(K,\mu,q,L_m)\in B_{c-1/m}\text{ for every }m\ge1\}
\]
in $S_d\times\K(\R^d)^{\mathbb N}$.
Since $\K(\R^d)$ is Polish, its countable product is Polish. The
projection is therefore analytic. Upper closed rays generate the extended-real
Borel sigma-algebra, proving the measurability assertion.
\end{proof}

\subsection{Centered Hausdorff measures of closed affine sections}\label{work89:part:5}
For $0<m<n$, let $G(n,m)$ be the Grassmannian of $m$-dimensional linear
subspaces of $\R^n$, with the topology induced by the operator-norm
distance between orthogonal projections.
For $\Pi\in G(n,m)$, write $p_{\Pi^\perp}:\R^n\to\Pi^\perp$ for
orthogonal projection.
For $t\ge0$ and $E\subset\R^n$, the centered Hausdorff measure is defined by
\[
\CC^t(E)=\HH_\mu^{0,t}(E),
\]
where $\mu$ is any measure in $\Rad(\R^n)$.
This value is independent of $\mu$, since $a^0=1$ for every $a\ge0$.
It follows from \cite[Section 2.1]{OlsenMeasurability} that $\CC^t$ restricts to a
measure on Borel sets, and, for $t>0$,
\[
\mathcal H^t(E)\le\CC^t(E)\le2^t\mathcal H^t(E),
\]
where $\mathcal H^t$ denotes ordinary Hausdorff measure.

\begin{theorem}\label{work89:thm:sections}
Let $F\subset\R^n$ be closed, $0<m<n$, and $t\ge0$.
The map
\[
G(n,m)\times\R^n\longrightarrow[0,\infty],\qquad
(\Pi,x)\longmapsto\CC^t(F\cap(\Pi+x))
\]
is Borel measurable. In particular, Conjecture 5.2 of
\cite{OlsenMeasurability} is false for every $t>0$.
\end{theorem}
\begin{proof}
By Theorem~\ref{work89:thm:H} with $q=0$ and any fixed
$\mu\in\Rad(\R^n)$, the map $K\mapsto\CC^t(K)$ is Borel on
$\K(\R^n)$. Extend this map to the isolated empty set by assigning the value $0$ there.
For $k\ge1$, define
\[
C_k=F\cap B(0,k)\quad\text{and}\quad K_k(\Pi,x)=C_k\cap(\Pi+x).
\]
The set $C_k$ is compact and may be empty.

For every compact $A\subset\R^n$, the set
\[
\{(\Pi,x):(\Pi+x)\cap A\ne\varnothing\}
\]
is closed. Indeed, a point $z\in A$ belongs to $\Pi+x$ if and only if
$p_{\Pi^\perp}(z-x)=0$. Orthogonal projections depend continuously on
$\Pi$, so the incidence relation is closed. Since $A$ is compact, the
projection of this relation onto $G(n,m)\times\R^n$ is closed.
For an open $U\ne\R^n$ and $\ell\ge1$, define
\[
A_{k,\ell}=C_k\cap
\{z\in\R^n:\dist(z,\R^n\setminus U)\ge1/\ell\}.
\]
These sets are compact and
$C_k\cap U=\bigcup_{\ell=1}^\infty A_{k,\ell}$. Hence
\[
\{(\Pi,x):K_k(\Pi,x)\cap U\ne\varnothing\}
=\bigcup_{\ell=1}^\infty
\{(\Pi,x):(\Pi+x)\cap A_{k,\ell}\ne\varnothing\}
\]
is Borel. For $U=\R^n$, the set
$\{(\Pi,x):K_k(\Pi,x)\ne\varnothing\}$ is closed by taking $A=C_k$.
For any open $U$, the set $\{(\Pi,x):K_k(\Pi,x)\subset U\}$ is open
because its complement is
$\{(\Pi,x):(\Pi+x)\cap(C_k\setminus U)\ne\varnothing\}$,
which is closed. As in the proof of Theorem~\ref{work89:thm:dimP},
these inverse images show that $K_k$ is a Borel map into the hyperspace
$\K(\R^n)\cup\{\varnothing\}$, with the empty set isolated.

Thus $(\Pi,x)\mapsto\CC^t(K_k(\Pi,x))$ is Borel for every $k\ge1$.
For every $(\Pi,x)$, we have
\[
K_k(\Pi,x)\subset K_{k+1}(\Pi,x)\quad\text{and}\quad
\bigcup_{k=1}^\infty K_k(\Pi,x)=F\cap(\Pi+x).
\]
All these sets are closed. Since $\CC^t$ is a measure on Borel sets,
continuity from below gives that 
\[
\CC^t(F\cap(\Pi+x))
=\lim_{k\to\infty}\CC^t(K_k(\Pi,x)).
\]
The limit is Borel, proving the assertion.
\end{proof}

At $t=0$, $\CC^0$ is counting measure. To see this, let
$A=\{x_1,\ldots,x_N\}$ consist of $N\ge2$ distinct points and choose
$0<\delta<\frac12\min_{1\le i<j\le N}|x_i-x_j|$.
For every centered $\delta$-cover $(B(z_j,r_j))_{j\in J}$ of $A$,
the inequality $2r_j<2\delta<\min_{1\le i<k\le N}|x_i-x_k|$
gives $\#(A\cap B(z_j,r_j))\le1$ for every $j\in J$. Thus
\[
N\le\sum_{j\in J}\#(A\cap B(z_j,r_j))\le\sum_{j\in J}1.
\]
On the other hand, we have 
\[
A\subset\bigcup_{i=1}^N B(x_i,\delta/2)\quad\text{and}\quad
\sum_{i=1}^N1=N.
\]
Taking the infimum over covers gives
$\overline\HH_{\mu,\delta}^{0,0}(A)=N$ for every
$\mu\in\Rad(\R^n)$.
A singleton has value $1$ and the empty set has value $0$.
Taking the radius limit and the subset supremum therefore gives
$\CC^0(A)=|A|$ for every finite $A$.
Every infinite $E$ contains finite subsets of arbitrarily large
cardinality, so $\CC^0(E)=\infty$. Thus, for all $E\subset\R^n$, we obtain that 
\[
\CC^0(E)=\sup_{A\subset E,\ A\text{ finite}}|A|.
\]

For $t>m$, the inclusion $F\cap(\Pi+x)\subset\Pi+x$ and the
Hausdorff comparison give
\[
\CC^t(F\cap(\Pi+x))\le2^t\mathcal H^t(\Pi+x)=0
\]
for every $(\Pi,x)\in G(n,m)\times\R^n$.
For $t>0$, Theorem~\ref{work89:thm:H} at $q=0$ also refutes
Conjecture 3.7 in \cite{OlsenMeasurability}.
Our result on packing dimension does not address the measurability of the
packing measure in Conjecture 4.10.

\section{Questions and Conjectures on Multifractal Sierpinski Sponges}\label{paper:work90}

In this section, we examine Olsen's questions and conjectures on self-affine multifractal Sierpinski sponges using the original Euclidean-ball definitions \cite{Olsen1998}. Three-dimensional examples refute the proposed removal of separation in both Hausdorff cases by producing local dimensions in ranges asserted to be empty. Under (II), the Legendre transform of the packing function equals a finite-scale ball-counting spectrum. For the fine packing conjecture, we prove the uniform case without separation and give a counterexample satisfying (II) in the second case.

Under (II), both critical measures are positive and finite when their critical exponents coincide, and both are infinite otherwise. In the finite case, their restrictions to the attractor are exactly proportional. The two printed formulations of the critical-measure condition are equivalent for strictly increasing bases but may differ when bases repeat. A dyadic example without (II) has equal critical exponents, critical Hausdorff measure $0$ and positive critical packing measure. It gives negative answers to the unrestricted proportionality and comparison questions.

\subsection{The model and the original questions}\label{work90:part:1}

Let $d\ge1$ and let $1<n_1\le\cdots\le n_d$ be integer bases. Choose a nonempty set
\[
 I\subset\prod_{l=1}^d\{0,\ldots,n_l-1\}.
\]
For $i=(i_1,\ldots,i_d)\in I$, define $S_i:\R^d\to\R^d$ coordinatewise. For $x\in\R^d$ and $1\le l\le d$, put
\begin{equation}\label{work90:eq:maps}
 S_i(x)_l=\frac{x_l+i_l}{n_l}.
\end{equation}
The compact attractor $K$ satisfies $K=\bigcup_{i\in I}S_i(K)$. Fix $p_i>0$ with $\sum_{i\in I}p_i=1$. The probability measure $\mu\in\mathcal M(K)$ is the image of the Bernoulli measure with probabilities $p_i$ under the coding map $\pi:I^{\N}\to K$. For $\omega\in I^{\N}$ and $1\le l\le d$, this map is defined by
\[
 \pi(\omega)_l=\sum_{j=1}^{\infty}\frac{\omega_{j,l}}{n_l^j}.
\]
The measure $\mu$ has support $K$. We extend it to $\R^d$ by $\mu(A)=\mu(A\cap K)$ for every Borel $A\subset\R^d$. For $i\in I$ and $1\le l\le d$, write $i|l=(i_1,\ldots,i_l)$ for its length-$l$ prefix. Set $I_l=\{i|l:i\in I\}$ and $I_0=\{\varnothing\}$. For $1\le l\le d$ and $u\in I_l$, define
\begin{equation}\label{work90:eq:prefix}
 m_l(u)=\sum_{i\in I:i|l=u}p_i\quad\text{and}\quad
 p_l(u_l\mid u^-)=\frac{m_l(u)}{m_{l-1}(u^-)},
\end{equation}
where $m_0(\varnothing)=1$ and $u^-$ is obtained by deleting the last coordinate of $u$. For $N\ge1$ and $u=(u_1,\ldots,u_N)\in I^N$, define $S_u=S_{u_1}\circ\cdots\circ S_{u_N}$ and $K_u=S_u(K)$. These are the full-symbol cylinders; each $u_j\in I$ is a complete digit vector.

Olsen's condition (II) states that, for $1\le l\le d$ and $i,i'\in I$ agreeing in coordinates $1,\ldots,l-1$ and differing in coordinate $l$, one has $|i_l-i'_l|>1$. We impose (II) only where it is stated. Equal successive bases remain allowed.

We use the closed Euclidean balls, centered covers and packings of Definition~\ref{work84:def:measures}. We use also the critical exponents $b_\mu(q)$ and $B_\mu(q)$ from Definition~\ref{work84:def:measures}. Each measure has value $\infty$ below its critical exponent and $0$ above it; its critical value need not be positive or finite. For $\alpha\in\R$, the exact local-dimension level and its two fine spectra are defined by
\begin{equation}\label{work90:eq:level}
 \begin{gathered}
 \Delta_\mu(\alpha)=
 \left\{x\in K:\lim_{r\downarrow0}\frac{\log\mu(B(x,r))}{\log r}=\alpha\right\},
 \\ f_\mu(\alpha)=\dimH\Delta_\mu(\alpha)\quad\text{and}\quad
 F_\mu(\alpha)=\dimP\Delta_\mu(\alpha).
 \end{gathered}
\end{equation}

For $q\in\R$ and $i\in I$, put $\beta_i(q)=0$. For $l=d,d-1,\ldots,1$ and $u\in I_{l-1}$, define $\beta_u(q)$ recursively by
\begin{equation}\label{work90:eq:beta}
 \sum_{v\in I_l:v^-=u}p_l(v_l\mid u)^q
                     n_l^{\beta_v(q)-\beta_u(q)}=1.
\end{equation}
Write $\beta=\beta_\varnothing$. For $1\le l\le d$, set $a_l=1/\log n_l$ and $Z_l(q)=\sum_{u\in I_l}m_l(u)^q$. Put $a_{d+1}=0$ and define
\begin{equation}\label{work90:eq:gamma}
 \gamma(q)=\sum_{l=1}^d(a_l-a_{l+1})\log Z_l(q).
\end{equation}
The Legendre convention is $\phi^*(\alpha)=\inf_{q\in\R}(q\alpha+\phi(q))$. Define the endpoint slopes by
\[
 \underline a=\lim_{q\to+\infty}(-\beta'(q)),\qquad
 \overline a=\lim_{q\to-\infty}(-\beta'(q)),
\]
\[
 \underline A=\lim_{q\to+\infty}(-\gamma'(q)),\qquad
 \overline A=\lim_{q\to-\infty}(-\gamma'(q)).
\]
By \cite[Theorems~3.4.1 and 4.1.3]{Olsen1998}, under (II) one has
\begin{equation}\label{work90:eq:known}
 b_\mu=\beta,\qquad B_\mu=\gamma\quad\text{and}\quad \beta\le\gamma.
\end{equation}
Equality $\beta(q)=\gamma(q)$ at a fixed $q$ is equivalent to constancy of $\beta_u(q)$ on $I_l$ at each strict transition $n_l<n_{l+1}$. The source uses the same positive probabilities, diagonal maps and closed Euclidean balls; the cutoff comparison above identifies its regularizations with ours. We do not apply \eqref{work90:eq:known} to examples without (II).

Section~4 of \cite{Olsen1998} states that two formulations of its condition $(I_q)$ are equivalent. For fixed $q\in\R$, they require, respectively, the following assertions at every $1\le l<d$ with $n_l<n_{l+1}$:
\begin{align*}
 &(O_q):\quad \sum_{v\in I_{l+1}:v^-=u}p_{l+1}(v_{l+1}\mid u)^q
       \text{ is independent of }u\in I_l;\\
 &(R_q):\quad \beta_u(q)\text{ is independent of }u\in I_l.
\end{align*}
Downward induction in \eqref{work90:eq:beta} proves their equivalence when all successive bases are strictly increasing. They can differ when bases repeat, as shown in Example~\ref{work90:ex:literal}.

In the source's Case $1'$, the probability vector defines a Bernoulli image measure of maximal Hausdorff dimension. Put $s_u=\beta_u(0)$. For $1\le l\le d$ and $v\in I_l$ with $u=v^-$, its conditional probabilities satisfy
\begin{equation}\label{work90:eq:caseprime}
 p_l(v_l\mid u)=n_l^{s_v-s_u}.
\end{equation}
Then $s=\beta(0)$ and $\beta(q)=s(1-q)$. Case $2'$ is its complement. For the same ranges of $l,v,u$, Case $1''$ is specified by
\begin{equation}\label{work90:eq:casedouble}
 p_l(v_l\mid u)=\frac{|I_{l-1}|}{|I_l|},
\end{equation}
and Case $2''$ is its complement. For every $1\le l\le d$ and $u\in I_{l-1}$, summing the conditional probabilities in \eqref{work90:eq:casedouble} gives that
\[
 |\{v\in I_l:v^-=u\}|=\frac{|I_l|}{|I_{l-1}|}.
\]

Conjecture 4.1.5 asks whether all conclusions of Theorem 4.1.4 remain valid without (II): in Case $1'$, the only attained exponent is $s$ and $f_\mu(s)=s$; in Case $2'$, $f_\mu=\beta^*$ on $(\underline a,\overline a)$ and the levels outside $[\underline a,\overline a]$ are empty. Question 4.1.6 concerns $B_\mu^*$ on $(\underline A,\underline a)\cup(\overline a,\overline A)$. Conjecture 4.1.7 concerns $F_\mu(s)=s$ in Case $1''$ and $F_\mu=\gamma^*$ on $(\underline a,\overline a)$ in Case $2''$. Conjectures 4.1.10 and 4.1.11 concern the critical measures under (II). Olsen's Remark (4), equation (4.10), and Question 4.1.12 ask for exact proportionality and a finite two-sided comparison on every Borel subset when $b_\mu(q)=B_\mu(q)$.

Jordan and Rams \cite{JordanRams2011} prove the spectrum formula for the planar model without separation. Reeve \cite[Section 7, Example 3]{Reeve2012} gives an earlier counterexample to Conjecture 4.1.7; the later packing analysis of Jordan and Rams \cite{JordanRams2015} studies this failure further. The finite-scale interpretation is part of classical coarse multifractal analysis; see Riedi \cite[Theorem 7]{Riedi1995}. Our proof specifies the equal-radius ball count for this model. The critical-measure arguments include the ordinary $q=0$ phenomena studied for self-affine carpets by Peres \cite{PeresPacking,PeresHausdorff}.

\subsection{The finite-scale meaning of the packing transform}\label{work90:part:2}

For $0<r<1$, put $L=\log(1/r)$, $k_l(r)=\lfloor a_lL\rfloor$ for $1\le l\le d$, and $k_{d+1}(r)=0$. For $\omega\in I^{\N}$ and $1\le l\le d$, set $z_l(\omega,r)=\sum_{j=1}^{k_l(r)}\omega_{j,l}n_l^{-j}$. Define the closed approximate rectangle and its portion of the attractor by
\[
 Q(\omega,r)=\prod_{l=1}^d[z_l(\omega,r),z_l(\omega,r)+n_l^{-k_l(r)}]\quad\text{and}\quad C_r(\omega)=K\cap Q(\omega,r).
\]
The corresponding set of codes is
\[
 \Omega_r(\omega)=\{\eta\in I^{\N}:\eta_{j,l}=\omega_{j,l}
       \text{ for }1\le l\le d,\ 1\le j\le k_l(r)\}.
\]
Under (II), distinct such rectangles have distance at least $r$. Indeed, choose the least coordinate $l$ in which their prescribed digits differ and the first differing time $j\le k_l(r)$. Since $k_m(r)\ge k_l(r)$ for $m<l$, the earlier coordinates agree at time $j$, so (II) gives $|\omega_{j,l}-\eta_{j,l}|\ge2$. After accounting for the remaining digits and the length of the terminal interval, we obtain
\[
 \dist(Q(\omega,r),Q(\eta,r))
 \ge (|\omega_{j,l}-\eta_{j,l}|-1)n_l^{-j}\ge r.
\]
Every point of $K$ has a code, and $\pi(\Omega_r(\omega))\subset Q(\omega,r)$. The disjointness of the rectangles therefore gives $\pi(\Omega_r(\omega))=C_r(\omega)$. These sets form a finite disjoint partition $\mathscr C_r$ of $K$. For every $C\in\mathscr C_r$, one has $\diam C\le Dr$, where $D=(\sum_{l=1}^d n_l^2)^{1/2}$, since $r\le n_l^{-k_l(r)}<n_lr$. Independence of the complete digit vectors and \eqref{work90:eq:prefix} give
\begin{equation}\label{work90:eq:cellmass}
 \mu(C_r(\omega))=
 \prod_{l=1}^d\prod_{j=k_{l+1}(r)+1}^{k_l(r)}m_l(\omega_j|l)
 =\prod_{l=1}^d\prod_{j=1}^{k_l(r)}p_l(\omega_{j,l}\mid\omega_j|(l-1)).
\end{equation}

Under (II), for each fixed $b>0$ there are $C_b\ge1$ and $r_b>0$ such that, for $\omega\in I^{\N}$, $x=\pi(\omega)$ and $0<r<r_b$,
\begin{equation}\label{work90:eq:ballcell}
 C_b^{-1}\mu(C_r(\omega))\le\mu(B(x,br))\le C_b\mu(C_r(\omega)).
\end{equation}
By the diameter and separation estimates, we have 
\[
 C_{r/(2D)}(\omega)\subset B(x,r)\quad\text{and}\quad
 B(x,r)\cap K\subset C_{2n_1r}(\omega)
\]
when $2n_1r<1$. For fixed $c>0$, $1\le l\le d$ and sufficiently small $r$, one has
\[
 |k_l(cr)-k_l(r)|\le\left\lceil\frac{|\log c|}{\log n_l}\right\rceil+1.
\]
Set $p_*=\min\{p_l(v_l\mid v^-):1\le l\le d,\ v\in I_l\}>0$. Cancelling the common factors in \eqref{work90:eq:cellmass} gives
\[
 p_*^{\sum_{l=1}^d|k_l(cr)-k_l(r)|}
 \le\frac{\mu(C_{cr}(\omega))}{\mu(C_r(\omega))}
 \le p_*^{-\sum_{l=1}^d|k_l(cr)-k_l(r)|}.
\]
Apply these bounds with $c=b/(2D)$ and $c=2n_1b$ to obtain \eqref{work90:eq:ballcell}. In particular, the cases $b=1,2$ give a constant $C$ such that $\mu(B(x,2r))\le C\mu(B(x,r))$ for $x\in K$ and sufficiently small $r$. The same comparisons hold with $\mu$ replaced by $\pi_*(\bigotimes_{j=1}^{\infty}w_j)$ if each $w_j$ is a probability vector on $I$ and $\inf_{j\ge1,\,i\in I}w_j(i)>0$: all corresponding conditional probabilities have this common positive lower bound.

For $\alpha\in\R$, $\varepsilon>0$ and $0<r<1$, let $N_B(\alpha,\varepsilon,r)$ be the largest number of pairwise disjoint closed balls $B(x_j,r)$, with $x_j\in K$, satisfying
\[
 \left|\frac{-\log\mu(B(x_j,r))}{\log(1/r)}-\alpha\right|<\varepsilon.
\]
This number is finite because $K$ is compact; it is $0$ if no center satisfies the condition. Using $\log0=-\infty$, define the lower and upper counting exponents by
\[
 \underline f^{\mathrm c}_\mu(\alpha)=
 \lim_{\varepsilon\downarrow0}\liminf_{r\downarrow0}
       \frac{\log N_B(\alpha,\varepsilon,r)}{\log(1/r)}
\]
and 
\[
 \overline f^{\mathrm c}_\mu(\alpha)=
 \lim_{\varepsilon\downarrow0}\limsup_{r\downarrow0}
       \frac{\log N_B(\alpha,\varepsilon,r)}{\log(1/r)}.
\]
The outer limits exist in the extended real numbers by monotonicity in $\varepsilon$.

\begin{figure}[htbp]
\centering
\begin{tikzpicture}[x=1cm,y=1cm,font=\small]
  \path[fill=FigureBlue!17]
    (0,0) -- (2.8,0) -- (2.8,.5) -- (5.6,.5) --
    (5.6,1) -- (8.4,1) -- (8.4,1.5) -- (0,1.5) -- cycle;
  \draw[black!32,line width=.4pt]
    (0,0) rectangle (8.4,1.5)
    (0,.5) -- (8.4,.5) (0,1) -- (8.4,1);
  \draw[FigureBlue,line width=.65pt]
    (0,0) -- (2.8,0) (2.8,.5) -- (5.6,.5) (5.6,1) -- (8.4,1);
  \draw[FigureRed,dashed,line width=.65pt]
    (2.8,-.12) -- (2.8,1.58) (5.6,-.12) -- (5.6,1.58);

  \node at (1.4,1.86) {$1\le j\le k_3$};
  \node at (4.2,1.86) {$k_3<j\le k_2$};
  \node at (7,1.86) {$k_2<j\le k_1$};
  \node[anchor=east] at (-.15,1.25) {$\omega_{j,1}$};
  \node[anchor=east] at (-.15,.75) {$\omega_{j,2}$};
  \node[anchor=east] at (-.15,.25) {$\omega_{j,3}$};

  \node[anchor=east] at (-.15,-.36) {Prefix type};
  \node at (1.4,-.36) {$v_3$};
  \node at (4.2,-.36) {$v_2$};
  \node at (7,-.36) {$v_1$};
\end{tikzpicture}
\caption{Prescribed digits (shaded) and prefix types for $d=3$, with
$k_l=k_l(r)$. In each nonempty block, $v_l$ records the frequencies of
the length-$l$ prefixes.}
\label{fig:prefix-time-blocks}
\end{figure}
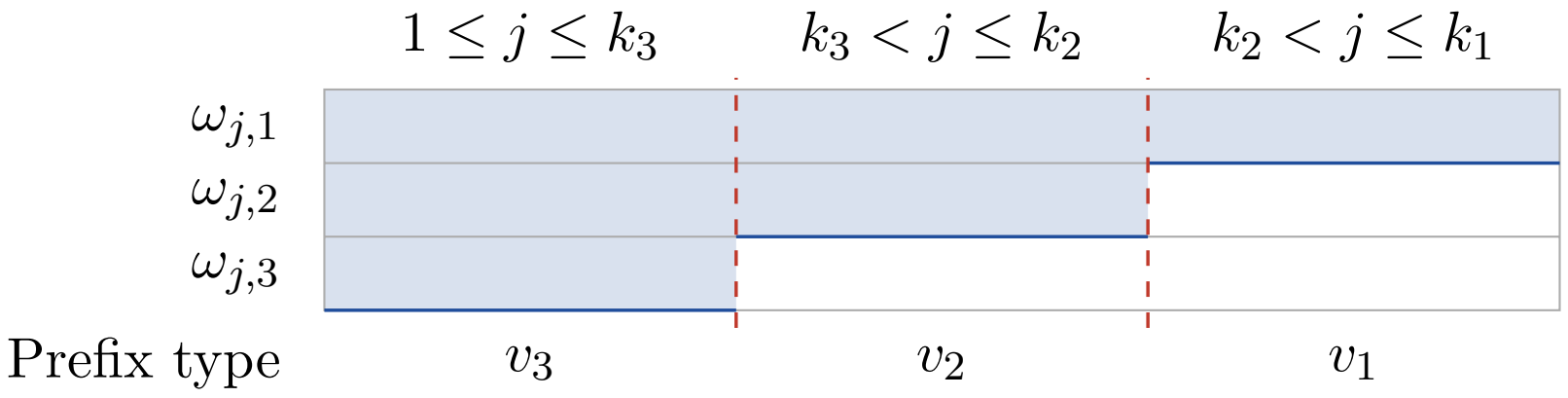

For $1\le l\le d$ and a probability vector $v_l$ on $I_l$, set
\[
 H(v_l)=-\sum_{u\in I_l}v_l(u)\log v_l(u)\quad\text{and}\quad
 C_l(v_l)=-\sum_{u\in I_l}v_l(u)\log m_l(u),
\]
with $0\log0=0$. Write $c_l=a_l-a_{l+1}$. For $v=(v_1,\ldots,v_d)$, define
\[
 A(v)=\sum_{l=1}^d c_lC_l(v_l)\quad\text{and}\quad D(v)=\sum_{l=1}^d c_lH(v_l).
\]
Each $v_l$ describes the prefixes at the times $k_{l+1}(r)<j\le k_l(r)$. These time intervals are disjoint, so the vectors are chosen independently, without a common-marginal requirement.
Figure~\ref{fig:prefix-time-blocks} shows the time blocks for $d=3$.

\begin{theorem}\label{work90:thm:coarse}
Under (II), for every $\alpha\in[\underline A,\overline A]$, one has 
\begin{equation*}
 \underline f^{\mathrm c}_\mu(\alpha)
 =\overline f^{\mathrm c}_\mu(\alpha)
 =\max_{A(v)=\alpha}D(v)=\gamma^*(\alpha)=B_\mu^*(\alpha).
\end{equation*}
Both counting exponents are $-\infty$ outside this interval.
\end{theorem}
\begin{proof}
Set $h_l=k_l(r)-k_{l+1}(r)$ for $1\le l\le d$. Each cell is specified by a prefix in $I_l$ at each time $k_{l+1}(r)<j\le k_l(r)$. At each time, the chosen prefix extends to a digit vector in $I$. Thus every such choice specifies a cell. For $C=C_r(\omega)$ and $u\in I_l$, define
\[
 N_l(u)=|\{j:k_{l+1}(r)<j\le k_l(r),\ \omega_j|l=u\}|.
\]
If $c_l>0$, then $h_l>0$ for all sufficiently small $r$, and we put $v_l(u)=N_l(u)/h_l$. If $c_l=0$, then $n_l=n_{l+1}$ and $h_l=0$; all counts are $0$, and we fix an arbitrary probability vector $v_l$ on $I_l$. Let $\mathscr V_r$ be the finite set of type vectors obtained in this way, with these fixed vectors in the inactive blocks. For $v\in\mathscr V_r$, let $\mathscr T_r(v)$ be the cells of type $v$. The number of cells of each type is
\[
 |\mathscr T_r(v)|=\prod_{l=1}^d\frac{h_l!}{\prod_{u\in I_l}N_l(u)!}.
\]
The multinomial bounds give
\begin{equation}\label{work90:eq:typebound}
 \prod_{l=1}^d(h_l+1)^{-|I_l|}\exp\left(\sum_{l=1}^d h_lH(v_l)\right)
 \le|\mathscr T_r(v)|\le
 \exp\left(\sum_{l=1}^d h_lH(v_l)\right).
\end{equation}
Inactive blocks contribute a factor $1$. Moreover, $|\mathscr V_r|\le\prod_{l=1}^d(h_l+1)^{|I_l|}$. Define
\[
 A_r(v)=\sum_{l=1}^d\frac{h_l}{L}C_l(v_l)\quad\text{and}\quad
 D_r(v)=\sum_{l=1}^d\frac{h_l}{L}H(v_l).
\]
For $C\in\mathscr T_r(v)$, \eqref{work90:eq:cellmass} gives $-\log\mu(C)/L=A_r(v)$. Since $|h_l/L-c_l|\le2/L$, the following estimates hold uniformly on the product of the probability simplexes:
\[
 |A_r(v)-A(v)|\le\frac2L\sum_{l=1}^d\max_{u\in I_l}(-\log m_l(u))
\]
and 
\[
 |D_r(v)-D(v)|\le\frac2L\sum_{l=1}^d\log|I_l|.
\]
It follows from \eqref{work90:eq:typebound} that 
\[
 0\le D_r(v)-\frac{\log|\mathscr T_r(v)|}{L}
 \le\frac1L\sum_{l=1}^d|I_l|\log(h_l+1).
\]
Here $h_l\le a_lL+1$, so
\[
 \lim_{r\downarrow0}\frac1L\sum_{l=1}^d|I_l|\log(h_l+1)=0.
\]

The function $A$ is linear on the product of the probability simplexes, and its range is an interval. Its endpoints, which also follow by differentiating \eqref{work90:eq:gamma}, are
\[
 \min_v A(v)=\sum_{l=1}^d c_l(-\log\max_{u\in I_l}m_l(u))=\underline A
\]
and 
\[
 \max_v A(v)=\sum_{l=1}^d c_l(-\log\min_{u\in I_l}m_l(u))=\overline A.
\]
Define the cell count by
\[
 N_C(\alpha,\varepsilon,r)=
 \left|\left\{C\in\mathscr C_r:
       \left|\frac{-\log\mu(C)}{L}-\alpha\right|<\varepsilon\right\}\right|.
\]
Fix $\alpha\in[\underline A,\overline A]$ and $\varepsilon>0$. For every $\rho>0$, the uniform estimates above and the type count give, for all sufficiently small $r$,
\[
 \frac{\log N_C(\alpha,\varepsilon,r)}{L}
 \le\max_{|A(v)-\alpha|\le\varepsilon+\rho}D(v)+\rho
       +\frac1L\sum_{l=1}^d|I_l|\log(h_l+1).
\]
The product of the probability simplexes is compact, and $A,D$ are continuous. Taking the upper limit as $r\downarrow0$ and then letting $\rho\downarrow0$ therefore gives
\[
 \limsup_{r\downarrow0}\frac{\log N_C(\alpha,\varepsilon,r)}{L}
 \le\max_{|A(v)-\alpha|\le\varepsilon}D(v).
\]
By compactness and continuity of $D$, we have 
\[
 \lim_{\varepsilon\downarrow0}\max_{|A(v)-\alpha|\le\varepsilon}D(v)
       =\max_{A(v)=\alpha}D(v).
\]

For the reverse bound, fix $v$ with $A(v)=\alpha$. For each $l$ with $c_l>0$, start with the counts $\lfloor h_lv_l(u)\rfloor$ and increase
$h_l-\sum_{u\in I_l}\lfloor h_lv_l(u)\rfloor$ of them by $1$. The resulting counts $N_{l,r}(u)$ sum to $h_l$ and give a type $v_{l,r}(u)=N_{l,r}(u)/h_l$ satisfying $|v_{l,r}(u)-v_l(u)|\le1/h_l$. Keep the fixed vectors in the inactive blocks. Continuity of entropy and the uniform estimates give
\[
 \lim_{r\downarrow0}A_r(v_r)=\alpha\quad\text{and}\quad
 \lim_{r\downarrow0}D_r(v_r)=D(v).
\]
Thus every cell of type $v_r$ is counted by $N_C(\alpha,\varepsilon,r)$ for all sufficiently small $r$. The lower bound in \eqref{work90:eq:typebound} gives
\[
 \liminf_{r\downarrow0}\frac{\log N_C(\alpha,\varepsilon,r)}{L}\ge D(v).
\]
Maximizing over $A(v)=\alpha$ and letting $\varepsilon\downarrow0$ proves
\[
 \lim_{\varepsilon\downarrow0}\liminf_{r\downarrow0}
       \frac{\log N_C(\alpha,\varepsilon,r)}{L}
 =\lim_{\varepsilon\downarrow0}\limsup_{r\downarrow0}
       \frac{\log N_C(\alpha,\varepsilon,r)}{L}
 =\max_{A(v)=\alpha}D(v).
\]
If $\alpha\notin[\underline A,\overline A]$, choose $0<\varepsilon<\frac12\dist(\alpha,[\underline A,\overline A])$. The uniform convergence of $A_r$ to $A$ gives $N_C(\alpha,\varepsilon,r)=0$ for all sufficiently small $r$.

For $q\in\R$ and $1\le l\le d$, the finite entropy inequality gives
\[
 H(v_l)-qC_l(v_l)\le\log Z_l(q),
\]
with equality for $v_l^{(q)}(u)=m_l(u)^q/Z_l(q)$ for $u\in I_l$. Hence $D(v)\le qA(v)+\gamma(q)$. Writing $v^{(q)}=(v_l^{(q)})_{l=1}^d$, we have
\[
 A(v^{(q)})=-\gamma'(q)\quad\text{and}\quad
 D(v^{(q)})=qA(v^{(q)})+\gamma(q).
\]
If $m_l$ is nonuniform for some $l$ with $c_l>0$, then
\[
 \gamma''(q)=\sum_{l=1}^d c_l\Var_{v_l^{(q)}}(\log m_l)>0.
\]
Thus $-\gamma'(q)$ takes every value in $(\underline A,\overline A)$. For each $\alpha$ in this interval, choose $q$ with $A(v^{(q)})=\alpha$. Then
\[
 \max_{A(v)=\alpha}D(v)=\gamma^*(\alpha).
\]

For $1\le l\le d$, define
\[
 I_l^+=\{u\in I_l:m_l(u)=\max_{w\in I_l}m_l(w)\}\quad\text{and}\quad
 I_l^-=\{u\in I_l:m_l(u)=\min_{w\in I_l}m_l(w)\}.
\]
Let $v_l^+$ and $v_l^-$ be the uniform vectors on these sets, respectively. Then $A(v^+)=\underline A$ and $A(v^-)=\overline A$. Factoring the largest or smallest mass out of $Z_l(q)$ gives
\[
 \lim_{q\to+\infty}(q\underline A+\gamma(q))
       =\sum_{l=1}^d c_l\log|I_l^+|=D(v^+)
\]
and
\[
 \lim_{q\to-\infty}(q\overline A+\gamma(q))
       =\sum_{l=1}^d c_l\log|I_l^-|=D(v^-).
\]
Together with $D(v)\le qA(v)+\gamma(q)$, these limits prove the endpoint equalities. If all active $m_l$ are uniform, then $\underline A=\overline A=\gamma(0)$ and $\gamma(q)=\gamma(0)(1-q)$; the same endpoint argument covers this singleton interval.

It remains to transfer cell counts to balls. If $x_1,\ldots,x_m$ lie in one rectangle $Q(\omega,r)$ and their closed radius-$r$ balls are disjoint, then $\bigcup_{i=1}^mB(x_i,r)\subset Q(\omega,r)+[-r,r]^d$. Comparison of Euclidean volumes gives that 
\[
 m\,\operatorname{vol}(B(0,1))r^d
 \le\prod_{l=1}^d(n_l^{-k_l(r)}+2r)
 \le r^d\prod_{l=1}^d(n_l+2).
\]
Choose $M>\prod_{l=1}^d(n_l+2)/\operatorname{vol}(B(0,1))$. By \eqref{work90:eq:ballcell} with $b=1$, a counted ball with center $x=\pi(\omega)$ satisfies $|\log\mu(B(x,r))-\log\mu(C_r(\omega))|\le\log C_1$. Consequently, for every fixed $\alpha\in\R$ and $\varepsilon>0$,
\[
 N_B(\alpha,\varepsilon,r)\le M N_C(\alpha,2\varepsilon,r)
\]
for all sufficiently small $r$.

Conversely, choose $x_C\in C$ from each cell counted by $N_C(\alpha,\varepsilon,r)$. Distinct chosen centers satisfy $|x_C-x_{C'}|\ge r>2r/3$, so their closed radius-$r/3$ balls are disjoint. By \eqref{work90:eq:ballcell} with $b=1/3$,
\[
 \left|\frac{-\log\mu(B(x_C,r/3))}{L+\log3}-\alpha\right|
 \le\varepsilon+
       \frac{\log C_{1/3}+(|\alpha|+\varepsilon)\log3}{L+\log3}.
\]
For sufficiently small $r$ the right-hand side is less than $2\varepsilon$, and hence
\[
 N_B(\alpha,2\varepsilon,r/3)\ge N_C(\alpha,\varepsilon,r).
\]
Since $\log(3/r)=L+\log3$, one has
\[
 \lim_{r\downarrow0}\frac{L}{L+\log3}=1\quad\text{and}\quad
 \lim_{r\downarrow0}\frac{\log M}{L}=0.
\]
Taking logarithms in the two counting inequalities, dividing by the respective logarithmic scales, and taking the successive limits gives, for $\alpha\in[\underline A,\overline A]$,
\[
 \max_{A(v)=\alpha}D(v)
 \le\underline f^{\mathrm c}_\mu(\alpha)
 \le\overline f^{\mathrm c}_\mu(\alpha)
 \le\max_{A(v)=\alpha}D(v).
\]
Outside this interval, the upper counting inequality shows that both exponents are $-\infty$, since the cell counts vanish for all sufficiently small $r$. The Legendre identity proved above and $B_\mu=\gamma$ in \eqref{work90:eq:known} complete the proof.
\end{proof}

Assume (II) and let $\alpha\in(\underline A,\underline a)\cup(\overline a,\overline A)$. Theorem~\ref{work90:thm:coarse} and \cite[Theorem~4.1.4]{Olsen1998} give
\[
 \underline f^{\mathrm c}_\mu(\alpha)=\overline f^{\mathrm c}_\mu(\alpha)
 =B_\mu^*(\alpha)\quad\text{and}\quad \Delta_\mu(\alpha)=\varnothing.
\]
The centers and independent block frequencies counted by $N_B(\alpha,\varepsilon,r)$ may depend on $r$. In the exact level \eqref{work90:eq:level}, one center is fixed before taking the limit. Thus the counting formula answers Question~4.1.6 without requiring a nonempty exact level on these intervals.

\subsection{Removing separation in the Hausdorff conjecture}\label{work90:part:3}

The empty-level assertions of Conjecture~4.1.5 fail in dimension three, in both Case $1'$ and Case $2'$. Each counterexample below uses one Bernoulli probability vector fixed at every digit time. An auxiliary nonstationary product measure is used only to select a point.

\begin{theorem}\label{work90:thm:noII}
There is a three-dimensional sponge with bases $(2,4,16)$ in Case $1'$ for which $s=5/2$ and $\Delta_\mu(639/256)\ne\varnothing$. With the same digit set, there is a positive Bernoulli vector in Case $2'$ and an exponent $\alpha<\underline a$ for which $\Delta_\mu(\alpha)\ne\varnothing$. Both are instances of the original model without (II).
\end{theorem}
\begin{proof}
For $a\in\{0,1\}$ and $b\in\{0,1,2,3\}$, define
\begin{equation}\label{work90:eq:Mrows}
 (M_{00},M_{01},M_{02},M_{03})=(1,1,2,4)\quad\text{and}\quad
 (M_{10},M_{11},M_{12},M_{13})=(4,2,1,1).
\end{equation}
Let $D_1=\{1\}$, $D_2=\{0,1,2,3\}$ and $D_4=\{0,\ldots,15\}$. Each $D_M$ has $M^2$ elements and contains $1$. Put
\begin{equation*}
 I=\{(a,b,c):a\in\{0,1\},\ b\in\{0,1,2,3\},\ c\in D_{M_{ab}}\}.
\end{equation*}
For $\kappa\ge1$, write $Z_\kappa=2+2^\kappa+4^\kappa$ and choose the conditional probabilities
\begin{equation}\label{work90:eq:pkappa}
 p_a=\frac12,\qquad p_b(b\mid a)=\frac{M_{ab}^\kappa}{Z_\kappa}\quad\text{and}\quad
 p_c(c\mid a,b)=M_{ab}^{-2}.
\end{equation}
The rows in \eqref{work90:eq:Mrows} are permutations, so these vectors are normalized and positive. The complete-symbol probability is $M_{ab}^{\kappa-2}/(2Z_\kappa)$. Denote its Bernoulli image under the maps \eqref{work90:eq:maps} by $\mu_\kappa$. The open grid boxes are disjoint, but (II) fails because the first digits $0$ and $1$ are adjacent.

Set $v_{ab}=(\log_2 M_{ab})/2$. At $q=0$, the recursion \eqref{work90:eq:beta} gives
\begin{equation*}
 s_{ab}=v_{ab},\qquad s_a=\log_4(1+1+2+4)=\frac32\quad\text{and}\quad s=\frac52.
\end{equation*}
For $\kappa=1$, the three probabilities in \eqref{work90:eq:pkappa} are $2^{s_a-s}$, $4^{s_{ab}-s_a}$ and $16^{-s_{ab}}$, as required by \eqref{work90:eq:caseprime}. For $\kappa>1$, the middle vector differs from this one, so the resulting measure belongs to Case $2'$. More generally, put $W(t)=2+2^t+4^t$. The functions $\beta_{ab}$ and $\beta_a$ are
\begin{equation*}
 \beta_{ab}(q)=(1-q)v_{ab}\quad\text{and}\quad 
 \beta_a(q)=\frac{-q\log_2Z_\kappa+\log_2 W(1+(\kappa-1)q)}2,
\end{equation*}
and hence
\begin{equation*}
 \beta_\kappa(q)=1-q+
 \frac{-q\log_2Z_\kappa+\log_2 W(1+(\kappa-1)q)}2.
\end{equation*}
For $\kappa>1$, its endpoint slopes are
\begin{equation}\label{work90:eq:akappa}
 \underline a_\kappa=1+\frac{\log_2Z_\kappa}{2}-(\kappa-1)\quad\text{and}\quad 
 \overline a_\kappa=1+\frac{\log_2Z_\kappa}{2}.
\end{equation}

Set $\delta=1/256$ and $h=\log2$. Define the vector functions $V_0,V_1,V_2:[0,1]\to\R^2$ by
\begin{equation*}
\begin{array}{c|cc}
 &0\le\theta\le1/2&1/2\le\theta\le1\\\\ \hline
 V_0(\theta)&(\delta,\delta-6\delta\theta)&(\delta,-2\delta)\\\\
 V_1(\theta)&(\delta,-2\delta+6\delta\theta)&
            (\delta-6\delta(\theta-1/2),\delta)\\\\
 V_2(\theta)&(-2\delta,\delta)&
            (-2\delta+6\delta(\theta-1/2),\delta).
\end{array}
\end{equation*}
Put $F(h(j+\theta))=V_j(\theta)$ for $j=0,1,2$ and extend $F=(F_0,F_1):\R\to\R^2$ with period $3h$. The identities $V_j(1)=V_{j+1}(0)$, with indices modulo $3$, make $F$ continuous. For every $u\in\R$,
\begin{equation}\label{work90:eq:Fproperties}
 F(u)+F(u-h)+F(u-2h)=0\quad\text{and}\quad 
 \max\{F_0(u),F_1(u)\}=\delta.
\end{equation}
Each component has absolute value at most $2\delta$ everywhere and derivative of absolute value at most $6\delta/h$ Lebesgue-almost everywhere on $\R$.

Define $A_\kappa=(A_{\kappa,0},A_{\kappa,1})$ by
\begin{equation*}
 A_\kappa(u)=\frac{(\kappa+1)F(u)+F(u-h)}{\kappa^2+\kappa+1}.
\end{equation*}
The first identity in \eqref{work90:eq:Fproperties} gives that 
\begin{equation*}
 \kappa A_\kappa(u)-A_\kappa(u-h)=F(u),
\end{equation*}
since the numerator on the left is $\kappa(\kappa+1)F(u)-F(u-h)-F(u-2h)=(\kappa^2+\kappa+1)F(u)$. Also $(\kappa+2)/(\kappa^2+\kappa+1)\le1$, so $|A_{\kappa,i}|\le2\delta$ everywhere and $|A_{\kappa,i}'|\le6\delta/h$ Lebesgue-almost everywhere on $\R$ for $i=0,1$. In particular, we have 
\begin{equation*}
 |A_{\kappa,i}(u)+A_{\kappa,i}'(u)|<14\delta
\end{equation*}
for Lebesgue-almost every $u\in\R$.

The four vectors $(v_{0b},v_{1b})$, in increasing order of $b$, are
\[
 (0,1),\quad(0,1/2),\quad(1/2,0),\quad(1,0).
\]
Their uniform mean is $z=(3/8,3/8)$. Set $w_1=z$ and, for $j\ge2$, put
\begin{equation*}
 w_j=z+\int_{j-1}^{j}\bigl(A_\kappa(\log t)+A_\kappa'(\log t)\bigr)\,dt.
\end{equation*}
Write $w_j=z+(d_{j,0},d_{j,1})$ and define
\begin{equation*}
 (\pi_{j,0},\pi_{j,1},\pi_{j,2},\pi_{j,3})
 =\left(\frac14+2d_{j,1},\frac14-2d_{j,1},
         \frac14-2d_{j,0},\frac14+2d_{j,0}\right).
\end{equation*}
These coordinates lie in $[9/64,23/64]$, sum to $1$, and satisfy $\sum_{b=0}^3\pi_{j,b}(v_{0b},v_{1b})=w_j$. For this fixed $\kappa$, let $\lambda_\kappa=\bigotimes_{j=1}^{\infty}(\pi_{j,b})_{b=0}^3$ on $\{0,1,2,3\}^{\N}$, and write $b_j(\omega)=\omega_j$.

For $i=0,1$, set $T_n^{(i)}=\sum_{j=1}^n(v_{ib_j}-w_{j,i})$. Independence gives $\Var_{\lambda_\kappa}(T_n^{(i)})\le n$. For every $\varepsilon>0$, Chebyshev's inequality yields
\[
 \lambda_\kappa\{|T_{m^2}^{(i)}|>\varepsilon m^2\}
       \le\frac1{\varepsilon^2m^2}\quad\text{and}\quad 
 \sum_{m=1}^{\infty}\frac1{\varepsilon^2m^2}<\infty.
\]
Borel--Cantelli, applied to rational $\varepsilon>0$ and both components, gives $T_{m^2}^{(i)}/m^2\to0$ on a common set of full $\lambda_\kappa$ measure. For $m^2\le n<(m+1)^2$, the bound $|T_n^{(i)}-T_{m^2}^{(i)}|\le2m+1$ then gives $T_n^{(i)}/n\to0$. The chain rule for the absolutely continuous function $tA_\kappa(\log t)$ gives that 
\[
 \sum_{j=1}^n w_j=nz+nA_\kappa(\log n)-A_\kappa(0).
\]
Thus, for $\lambda_\kappa$-almost every $\omega\in\{0,1,2,3\}^{\N}$,
\begin{equation}\label{work90:eq:empirical}
 \frac1n\sum_{j=1}^n(v_{0b_j},v_{1b_j})
       =z+A_\kappa(\log n)+e_n\quad\text{and}\quad 
 e_n=\frac{(T_n^{(0)},T_n^{(1)})-A_\kappa(0)}n,
\end{equation}
where $\lim_{n\to\infty}e_n=0$.

Let $L(k)$ be the length of the run of consecutive zeros or consecutive threes beginning at position $k+1$, with value $0$ if the next digit is neither endpoint digit. For every $\varepsilon>0$,
\[
 \lambda_\kappa\{L(k)\ge\lfloor\varepsilon k\rfloor\}
       \le2(23/64)^{\lfloor\varepsilon k\rfloor}.
\]
The right-hand side is summable in $k$. Borel--Cantelli and intersection over rational $\varepsilon>0$ imply $L(k)/k\to0$ for $\lambda_\kappa$-almost every $\omega\in\{0,1,2,3\}^{\N}$. Choose a sequence satisfying this limit and \eqref{work90:eq:empirical}. It is neither eventually all $0$ nor eventually all $3$.

The point
\begin{equation}\label{work90:eq:pointd3}
 x_\kappa=\left(\frac12,\sum_{j=1}^{\infty}b_j4^{-j},\frac1{15}\right)
\end{equation}
has the two codings $\omega_1^{(i)}=(1-i,b_1,1)$ and $\omega_j^{(i)}=(i,b_j,1)$ for $j\ge2$, where $i=0,1$. They are admissible because $1\in D_M$, and their first coordinates are the two binary expansions of $1/2$.

Each coordinate marginal of $\mu_\kappa$ has at least two digits with positive probability. Let $\rho_l<1$ be its largest digit probability in coordinate $l$. A real number has at most two expansions in that coordinate base, so, for every $N\ge1$ and $t\in\R$,
\[
 \mu_\kappa\{x:x_l=t\}\le2\rho_l^N.
\]
Letting $N\to\infty$ shows that coordinate hyperplanes are null. Consequently the masses of closed grid rectangles equal the masses of their coding constraints, without (II).

Put $r_n=2^{-n}$ and $Q_n^{(i)}=Q(\omega^{(i)},r_n)$. Write $k_2=\lfloor n/2\rfloor$ and $k_3=\lfloor n/4\rfloor$. For $a_j^{(i)}=\omega_{j,1}^{(i)}$, the coding constraints and \eqref{work90:eq:pkappa} give
\[
 \mu_\kappa(Q_n^{(i)})
 =2^{-n}Z_\kappa^{-k_2}
   \prod_{j=1}^{k_2}M_{a_j^{(i)}b_j}^{\kappa}
   \prod_{j=1}^{k_3}M_{a_j^{(i)}b_j}^{-2}.
\]
Since $a_1^{(i)}=1-i$ and $a_j^{(i)}=i$ for $j\ge2$, taking $-\log_2$ gives that
\begin{equation*}
 -\log_2\mu_\kappa(Q_n^{(i)})
 =n+k_2\log_2Z_\kappa-2\kappa\sum_{j=1}^{k_2}v_{ib_j}
                      +4\sum_{j=1}^{k_3}v_{ib_j}+E_{n,i}.
\end{equation*}
For $n\ge4$, the contribution from the first symbol is
\begin{equation*}
 E_{n,i}=(4-2\kappa)(v_{1-i,b_1}-v_{i,b_1})\quad\text{and}\quad 
 |E_{n,i}|\le|4-2\kappa|.
\end{equation*}
Let $C_\kappa=1+\tfrac12\log_2Z_\kappa+(1-\kappa)3/8$ and $u_n=\log(n/2)$. Substituting \eqref{work90:eq:empirical} at depths $k_2$ and $k_3$ gives
\begin{equation*}
 \frac{-\log_2\mu_\kappa(Q_n^{(i)})}{n}
 =C_\kappa-\kappa A_{\kappa,i}(u_n)+A_{\kappa,i}(u_n-h)
       +\varepsilon_{n,i}.
\end{equation*}
Indeed, $k_2=n/2+O(1)$ and $k_3=n/4+O(1)$, while $A_\kappa$ is bounded and Lipschitz. There is a constant $C'_\kappa$ such that, for all sufficiently large $n$,
\begin{equation*}
 |\varepsilon_{n,i}|\le\frac{C'_\kappa}{n}
       +\kappa|e_{k_2,i}|+|e_{k_3,i}|.
\end{equation*}
It follows that $\varepsilon_{n,i}\to0$, and the identity defining $A_\kappa$ gives
\begin{equation}\label{work90:eq:branchlimit}
 \frac{-\log_2\mu_\kappa(Q_n^{(i)})}{n}
  =C_\kappa-F_i(\log(n/2))+\varepsilon_{n,i}.
\end{equation}
For $u\in\R$, choose $n_m$ to be an integer nearest to $2\exp(u+3hm)$. Then $\log(n_m/2)-3hm\to u$. Each component $F_i$ takes both $\delta$ and $-2\delta$, so the two subsequential limits $C_\kappa-\delta$ and $C_\kappa+2\delta$ occur for each branch.

The two rectangles meet on the null hyperplane $x_1=1/2$. Set $S_n=\mu_\kappa(Q_n^{(0)})+\mu_\kappa(Q_n^{(1)})$. Since
\[
 \max_{i=0,1}\mu_\kappa(Q_n^{(i)})
 \le S_n\le2\max_{i=0,1}\mu_\kappa(Q_n^{(i)}),
\]
the second identity in \eqref{work90:eq:Fproperties} gives
\[
 \left|\frac{-\log_2 S_n}{n}-(C_\kappa-\delta)\right|
 \le\max_{i=0,1}|\varepsilon_{n,i}|+\frac1n.
\]
Thus
\begin{equation}\label{work90:eq:sumlimit}
 \lim_{n\to\infty}\frac{-\log_2 S_n}{n}
       =\alpha_\kappa:=C_\kappa-\delta.
\end{equation}

Fix $0<\eta<1$ and put $n_-=\lfloor(1-\eta)n\rfloor$ and $n_+=\lceil(1+\eta)n\rceil$. At second-coordinate depth $k$, the distance from $x_{\kappa,2}$ to either endpoint of its interval is at least $4^{-k-L(k)-1}$. For all large $k$, this is at least $4^{-k-(\eta/2)k-1}$. At depth $\lfloor n_-/2\rfloor$ the distance is therefore at least $\tfrac14 2^{-(1+\eta/2)n_-}$. In the third coordinate, the constant digit $1$ gives distance at least $16^{-\lfloor n_-/4\rfloor}/15\ge2^{-n_-}/15$. Both distances exceed $r_n$ for all sufficiently large $n$, because
\[
 \lim_{n\to\infty}\tfrac14 2^{n-(1+\eta/2)n_-}=\infty\quad\text{and}\quad 
 \lim_{n\to\infty}2^{n-n_-}/15=\infty.
\]
In the first coordinate, $x_{\kappa,1}=1/2$ is a grid boundary and $r_n<2^{-n_-}$ for all large $n$. The ball therefore meets only the two adjacent depth-$n_-$ intervals. Hence
\[
 B(x_\kappa,r_n)\cap K\subset Q_{n_-}^{(0)}\cup Q_{n_-}^{(1)}.
\]
On the other hand, $x_\kappa\in Q_{n_+}^{(i)}$ and
\[
 \diam Q_{n_+}^{(i)}\le\sqrt{276}\,2^{-n_+}<r_n
\]
for all large $n$. Thus $Q_{n_+}^{(0)}\cup Q_{n_+}^{(1)}\subset B(x_\kappa,r_n)$. The null intersection gives
\begin{equation*}
 S_{n_+}\le\mu_\kappa(B(x_\kappa,r_n))\le S_{n_-}.
\end{equation*}

Figure~\ref{fig:two-sided-sponge} shows the two scales in this comparison and the common lower envelope of the two phase functions.

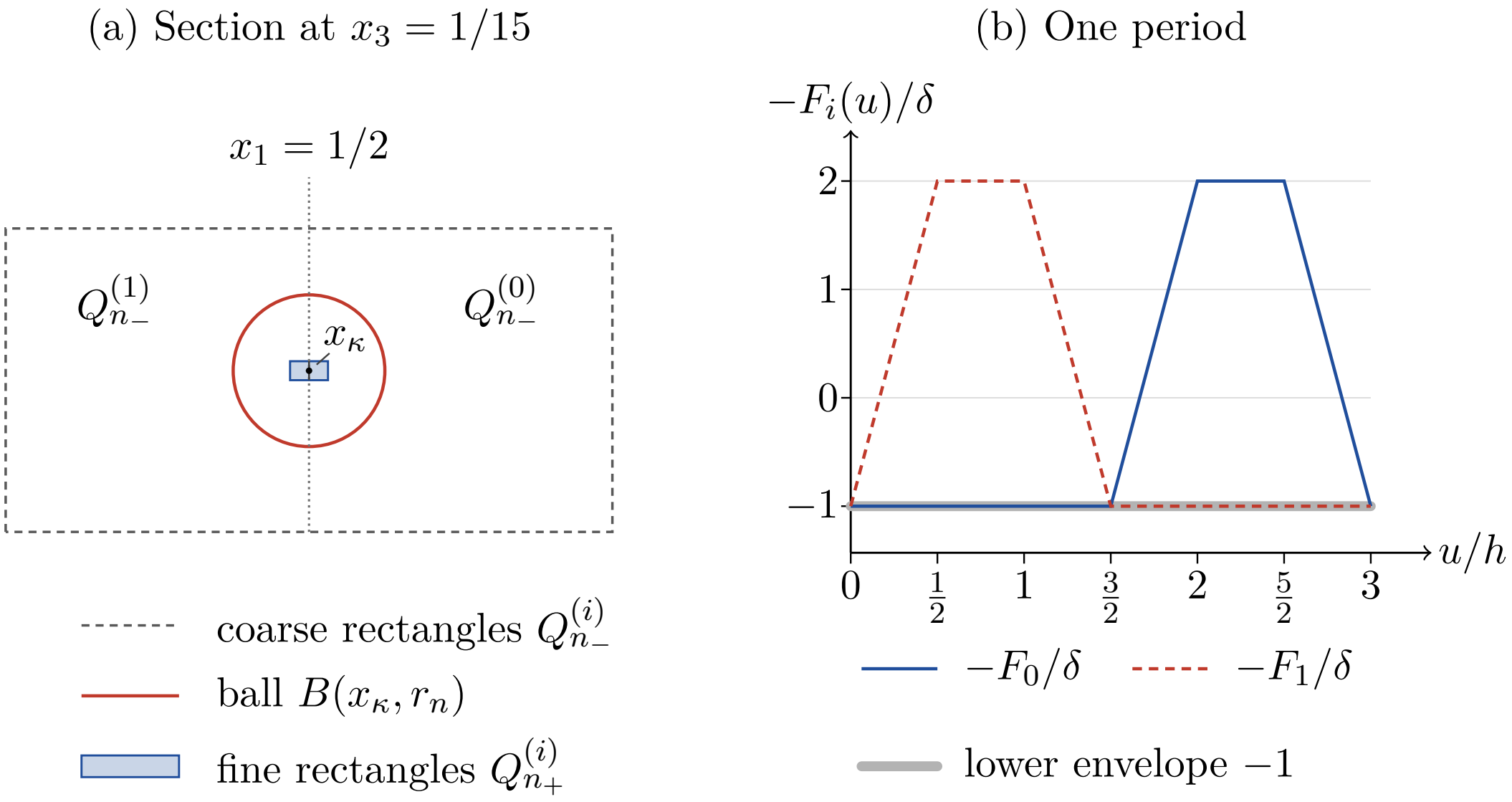
\begin{figure}[htbp]
\centering
\begin{tikzpicture}[
  x=1mm,y=1mm,font=\small,
  coarse/.style={black!65,dash pattern=on 2.1pt off 1.6pt,line width=.65pt},
  fine/.style={draw=FigureBlue,fill=FigureBlue!24,line width=.55pt},
  ball/.style={FigureRed,line width=.85pt},
  interface/.style={black!55,densely dotted,line width=.6pt},
  branch zero/.style={FigureBlue,line width=.85pt},
  branch one/.style={FigureRed,dash pattern=on 2.5pt off 1.8pt,line width=.85pt},
  envelope/.style={black!30,line width=2.6pt,line cap=round}
]
  \node at (30,34) {(a) Section at $x_3=1/15$};
  \begin{scope}[shift={(30,2.5)},x=7mm,y=7mm]
    \draw[coarse] (-4,-2.125) rectangle (4,1.875);
    \draw[ball] (0,0) circle[radius=7mm];
    \draw[fine] (-.25,-.125) rectangle (.25,.125);
    \draw[interface] (0,-2.125) -- (0,2.55);
    \node[above,inner sep=2pt] at (0,2.55) {$x_1=1/2$};
    \draw[black!75,line width=.5pt] (0,-.125) -- (0,.125);
    \fill (0,0) circle[radius=.85pt];
    \draw[black!75,line width=.45pt] (.10,.08) -- (.27,.23);
    \node[inner sep=0pt] at (.48,.42) {$x_\kappa$};
    \node at (-2.55,.9) {$Q_{n_-}^{(1)}$};
    \node at (2.55,.9) {$Q_{n_-}^{(0)}$};
  \end{scope}

  \draw[coarse] (9,-21) -- (18,-21);
  \node[right] at (20,-21) {coarse rectangles $Q_{n_-}^{(i)}$};
  \draw[ball] (9,-27.5) -- (18,-27.5);
  \node[right] at (20,-27.5) {ball $B(x_\kappa,r_n)$};
  \draw[fine] (9,-35) rectangle (18,-33);
  \node[right] at (20,-34) {fine rectangles $Q_{n_+}^{(i)}$};

  \node at (104,34) {(b) One period};
  \begin{scope}[shift={(80,0)},x=16mm,y=10mm]
    \foreach \v in {0,1,2}
      \draw[black!14,line width=.35pt] (0,\v) -- (3,\v);
    \draw[->,line width=.55pt] (0,-1.43) -- (3.35,-1.43)
      node[right,inner sep=1.5pt] {$u/h$};
    \draw[->,line width=.55pt] (0,-1.43) -- (0,2.47)
      node[above,inner sep=1.5pt] {$-F_i(u)/\delta$};
    \foreach \v in {-1,0,1,2}
      \draw[line width=.45pt] (-.055,\v) -- (0,\v)
        node[left=2pt,inner sep=1pt] {$\v$};
    \foreach \x/\lab in {0/0,.5/{\frac12},1/1,1.5/{\frac32},2/2,2.5/{\frac52},3/3}
      \draw[line width=.45pt] (\x,-1.43) -- (\x,-1.53)
        node[below,inner sep=2pt] {$\lab$};

    \draw[envelope] (0,-1) -- (3,-1);
    \draw[branch zero] (0,-1) -- (.5,-1) -- (1,-1) -- (1.5,-1)
      -- (2,2) -- (2.5,2) -- (3,-1);
    \draw[branch one] (0,-1) -- (.5,2) -- (1,2) -- (1.5,-1)
      -- (2,-1) -- (2.5,-1) -- (3,-1);
  \end{scope}

  \draw[branch zero] (81,-25) -- (88,-25);
  \node[right] at (89,-25) {$-F_0/\delta$};
  \draw[branch one] (106,-25) -- (113,-25);
  \node[right] at (114,-25) {$-F_1/\delta$};
  \draw[envelope] (81,-34) -- (88,-34);
  \node[right] at (89,-34) {lower envelope $-1$};
\end{tikzpicture}
\caption{(a) Schematic section of the ball and the two pairs of grid
rectangles in Theorem~\ref{work90:thm:noII}. The fine pair lies inside
the ball, and the coarse pair contains its section. Shading marks the
fine grid rectangles. (b) The normalized phase terms in
\eqref{work90:eq:branchlimit}, after subtracting $C_\kappa$, omitting
the vanishing errors and dividing by $\delta$. Their pointwise minimum
is $-1$, giving $C_\kappa-\delta$ in
\eqref{work90:eq:sumlimit}.}
\label{fig:two-sided-sponge}
\end{figure}

For $\kappa=1$ or $1+1/4096$, one has $Z_\kappa\ge8$ and $\alpha_\kappa>0$. By \eqref{work90:eq:sumlimit},
\[
 \begin{aligned}
 (1-\eta)\alpha_\kappa
 &\le\liminf_{n\to\infty}\frac{-\log_2\mu_\kappa(B(x_\kappa,r_n))}{n}\\
 &\le\limsup_{n\to\infty}\frac{-\log_2\mu_\kappa(B(x_\kappa,r_n))}{n}
 \le(1+\eta)\alpha_\kappa.
 \end{aligned}
\]
Let $\eta\downarrow0$. For $2^{-n-1}<r\le2^{-n}$, monotonicity gives that
\[
 \frac{-\log_2\mu_\kappa(B(x_\kappa,r_n))}{n+1}
 \le\frac{\log\mu_\kappa(B(x_\kappa,r))}{\log r}
 \le\frac{-\log_2\mu_\kappa(B(x_\kappa,r_{n+1}))}{n}.
\]
Consequently, we have 
\[
 \lim_{r\downarrow0}\frac{\log\mu_\kappa(B(x_\kappa,r))}{\log r}=\alpha_\kappa.
\]
At $\kappa=1$, one has 
$\alpha_1\ne s$, contrary to the Case $1'$ empty-level assertion. At $\kappa=1+1/4096$, formula \eqref{work90:eq:akappa} gives that
\[
 \alpha_\kappa-\underline a_\kappa
       =\frac58(\kappa-1)-\delta<0.
\]
Thus \eqref{work90:eq:pointd3} also contradicts the Case $2'$ empty-level assertion outside the closed slope interval.
\end{proof}

Theorem \ref{work90:thm:noII} refutes the empty-level conclusions of Conjecture 4.1.5 in both cases; it does not decide the interior Hausdorff formula in Case $2'$. The planar spectrum theorem of Jordan and Rams \cite[Theorem 1]{JordanRams2011} does not cover these three-dimensional examples. Here the two normalized logarithms in \eqref{work90:eq:branchlimit} oscillate, whereas the sum of the rectangle masses satisfies \eqref{work90:eq:sumlimit}. The ball inclusions in the proof transfer the latter limit to the exact local dimension.

\subsection{The fine packing conjecture}\label{work90:part:4}

\begin{example}\label{work90:ex:packing}
Let $d=2$, $(n_1,n_2)=(3,5)$, and
\[
 I=\{(0,0),(0,2),(2,0)\},\qquad
 (p_{00},p_{02},p_{20})=(1/4,1/4,1/2).
\]

Figure~\ref{fig:sponge-rectangle} shows one approximate rectangle for this digit set.

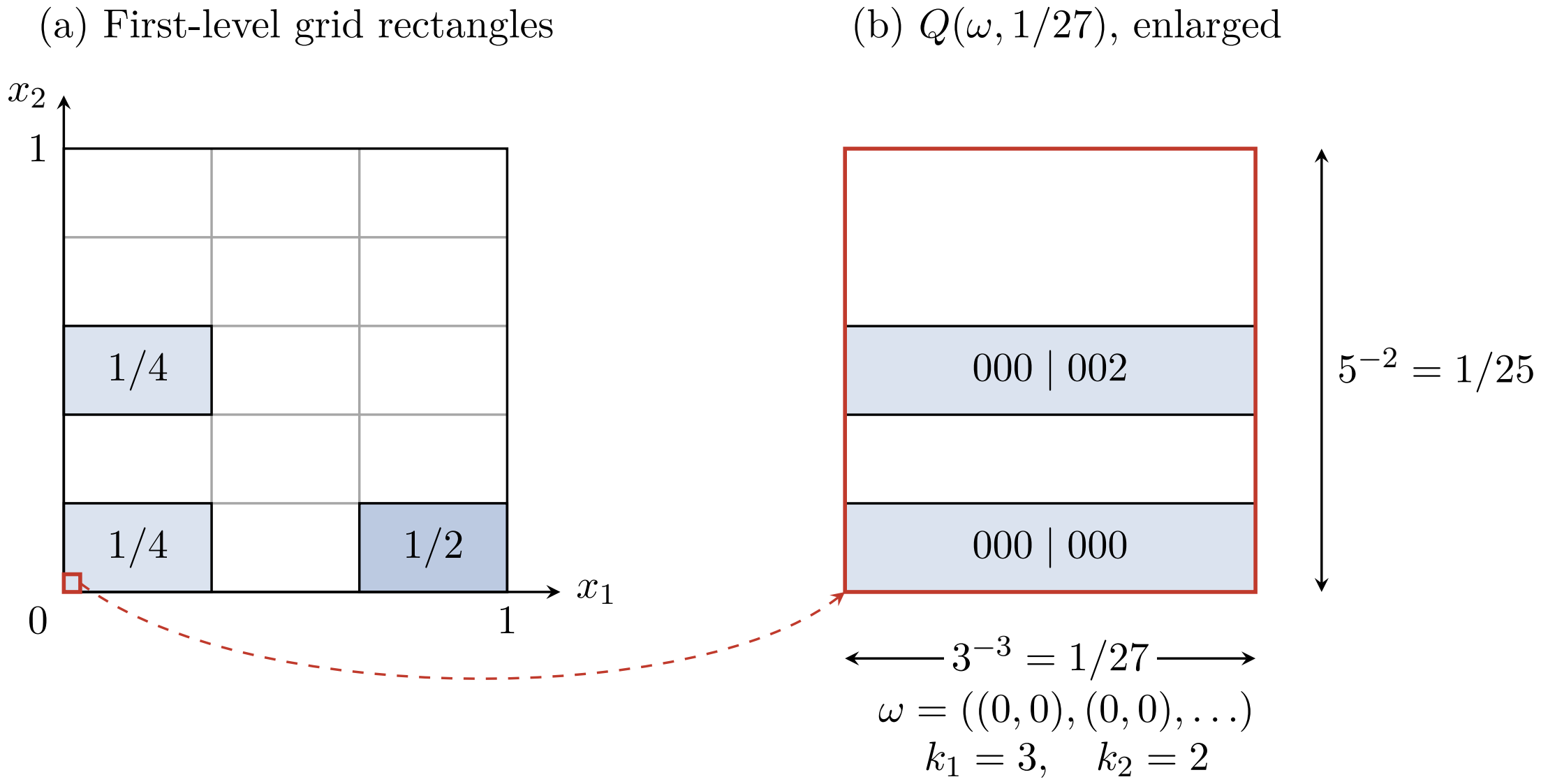
\begin{figure}[htbp]
\centering
\begin{tikzpicture}[line width=.65pt, >=stealth, font=\small]
  \node at (2.2,5.35) {(a) First-level grid rectangles};
  \begin{scope}[x=4.2cm,y=4.2cm]
    \foreach \t in {.2,.4,.6,.8} {\draw[black!35] (0,\t)--(1,\t);}
    \foreach \t in {.3333333333,.6666666667} {\draw[black!35] (\t,0)--(\t,1);}
    \filldraw[fill=FigureBlue!16] (0,0) rectangle ({1/3},{1/5});
    \filldraw[fill=FigureBlue!16] (0,{2/5}) rectangle ({1/3},{3/5});
    \filldraw[fill=FigureBlue!30] ({2/3},0) rectangle (1,{1/5});
    \draw (0,0) rectangle (1,1);
    \node at ({1/6},{1/10}) {$1/4$};
    \node at ({1/6},{1/2}) {$1/4$};
    \node at ({5/6},{1/10}) {$1/2$};
    \draw[->] (0,0)--(1.12,0) node[right] {$x_1$};
    \draw[->] (0,0)--(0,1.12) node[left] {$x_2$};
    \node[below left] at (0,0) {$0$};
    \node[below] at (1,0) {$1$};
    \node[left] at (0,1) {$1$};
    \draw[FigureRed,line width=1.05pt] (0,0) rectangle ({1/27},{1/25});
  \end{scope}
  \node at (9.5,5.35) {(b) $Q(\omega,1/27)$, enlarged};
  \begin{scope}[shift={(7.4,0)},x=105cm,y=105cm]
    \filldraw[fill=FigureBlue!16] (0,0) rectangle ({1/27},{1/125});
    \filldraw[fill=FigureBlue!16] (0,{2/125}) rectangle ({1/27},{3/125});
    \draw[FigureRed,line width=1.05pt] (0,0) rectangle ({1/27},{1/25});
    \node at ({1/54},{1/250}) {$000\mid000$};
    \node at ({1/54},{5/250}) {$000\mid002$};
    \draw[<->] (0,-.006)--node[fill=white,inner sep=2pt] {$3^{-3}=1/27$}({1/27},-.006);
    \draw[<->] (.043,0)--node[right] {$5^{-2}=1/25$}(.043,{1/25});
  \end{scope}
  \draw[FigureRed,->,dashed] ({4.2/27},{2.1/25})
    .. controls (1.7,-1.1) and (6,-1.1) .. (7.4,0);
  \node[align=center] at (9.5,-1.35) {$\omega=((0,0),(0,0),\ldots)$\\$k_1=3,\quad k_2=2$};
\end{tikzpicture}
\caption{The model in Example~\ref{work90:ex:packing}, with bases $(3,5)$, digit set $\{(0,0),(0,2),(2,0)\}$ and the indicated first-level probabilities. For the constant code $\omega_j=(0,0)$ and $r=1/27$, the approximate rectangle is $Q(\omega,r)=[0,1/27]\times[0,1/25]$. Its coding constraints fix three $x_1$-digits and two $x_2$-digits. In (b), $000\mid000$ and $000\mid002$ list the coordinate digits of the two compatible level-$3$ grid rectangles. Their shaded union covers $C_r(\omega)=K\cap Q(\omega,r)$; it is not the attractor portion itself. Formula~\eqref{work90:eq:cellmass} gives $\mu(C_r(\omega))=(1/4)^2(1/2)=1/32$.}
\label{fig:sponge-rectangle}
\end{figure}

Condition (II) holds. The two rows have different numbers of children, so this is Case $2''$. Put $u=\log2/\log3$, $a=\log2/\log5$ and $\sigma=\log3/\log5$. For $q\in\R$, the auxiliary functions $\beta$ and $\gamma$ are
\begin{equation}\label{work90:eq:packingcurves}
 \beta(q)=-qu+\frac{\log(1+3^{(1-q)a})}{\log3}\quad\text{and}\quad 
 \gamma(q)=(1-q)u+\frac{\log((1+2^{1-q})/2)}{\log5}.
\end{equation}
For $t\in[0,1]$, write $H_2(t)=-t\log t-(1-t)\log(1-t)$, with $0\log0=0$. The exact fine spectra are
\begin{equation}\label{work90:eq:packingexact}
 f_\mu(u+at)=F_\mu(u+at)
 =\frac{H_2(t)}{\log3}+t\frac{\log2}{\log5}.
\end{equation}
In particular, at $\alpha_0=u+(2/3)a\in(\underline a,\overline a)=(u,u+a)$,
\begin{equation}\label{work90:eq:packingfailure}
 F_\mu(\alpha_0)<\gamma^*(\alpha_0)=\gamma(0).
\end{equation}
\end{example}

To plot the coarse spectrum, substitute $s=(1-q)\log2$ in the Legendre transform of $\gamma$ in \eqref{work90:eq:packingcurves}. For $0\le t\le1$,
\[
 \gamma^*(u+at)=u+\frac{H_2(t)+(t-1)\log2}{\log5},
\]
since $\inf_{s\in\R}(\log(1+e^s)-ts)=H_2(t)$. Figure~\ref{fig:sponge-pressure-spectra} compares the fine and coarse spectra.

\input{figures/sponge-pressure-spectra.tex}

\begin{proof}
The row probabilities are $1/2,1/2$. Above row $0$, the two conditional probabilities are $1/2,1/2$; above row $2$, the only conditional probability is $1$. Thus
\[
 \beta_{(0)}(q)=(1-q)a,\qquad \beta_{(2)}(q)=0,
\]
and the root recursion is
\[
 2^{-q}3^{-\beta(q)}\bigl(3^{(1-q)a}+1\bigr)=1.
\]
Also $Z_1(q)=2^{1-q}$ and $Z_2(q)=2^{-q}(1+2^{1-q})$. Substitution in \eqref{work90:eq:gamma} gives \eqref{work90:eq:packingcurves}. In particular, the endpoint slopes of $\beta$ are $u$ and $u+a$.

For $n\ge1$, set $r_n=3^{-n}$ and $k=\lfloor\sigma n\rfloor$. For $\omega\in I^{\N}$, put $A_m(\omega)=\sum_{j=1}^m\mathbf1_{\{\omega_{j,1}=0\}}$. Formula \eqref{work90:eq:cellmass} gives
\[
 \mu(C_{r_n}(\omega))=2^{-n-A_k(\omega)}.
\]
Let $C_1$ be the constant in \eqref{work90:eq:ballcell} for $b=1$. For $x=\pi(\omega)$ and all sufficiently large $n$,
\[
 \left|\frac{\log\mu(B(x,3^{-n}))}{\log(3^{-n})}
       -u-a\frac{A_k(\omega)}k\right|
 \le\frac{\log C_1+\log2}{n\log3}.
\]
Here the second error comes from $|k-\sigma n|<1$. Since $\lfloor\sigma n\rfloor$ reaches every nonnegative integer, convergence of $A_k/k$ is equivalent to convergence of the full row frequency $A_m/m$. Moreover, if $3^{-n-1}<r\le3^{-n}$, monotonicity gives that 
\[
 \frac{-\log\mu(B(x,3^{-n}))}{(n+1)\log3}
 \le\frac{\log\mu(B(x,r))}{\log r}
 \le\frac{-\log\mu(B(x,3^{-n-1}))}{n\log3}.
\]
Consequently $x\in\Delta_\mu(u+at)$ if and only if $A_m(\omega)/m\to t$.

For $0<t<1$, let $\nu_t$ be the Bernoulli image measure with vector $(t/2,t/2,1-t)$. Its rectangle masses are
\[
 \nu_t(C_{r_n}(\omega))
   =t^{A_n(\omega)}(1-t)^{n-A_n(\omega)}2^{-A_k(\omega)}.
\]
For $\nu_t$-almost every $x\in K$, the strong law gives $A_m(\omega)/m\to t$ for its unique code $\omega$. Hence $\nu_t(\Delta_\mu(u+at))=1$. Applying \eqref{work90:eq:ballcell} to this positive Bernoulli vector gives, for $\nu_t$-almost every $x$,
\[
 \lim_{r\downarrow0}\frac{\log\nu_t(B(x,r))}{\log r}
   =d(t):=\frac{H_2(t)}{\log3}+t\frac{\log2}{\log5}.
\]
For $t=0$, $\nu_0$ is the point mass with constant symbol $(2,0)$, and $d(0)=0$. For $t=1$, $\nu_1$ is the equal-weight measure on the two symbols $(0,0),(0,2)$. The same comparison on this restricted alphabet gives local dimension $d(1)=\log2/\log5$. In both endpoint cases, every sequence in the restricted alphabet has row frequency $t$, so $\supp\nu_t\subset\Delta_\mu(u+at)$.

For $d(t)>0$ and $0<s<d(t)$, the local limit gives a Borel set $E\subset\Delta_\mu(u+at)$ of positive $\nu_t$ measure and $r_0>0$ such that $\nu_t(B(x,r))\le r^s$ for $x\in E$ and $0<r<r_0$. The mass distribution principle gives $\dimH\Delta_\mu(u+at)\ge s$. Letting $s\uparrow d(t)$ proves the Hausdorff lower bound, and hence the packing lower bound. When $d(t)=0$, the level is nonempty and the same lower bound is immediate.

For the upper bound, fix $\varepsilon>0$ and $N\ge1$, and define
\[
 E_{N,\varepsilon}=\pi\{\omega\in I^{\N}:
       |A_m(\omega)/m-t|\le\varepsilon\text{ for every }m\ge N\}.
\]
Take $n$ large enough that $k\ge N$. A level-$n$ approximate rectangle fixes all $n$ row digits and the first $k$ column digits. If $a'$ of the first $k$ rows and $b'$ of the remaining $n-k$ rows are $0$, the number of such rectangles is
\[
 \binom{k}{a'}2^{a'}\binom{n-k}{b'}.
\]
For a rectangle meeting $E_{N,\varepsilon}$, its counts satisfy
\[
 |a'-kt|\le k\varepsilon\quad\text{and}\quad 
 |a'+b'-nt|\le n\varepsilon.
\]
Set $C_\sigma=(1+\sigma)/(1-\sigma)$. Since $k\le\sigma n$, these inequalities imply
\[
 |a'/k-t|\le\varepsilon\quad\text{and}\quad 
 |b'/(n-k)-t|\le\frac{n+k}{n-k}\varepsilon\le C_\sigma\varepsilon.
\]
Define the entropy modulus by
\[
 \omega(\varepsilon)=
 \sup\{|H_2(v)-H_2(w)|:v,w\in[0,1],\ |v-w|\le C_\sigma\varepsilon\}.
\]
Uniform continuity gives $\omega(\varepsilon)\to0$ as $\varepsilon\downarrow0$. There are at most $(n+1)^2$ pairs $(a',b')$. Using $\binom{m}{j}\le\exp(mH_2(j/m))$, we obtain
\[
 \bigl|\{C\in\mathscr C_{r_n}:C\cap E_{N,\varepsilon}\ne\varnothing\}\bigr|
 \le(n+1)^2\exp\bigl(nH_2(t)+n\omega(\varepsilon)+k(t+\varepsilon)\log2\bigr).
\]
For each $C\in\mathscr C_{r_n}$ meeting $E_{N,\varepsilon}$, choose $x_C\in C\cap E_{N,\varepsilon}$. Since $\diam C\le D3^{-n}$,
\[
 E_{N,\varepsilon}\subset
 \bigcup_{\substack{C\in\mathscr C_{r_n}\\C\cap E_{N,\varepsilon}\ne\varnothing}}
 B(x_C,D3^{-n}).
\]
Consecutive radii $D3^{-n}$ have ratio $3$, so
\[
 \overline{\dim}_{\mathrm B}E_{N,\varepsilon}
 \le\frac{H_2(t)+\omega(\varepsilon)}{\log3}
       +\frac{(t+\varepsilon)\log2}{\log5}.
\]
Since $\Delta_\mu(u+at)\subset\bigcup_{N=1}^{\infty}E_{N,\varepsilon}$, countable stability of packing dimension gives that 
\[
 F_\mu(u+at)\le\sup_{N\ge1}\overline{\dim}_{\mathrm B}E_{N,\varepsilon}
 \le\frac{H_2(t)+\omega(\varepsilon)}{\log3}
       +\frac{(t+\varepsilon)\log2}{\log5}.
\]
Let $\varepsilon\downarrow0$. Hausdorff dimension is no larger than packing dimension, so this proves \eqref{work90:eq:packingexact}, including both endpoints.

Finally, $-\gamma'(0)=u+(2/3)a=\alpha_0$. Convexity gives $\gamma(q)+q\alpha_0\ge\gamma(0)$ for every $q\in\R$, with equality at $q=0$. Thus $\gamma^*(\alpha_0)=\gamma(0)$. The entropy identity
\[
 \max_{0\le t\le1}\bigl(H_2(t)+\sigma t\log2\bigr)
       =\log(1+2^\sigma)
\]
shows that the right-hand side of \eqref{work90:eq:packingexact} is at most $\beta(0)$. Since $0<\sigma<1$, strict concavity of $x^\sigma$ at $1$ and $2$ gives $1+2^\sigma<2(3/2)^\sigma$. Therefore
\[
 \beta(0)=\frac{\log(1+2^\sigma)}{\log3}
 <\frac{\log2+\sigma\log(3/2)}{\log3}=\gamma(0).
\]
Together with the exact spectrum at $t=2/3$, this proves \eqref{work90:eq:packingfailure}.
\end{proof}

\begin{proposition}\label{work90:prop:uniform}
In Case $1''$, without a separation assumption, every $x\in K$ has local dimension
\[
 s=\sum_{l=1}^d\frac{\log c_l'}{\log n_l},\qquad
 c_l'=\frac{|I_l|}{|I_{l-1}|},
\]
and $F_\mu(s)=\gamma^*(s)=s$.
\end{proposition}
\begin{proof}
For every $u\in I_{l-1}$, the conditional probabilities above $u$ sum to $1$. Thus \eqref{work90:eq:casedouble} forces exactly $c_l'$ children above each such prefix. Put $C_*=\prod_{l=1}^dc_l'$. For $0<r<1$, the distinct approximate rectangles form a family $\mathscr Q_r$ of size
\[
 N(r)=\prod_{l=1}^d|I_l|^{k_l(r)-k_{l+1}(r)}
     =\prod_{l=1}^d(c_l')^{k_l(r)}.
\]
Each symbolic rectangle has probability $\prod_{l=1}^d(c_l')^{-k_l(r)}$. If a coordinate has more than one projected digit, its Bernoulli projection gives mass $0$ to every base-adic boundary: each such expansion has an eventually constant endpoint tail, whose probability is $0$. If it has only one projected digit, there is only one coordinate sequence, so no ambiguity arises in that coordinate. The geometric rectangles therefore have these same masses, even when they touch. The integer-part bounds give
\[
 r^s\le\mu(Q)\le C_*r^s\quad\text{for }Q\in\mathscr Q_r\quad\text{and}\quad  C_*^{-1}r^{-s}\le N(r)\le r^{-s}.
\]
The rectangles lie in the product grid with coordinate spacings $n_l^{-k_l(r)}\ge r$. An interval of length $2r$ meets at most four grid intervals in each coordinate. Thus, for $x\in K$,
\[
 \bigl|\{Q\in\mathscr Q_r:Q\cap B(x,r)\ne\varnothing\}\bigr|\le4^d
\]
and 
\[
 B(x,r)\cap K\subset
 \bigcup_{\substack{Q\in\mathscr Q_r\\Q\cap B(x,r)\ne\varnothing}}Q.
\]
Also, for every $\omega\in I^{\N}$, one has 
\[
 Q(\omega,r/(2D))\subset B(\pi(\omega),r).
\]
For all $x\in K$ and sufficiently small $r>0$, these two facts give
\[
 (r/(2D))^s\le\mu(B(x,r))\le4^dC_*r^s.
\]
Consequently every point of $K$ has local dimension $s$, and the upper mass bound gives $\dimH K\ge s$. Choose $x_Q\in K\cap Q$ for each $Q\in\mathscr Q_r$. Since $\diam Q\le Dr$,
\[
 K\subset\bigcup_{Q\in\mathscr Q_r}B(x_Q,2Dr)\quad\text{and}\quad  |\mathscr Q_r|=N(r)\le r^{-s}.
\]
Thus the upper box dimension of $K$ is at most $s$, and $\dimH K=\dimP K=s$. Since $\Delta_\mu(s)=K$, it follows that $F_\mu(s)=s$. Finally, the constant child counts give
\[
 \beta(q)=\gamma(q)=s(1-q)
\]
by \eqref{work90:eq:beta} and \eqref{work90:eq:gamma}. Hence $\gamma^*(s)=s$. When $s=0$, all child counts are $1$, so $K$ is a singleton and the same conclusions hold.
\end{proof}

Reeve \cite[Section 7, Example 3]{Reeve2012} explicitly refutes Conjecture 4.1.7; Jordan and Rams \cite{JordanRams2015} subsequently study the packing spectra further. The sponge in Example \ref{work90:ex:packing} satisfies Olsen's original (II); its local dimensions are computed explicitly, and the exponent at which the conjecture fails lies in the open $\beta$-slope interval. Together with Proposition \ref{work90:prop:uniform}, this example answers both cases of Conjecture 4.1.7.

\subsection{Critical Hausdorff and packing measures}\label{work90:part:5}

\begin{example}\label{work90:ex:literal}
The printed condition $(O_q)$ cannot replace $(R_q)$ in Theorem \ref{work90:thm:critical}. For bases $(3,5,5)$ take
\[
 I=\{000,002,200\}\quad\text{and}\quad p=(1/4,1/4,1/2).
\]
At $q=0$, $(O_q)$ holds because both first-coordinate prefixes have only the second digit $0$, and the transition between coordinates two and three is inactive. But
\[
 \beta_0(0)=\frac{\log2}{\log5}\quad\text{and}\quad  \beta_2(0)=0,
\]
so $(R_q)$ fails. Put $a=\log3/\log5$. Strict concavity gives
\[
 \frac{1+2^a}{2}<\left(\frac32\right)^a.
\]
Consequently
\[
 \beta(0)=\frac{\log(1+2^a)}{\log3}
 <\frac{\log2}{\log3}+\frac{\log(3/2)}{\log5}=\gamma(0).
\]
This refutes the printed implication from condition (i) to condition (ii) in Conjecture 4.1.10.

For the reverse direction, take the same bases and
\[
 I=\{000,020,200,202\},\qquad p_i=1/4.
\]
At $q=0$, the second-coordinate child counts are $2$ and $1$, so $(O_q)$ fails. Each first-coordinate prefix has two complete continuations in the equal-base block. Thus
\[
 \beta_0(0)=\beta_2(0)=\frac{\log2}{\log5}\quad\text{and}\quad 
 \beta(0)=\gamma(0)=\frac{\log2}{\log3}+\frac{\log2}{\log5}.
\]
Hence $(R_q)$ holds, and both critical measures are positive and finite by Theorem \ref{work90:thm:critical}. This refutes the reverse implication printed in Conjecture 4.1.10 and both assertions of infinite measure in Conjecture 4.1.11 under $(O_q)$. Both examples satisfy the exact digit-gap condition (II).

With strictly increasing bases, $(O_q)$ and $(R_q)$ coincide, so Theorem \ref{work90:thm:critical} proves all five equivalences and both infinite conclusions. With repeated bases, it proves these statements for the recursive condition $(R_q)$.
\end{example}

\begin{theorem}\label{work90:thm:critical}
Assume (II) and fix $q\in\R$. If $(R_q)$ holds, then $\beta(q)=\gamma(q)$ and
\begin{equation*}
 0<\HH_\mu^{q,\beta(q)}(K)<\infty,
 \qquad 0<\PP_\mu^{q,\gamma(q)}(K)<\infty.
\end{equation*}
If $(R_q)$ fails, then
\begin{equation}\label{work90:eq:infinite}
 \HH_\mu^{q,\beta(q)}(K)=\PP_\mu^{q,\gamma(q)}(K)=\infty.
\end{equation}
Thus $(R_q)$, $b_\mu(q)=B_\mu(q)$, finiteness and positivity of both critical measures, and finiteness and positivity of either one separately, are equivalent.
\end{theorem}

\begin{proof}
For simplicity, we omit $q$ from the notations for  $\beta(q)$, $\gamma(q)$ and $\beta_u(q)$. For $t>0$, write $r=e^{-t}$, $k_l(t)=\lfloor a_lt\rfloor$, $k_{d+1}(t)=0$, and $D_t(\omega)=C_{e^{-t}}(\omega)$. For $x\in K$, let $C_r(x)$ be its unique radius-$r$ partition cell and put $D_t(x)=C_{e^{-t}}(x)$. For $i\in I$, define
\begin{equation}\label{work90:eq:tilt}
 \begin{gathered}
 v_l(i_l\mid i|(l-1))=p_l(i_l\mid i|(l-1))^q
                     n_l^{\beta_{i|l}-\beta_{i|(l-1)}},\\
 v(i)=\prod_{l=1}^d v_l(i_l\mid i|(l-1)).
 \end{gathered}
\end{equation}
The recursion \eqref{work90:eq:beta} makes every conditional vector positive with sum $1$, so $v$ is a positive probability vector on $I$. Put
\[
 h_l(i)=\log n_l(\beta_{i|l}-\beta_{i|(l-1)}).
\]
For every $i\in I$, telescoping gives
\begin{equation}\label{work90:eq:htelescope}
 \sum_{l=1}^d a_lh_l(i)=-\beta.
\end{equation}
Group equal bases as $N_1<\cdots<N_m$. Set $e_0=0$ and, for $1\le s\le m$, put
\[
 e_s=\max\{1\le l\le d:n_l=N_s\}\quad\text{and}\quad 
 g_s(i)=\sum_{l=e_{s-1}+1}^{e_s}h_l(i)
       =\log N_s(\beta_{i|e_s}-\beta_{i|e_{s-1}}).
\]

Suppose first that $(R_q)$ fails. There is $\theta\in(0,1/2)$ such that
\begin{equation*}
 X(i)=\sum_{l=1}^d a_l^{1-\theta}h_l(i)\quad\text{and}\quad 
 \Var_v(X)=\sigma^2>0.
\end{equation*}
Indeed, if all $g_s$ were constant, induction from the empty prefix would make $\beta_u$ constant on $I_{e_s}$ for every $1\le s<m$, giving $(R_q)$. If $X$ were constant for every $\theta\in(0,1/2)$, then every pair $i,i'\in I$ would satisfy
\[
 \sum_{s=1}^m(\log N_s)^{\theta-1}(g_s(i)-g_s(i'))=0
\]
throughout that interval. Differentiating $0,\ldots,m-1$ times at any point of the interval gives a Vandermonde system with distinct $\log\log N_s$. Thus every $g_s(i)-g_s(i')$ would vanish, a contradiction.

For a probability vector $z$ on $I$ and $u\in I_l$, write $z^{(l)}(u)=\sum_{i\in I:i|l=u}z(i)$, with $z^{(0)}(\varnothing)=1$. Fix $\varepsilon>0$. For each integer $j\ge1$, define
\begin{equation}\label{work90:eq:nonstationary}
 v_j(i)=\frac{v(i)e^{-\varepsilon j^{-\theta}X(i)}}
                   {\sum_{i'\in I}v(i')e^{-\varepsilon j^{-\theta}X(i')}}.
\end{equation}
Every coordinate is at least $(\min_{i\in I}v(i))e^{-2\varepsilon\|X\|_\infty}>0$. Let $\widetilde\nu=\bigotimes_{j=1}^{\infty}v_j$ and $\nu=\pi_*\widetilde\nu$. For $u\in I_l$, put $v_{j,l}(u_l\mid u^-)=v_j^{(l)}(u)/v_j^{(l-1)}(u^-)$. For $\omega\in I^{\N}$, the cell mass formula gives
\begin{equation}\label{work90:eq:L}
 \begin{aligned}
 L_t(\omega)=\log\frac{\nu(D_t(\omega))}{\mu(D_t(\omega))^qe^{-\beta t}}=\beta t+\sum_{l=1}^d\sum_{j=1}^{k_l(t)}
         \log\frac{v_{j,l}(\omega_{j,l}\mid\omega_j|(l-1))}
                       {p_l(\omega_{j,l}\mid\omega_j|(l-1))^q}.
 \end{aligned}
\end{equation}
Put $\zeta_j=-\varepsilon j^{-\theta}$. Taylor's formula for the finite vector in \eqref{work90:eq:nonstationary} gives, uniformly in $j$ and $l$,
\[
 \left|\E_{v_j}h_l-\E_vh_l-\zeta_j\Cov_v(h_l,X)\right|\le C\zeta_j^2.
\]
For probability vectors on a finite alphabet $A$, with $y_i>0$, write $D(x\Vert y)=\sum_{i\in A}x_i\log(x_i/y_i)$. Subtracting the two prefix sums gives
\[
 \E_{v_j}\log\frac{v_{j,l}}{v_l}
 =D(v_j^{(l)}\Vert v^{(l)})-D(v_j^{(l-1)}\Vert v^{(l-1)}).
\]
For $u\in I_{l-1}$, let $v_{j,l}(\cdot\mid u)$ and $v_l(\cdot\mid u)$ denote the conditional vectors on $\{a:(u,a)\in I_l\}$. The same expectation equals
\[
 \sum_{u\in I_{l-1}}v_j^{(l-1)}(u)
       D\bigl(v_{j,l}(\cdot\mid u)\Vert v_l(\cdot\mid u)\bigr)\ge0.
\]
The prefix relative entropies and their first derivatives vanish at $\zeta_j=0$, and their second derivatives are bounded for $-\varepsilon\le\zeta_j\le0$. Consequently
\[
 0\le\E_{v_j}\log\frac{v_{j,l}}{v_l}\le C\zeta_j^2.
\]
Taking expectations in \eqref{work90:eq:L} therefore yields, for $t\ge1$,
\[
 \begin{aligned}
 \E_{\widetilde\nu}L_t
 &=\beta t+\sum_{l=1}^d k_l(t)\E_vh_l
   -\varepsilon\sum_{l=1}^d\Cov_v(h_l,X)
                    \sum_{j=1}^{k_l(t)}j^{-\theta}+R_t,\\
 |R_t|&\le C\sum_{l=1}^d\sum_{j=1}^{k_l(t)}j^{-2\theta}
       \le C(1+t^{1-2\theta}).
 \end{aligned}
\]
By \eqref{work90:eq:htelescope}, the sum of the first two terms is bounded. For each fixed $a>0$, integral comparison gives
\[
 \left|\sum_{j=1}^{\lfloor at\rfloor}j^{-\theta}
       -\frac{a^{1-\theta}}{1-\theta}t^{1-\theta}\right|\le C_a.
\]
Since $\sum_{l=1}^d a_l^{1-\theta}\Cov_v(h_l,X)=\Var_v(X)=\sigma^2$, we obtain
\begin{equation}\label{work90:eq:drift}
 \left|\E_{\widetilde\nu}L_t+
        \frac{\varepsilon\sigma^2}{1-\theta}t^{1-\theta}\right|
       \le C(1+t^{1-2\theta}).
\end{equation}

For integer $n\ge1$ and $1\le j\le k_1(n)$, define
\[
 Y_{j,n}(i)=
 \sum_{\substack{1\le l\le d\\j\le k_l(n)}}
 \log\frac{v_{j,l}(i_l\mid i|(l-1))}
               {p_l(i_l\mid i|(l-1))^q}.
\]
Then $L_n=\beta n+\sum_{j=1}^{k_1(n)}Y_{j,n}(\omega_j)$, a sum of $O(n)$ independent uniformly bounded terms. The bounded-variable exponential estimate gives a constant $c>0$ such that
\[
 \widetilde\nu\left\{L_n-\E_{\widetilde\nu}L_n>
       \frac{\varepsilon\sigma^2}{2(1-\theta)}n^{1-\theta}\right\}
       \le2e^{-c n^{1-2\theta}}.
\]
The right-hand side is summable in $n$. Borel--Cantelli and \eqref{work90:eq:drift} imply $L_n(\omega)\to-\infty$ for $\widetilde\nu$-almost every $\omega$. If $n\le t<n+1$, each depth changes by at most $\lceil a_l\rceil+1$. The logarithms in \eqref{work90:eq:L} are uniformly bounded, so $|L_t-L_n|\le C$. Thus, for $\widetilde\nu$-almost every $\omega\in I^{\N}$,
\begin{equation}\label{work90:eq:zerodensity}
 \lim_{t\to\infty}\frac{\nu(D_t(\omega))}
                         {\mu(D_t(\omega))^qe^{-\beta t}}=0.
\end{equation}

Fix $M>0$. Choose $C_0=C_{1/(2n_1)}^{|q|}n_1^{|\beta|}$ using \eqref{work90:eq:ballcell}, and for each integer $N\ge1$ set
\[
 E_N=\left\{x\in K:
 \sup_{t\ge N}\frac{\nu(D_t(x))}{\mu(D_t(x))^qe^{-\beta t}}
                    \le(C_0M)^{-1}\right\}.
\]
The cell functions are Borel in $x$ and right-continuous in $t$. Hence the supremum can be taken over rational $t\ge N$, so $E_N$ is Borel. These sets increase with $N$, and \eqref{work90:eq:zerodensity} gives $\nu(E_N)\to1$. For $x\in E_N$, take $r>0$ small enough that $\rho=2n_1r$ satisfies $-\log\rho\ge N$ and the fixed-scale comparisons apply. The inclusion $B(x,r)\cap K\subset C_\rho(x)$ and \eqref{work90:eq:ballcell} give
\[
 \begin{aligned}
 \nu(B(x,r))
 \le\nu(C_\rho(x))
 \le(C_0M)^{-1}\mu(C_\rho(x))^q\rho^\beta\le M^{-1}\mu(B(x,r))^q(2r)^\beta.
 \end{aligned}
\]
The last comparison uses $r=\rho/(2n_1)$ and is valid for every sign of $q$ and $\beta$. Choose $N$ with $\nu(E_N)>1/2$. Every sufficiently fine centered cover $(B(x_j,r_j))_{j\in J}$ of $E_N$ then satisfies
\[
 \sum_{j\in J}\mu(B(x_j,r_j))^q(2r_j)^\beta
 \ge M\sum_{j\in J}\nu(B(x_j,r_j))
 \ge M\nu(E_N)>M/2.
\]
It follows from \eqref{work90:eq:H} that  $\HH_\mu^{q,\beta}(K)\ge\overline{\HH}_\mu^{q,\beta}(E_N)>M/2$. Since $M$ was arbitrary, we obtain  $\HH_\mu^{q,\beta}(K)=\infty$.

We next prove $\PP_\mu^{q,\gamma}(K)=\infty$. For $1\le l\le d$ and $u\in I_l$, put $z_l(u)=m_l(u)^q/Z_l(q)$. Put $w=z_d$, write $w_l$ for its prefix marginal, and let $\lambda$ be the Bernoulli image with full-symbol vector $w$. The partition sum is
\[
 S_t=\sum_{C\in\mathscr C_{e^{-t}}}\mu(C)^q
     =\prod_{l=1}^d Z_l(q)^{k_l(t)-k_{l+1}(t)}.
\]
Set $T_t=e^{-\gamma t}S_t$. The integer-part errors give $|\log T_t|\le2\sum_{l=1}^d|\log Z_l(q)|$, so in particular $\inf_{t>0}T_t>0$. For $C\in\mathscr C_{e^{-t}}$, define $\rho_t(C)=\mu(C)^q/S_t$ and extend $\rho_t$ to unions of cells by addition. Under $\rho_t$, the prefixes in the different time blocks are independent and have probability vectors $z_l$; under $\lambda$, the corresponding vectors are $w_l$. Hence
\begin{equation}\label{work90:eq:packingKL}
 \begin{aligned}
 \E_{\rho_t}\log\frac{\rho_t(C)}{\lambda(C)}
 &=\sum_{l=1}^d(k_l(t)-k_{l+1}(t))D(z_l\Vert w_l)
   =ct+E_t,\\
 c&=\sum_{l=1}^d(a_l-a_{l+1})D(z_l\Vert w_l)>0,
 \qquad |E_t|\le C.
 \end{aligned}
\end{equation}
To check strict positivity, suppose $w_{e_s}=z_{e_s}$ for every $1\le s<m$. This identity also holds at $e_m=d$. Taking marginals between successive endpoints gives, for $1\le s<m$ and $u\in I_{e_s}$,
\[
 \sum_{\substack{v\in I_{e_{s+1}}\\v|e_s=u}}
 \left(\frac{m_{e_{s+1}}(v)}{m_{e_s}(u)}\right)^q
 =\frac{Z_{e_{s+1}}(q)}{Z_{e_s}(q)}.
\]
Within an equal-base group, iterating \eqref{work90:eq:beta} gives
\[
 1=\sum_{\substack{v\in I_{e_{s+1}}\\v|e_s=u}}
 \left(\frac{m_{e_{s+1}}(v)}{m_{e_s}(u)}\right)^q
 N_{s+1}^{\beta_v-\beta_u}.
\]
If $\beta_v=b_{s+1}$ on $I_{e_{s+1}}$, these two formulas give, for $u\in I_{e_s}$,
\[
 \beta_u=b_{s+1}
       +\frac{\log Z_{e_{s+1}}(q)-\log Z_{e_s}(q)}{\log N_{s+1}}.
\]
Starting with $b_m=0$, this proves constancy of $\beta_u$ on $I_{e_s}$ for every $1\le s<m$. This is $(R_q)$, contrary to assumption. Thus at least one term with $a_l>a_{l+1}$ has positive relative entropy, proving $c>0$.

Conversely, assume $(R_q)$. For $1\le s<m$, let $b_s$ be the common value of $\beta_u$ for $u\in I_{e_s}$, and put $b_0=\beta$ and $b_m=0$. For $1\le s\le m$ and $u\in I_{e_s}$, multiplying \eqref{work90:eq:tilt} through the first $s$ equal-base groups gives that
\[
 v^{(e_s)}(u)=m_{e_s}(u)^q
          \prod_{h=1}^sN_h^{b_h-b_{h-1}}
       =\frac{m_{e_s}(u)^q}{Z_{e_s}(q)}.
\]
The last equality follows by summing over $u\in I_{e_s}$. At $s=m$, it gives $v=w$; for every $1\le s<m$, it gives $w_{e_s}=z_{e_s}$.

We now return to the case where $(R_q)$ fails. The function $C\mapsto\log(\rho_t(C)/\lambda(C))$ in \eqref{work90:eq:packingKL} is a sum of $O(t)$ independent uniformly bounded terms with respect to $\rho_t$. Put $c_1=c/2$ and define
\[
 A_t=\bigcup\{C\in\mathscr C_{e^{-t}}:
                    \rho_t(C)/\lambda(C)\ge e^{c_1t}\}.
\]
The exponential estimate gives $c_2>0$ and $t_0>0$ such that, for every $t\ge t_0$ and every cell $C\subset A_t$,
\begin{equation}\label{work90:eq:rare}
 \rho_t(C)/\lambda(C)\ge e^{c_1t},\qquad
 \rho_t(A_t)\ge1-e^{-c_2t}\quad\text{and}\quad 
 \lambda(A_t)\le e^{-c_1t}.
\end{equation}
The last bound follows by summing $\lambda(C)\le e^{-c_1t}\rho_t(C)$ over the selected cells. If $U\subset K$ is determined by the first $M$ complete digit vectors, then, whenever $k_d(t)\ge M$,
\begin{equation}\label{work90:eq:oldsets}
 \rho_t(U)=\lambda(U).
\end{equation}
Indeed, every prescribed digit then lies in the full-symbol block, whose vector is $z_d=w$. A fixed union of cells from an earlier partition has this form.

Take a full-symbol cylinder $V=K_u$, with $u\in I^N$, and put $b=\lambda(V)>0$. Enlarge $t_0$ so that the ball comparisons at scale factor $1/4$ apply for $t\ge t_0$. Fix an integer $n\ge1$ and $\delta>0$. Choose $t_1<\cdots<t_n$, all at least $t_0$, so that $e^{-t_j}/4<\delta$ and $k_d(t_j)\ge N$ for every $1\le j\le n$. Require also
\[
 e^{-c_2t_j}<b/4\quad\text{and}\quad  e^{-c_1t_j}<b2^{-j-3},
\]
and, for $2\le j\le n$, $k_d(t_j)\ge k_1(t_{j-1})$. These choices are possible successively as $t_j\to\infty$.

Set $U_0=\varnothing$. For $1\le j\le n$, put $W_j=(V\cap A_{t_j})\setminus U_{j-1}$ and $U_j=U_{j-1}\cup W_j$. Formula \eqref{work90:eq:oldsets} applies to both $V$ and $U_{j-1}$, since the latter is determined by digit times at most $k_1(t_{j-1})$. Together with \eqref{work90:eq:rare}, it implies that
\[
 \lambda(U_{j-1})\le\sum_{l=1}^{j-1}e^{-c_1t_l}<b/8\quad\text{and}\quad 
 \rho_{t_j}(W_j)\ge b-e^{-c_2t_j}-\lambda(U_{j-1})>b/2.
\]
The partitions are nested, so $W_j$ is a union of cells in $\mathscr C_{e^{-t_j}}$. Let $\mathscr S_j$ be the family of these cells. For every $C\in\mathscr S_j$, choose $x_{j,C}\in C$ and put $B_{j,C}=B(x_{j,C},e^{-t_j}/4)$. Distinct cells in $\mathscr S_j$ have distance at least $e^{-t_j}$, larger than the sum of these radii. If $j'<j$, $C'\in\mathscr S_{j'}$ and $C\in\mathscr S_j$, the later cell lies outside the earlier selected cell and inside a different cell of the earlier partition. Therefore
\[
 |x_{j',C'}-x_{j,C}|\ge e^{-t_{j'}}
       >\frac{e^{-t_{j'}}+e^{-t_j}}4.
\]
All the closed balls are consequently pairwise disjoint. By \eqref{work90:eq:ballcell}, their total cost satisfies
\[
 \begin{aligned}
 \sum_{j=1}^n\sum_{C\in\mathscr S_j}
       \mu(B_{j,C})^q(e^{-t_j}/2)^\gamma
 \ge C^{-1}\sum_{j=1}^n T_{t_j}\rho_{t_j}(W_j)\ge \frac{C^{-1}nb}{2}\inf_{t>0}T_t.
 \end{aligned}
\]
Letting $n\to\infty$ proves $\overline{\PP}_{\mu,\delta}^{q,\gamma}(V)=\infty$. Since $\delta>0$ was arbitrary, every nonempty cylinder has $\overline{\PP}_\mu^{q,\gamma}(V)=\infty$.

It remains to take the countable-cover infimum in \eqref{work90:eq:P}. For $E\subset K$, its Euclidean closure equals its relative closure in the closed set $K$. Lemma~\ref{work89:lem:packingclosure} and the radius limit therefore give
\begin{equation}\label{work90:eq:closure}
 \overline{\PP}_\mu^{q,\gamma}(\overline E^{\,K})
               =\overline{\PP}_\mu^{q,\gamma}(E).
\end{equation}

Suppose $K\subset\bigcup_{j=1}^{\infty}E_j$, with $E_j\subset K$ and $\sum_{j=1}^{\infty}\overline{\PP}_\mu^{q,\gamma}(E_j)<\infty$. By \eqref{work90:eq:closure}, each $\overline E_j^{\,K}$ has finite premeasure. By the Baire category theorem, one of these closed sets contains a nonempty relatively open subset of $K$. Such a set contains a full-symbol cylinder, since cylinder diameters tend to $0$. This contradicts its finite premeasure. Thus every countable cover has infinite total premeasure, and $\PP_\mu^{q,\gamma}(K)=\infty$.

Finally suppose $(R_q)$ holds. Every grouped function $g_s$ is constant. The normalized positive vector in \eqref{work90:eq:tilt} defines a probability measure
\[
 \tau=\pi_*\left(\bigotimes_{j=1}^{\infty}v\right)
\]
with support $K$. It follows from \eqref{work90:eq:htelescope} that 
\[
 \begin{aligned}
 \log\frac{\tau(D_t(\omega))}{\mu(D_t(\omega))^qe^{-\beta t}}
 =\beta t+\sum_{s=1}^m k_{e_s}(t)g_s=\sum_{s=1}^m(k_{e_s}(t)-a_{e_s}t)g_s.
 \end{aligned}
\]
Its absolute value is at most $\sum_{s=1}^m|g_s|$. Applying the ball comparisons to both positive vectors gives a constant $C\ge1$ such that, for every $x\in K$ and sufficiently small $r>0$,
\begin{equation}\label{work90:eq:boundedcost}
 C^{-1}\tau(B(x,r))\le\mu(B(x,r))^q(2r)^\beta
                    \le C\tau(B(x,r)).
\end{equation}
The same comparisons for $\tau$ at scale factors $1$ and $2$ give constants $A_1,A_2\ge1$ with
\[
 \tau(B(x,2r))\le A_2\tau(C_r(x))
                  \le A_2A_1\tau(B(x,r)).
\]
These bounds are uniform in $x$ and hold for all sufficiently small $r>0$.

The cutoff comparison \eqref{work89:eq:cutoff} identifies the regularizations used here with those in Lemma \ref{work84:lem:regularization}. Since $(R_q)$ holds, \eqref{work90:eq:known} gives $\beta=\gamma$. By \eqref{work90:eq:boundedcost} and the doubling bound, that lemma applies to the probability measures $\mu,\tau$ and the parameters $q,\beta$. Hence both critical measures on $K$ are positive and finite. Together with \eqref{work90:eq:infinite}, this proves the stated equivalences.
\end{proof}

\begin{proposition}\label{work90:prop:equalbasecondition}
Fix $q\in\R$. Suppose that, for every $1\le l<d$ with $n_l=n_{l+1}$, there is a constant $C_{l+1}>0$ such that every $u\in I_l$ satisfies
\begin{equation}\label{work90:eq:equalbasemoments}
 \sum_{v\in I_{l+1}:v^-=u}p_{l+1}(v_{l+1}\mid u)^q=C_{l+1}.
\end{equation}
Then $(O_q)$ and $(R_q)$ are equivalent. If (II) also holds, the five equivalences of Conjecture 4.1.10 and the two infinite-value conclusions of Conjecture 4.1.11 hold with the printed one-step condition $(O_q)$, including repeated bases.
\end{proposition}
\begin{proof}
Assume $(O_q)$. Together with \eqref{work90:eq:equalbasemoments}, it makes the conditional $q$-power sum independent of its prefix at every coordinate after the first. At the first coordinate there is only the empty prefix. Starting with $\beta_i(q)=0$ on $I_d$, the recursion \eqref{work90:eq:beta} therefore makes $\beta_u(q)$ constant on each $I_l$. In particular, $(R_q)$ holds.

Conversely, assume $(R_q)$ and argue backwards from $I_d$. Suppose that $\beta_v(q)=b_{l+1}$ for every $v\in I_{l+1}$. If $n_l=n_{l+1}$, then \eqref{work90:eq:beta} and \eqref{work90:eq:equalbasemoments} give, for every $u\in I_l$,
\[
 \beta_u(q)=b_{l+1}+\frac{\log C_{l+1}}{\log n_{l+1}}.
\]
At a strict transition, $(R_q)$ already gives constancy on $I_l$. Thus, for each $l$, the values $\beta_u(q)$ with $u\in I_l$ have a common value $b_l$. For each $1\le l<d$ with $n_l<n_{l+1}$, every $u\in I_l$ now satisfies
\[
 \sum_{v\in I_{l+1}:v^-=u}p_{l+1}(v_{l+1}\mid u)^q
 =n_{l+1}^{b_l-b_{l+1}}
\]
by \eqref{work90:eq:beta}. This is $(O_q)$. The critical-measure assertions follow from Theorem \ref{work90:thm:critical}.
\end{proof}

\begin{example}\label{work90:ex:equalbasecondition}
For bases $(3,5,5)$ take
\[
 I=\{000,002,200,202\}\quad\text{and}\quad 
 (p_{000},p_{002},p_{200},p_{202})=(1/12,1/4,1/6,1/2).
\]
The first-coordinate vector is $(1/3,2/3)$, the second digit is $0$,
and the third-coordinate conditional vector is $(1/4,3/4)$ at either
prefix. Hence \eqref{work90:eq:equalbasemoments} holds for every real
$q$, with common sum $C_3=(1/4)^q+(3/4)^q$. At the only strict
transition, from the first coordinate to the second, each conditional
sum is $1$, so $(O_q)$ holds as well. Condition (II) holds. By
Proposition~\ref{work90:prop:equalbasecondition}, both critical
measures are positive and finite for every real $q$.

For the same bases, take $I=\{000,020,200\}$ with $p_i=1/3$.
The third digit is always $0$, so the common sum in
\eqref{work90:eq:equalbasemoments} is $1$ for every $q$. At $q=0$,
the second-coordinate child counts are $2$ and $1$, so $(O_0)$ fails.
Condition (II) still holds, and both critical measures are infinite by
Proposition~\ref{work90:prop:equalbasecondition}. 
\end{example}

\subsection{Restricted measures and comparison constants}\label{work90:part:6}

Section 4 of \cite{Olsen1998} has no standing assumption (II). Its Remark (4) asks about proportionality assuming only $b_\mu(q)=B_\mu(q)$, and Question 4.1.12 continues that paragraph. The following example gives negative answers to both questions under those assumptions.

\begin{theorem}\label{work90:thm:dyadic}
Let $K=[0,1]$, $S_0(x)=x/2$, $S_1(x)=(x+1)/2$, and let $\mu$ have probabilities $p_0=4/5$, $p_1=1/5$. At $q=2$, put $Z=17/25$ and $t=\log_2Z<0$. Then
\begin{equation}\label{work90:eq:dyadicanswer}
 b_\mu(2)=B_\mu(2)=t,\qquad
 \HH_\mu^{2,t}(K)=0\quad\text{and}\quad \PP_\mu^{2,t}(K)>0.
\end{equation}
Consequently neither Olsen's equation (4.10) nor the finite upper comparison in Question 4.1.12 holds under the stated assumptions without (II).
\end{theorem}
\begin{proof}
Let $\widetilde\nu$ be the Bernoulli measure on $\{0,1\}^{\N}$ with probabilities $v_0=16/17$, $v_1=1/17$, and let $\nu$ be its dyadic coding image on $K$. For $u\in\{0,1\}^N$, define $p_u=\prod_{j=1}^Np_{u_j}$, $z_u=\sum_{j=1}^Nu_j2^{-j}$ and $J_u=[z_u,z_u+2^{-N}]$. This interval has length $L=2^{-N}$,
\begin{equation}\label{work90:eq:dyadiccell}
 \mu(J_u)=p_u\quad\text{and}\quad  \nu(J_u)=p_u^2Z^{-N}=p_u^2L^t.
\end{equation}
Both measures are nonatomic and have full support. The countable dyadic boundary set has measure $0$ for both.

We first obtain the two exponents directly. For $\widetilde\nu$-almost every code, digit frequencies tend to $v_i$. Let $R_N$ be the maximum constant run length in its first $N+3$ digits. For each $\varepsilon>0$,
\[
 \widetilde\nu\{R_N\ge\varepsilon N\}
       \le2(N+3)(16/17)^{\lfloor\varepsilon N\rfloor}\quad\text{and}\quad 
 \sum_{N=1}^{\infty}2(N+3)(16/17)^{\lfloor\varepsilon N\rfloor}<\infty.
\]
Borel--Cantelli and intersection over rational $\varepsilon>0$ give $\lim_{N\to\infty}R_N/N=0$ on a common set of $\widetilde\nu$ measure $1$. Fix a nondyadic point $x$ whose code satisfies these frequency and run-length limits, and let $u$ be its length-$N$ prefix. If $2^{-N-1}<r\le2^{-N}$, the ball contains the level-$(N+2)$ interval through $x$ and, apart from null endpoints, meets only $J_u$ and its two neighbors. A carry to either neighbor changes at most $R_N+2$ digits. Writing $J_{u^+}$ for the level-$(N+2)$ interval through $x$ and $\mathscr J_N(x,r)$ for the level-$N$ intervals meeting the ball, we have
\[
 J_{u^+}\subset B(x,r)\cap K\subset\bigcup_{J_v\in\mathscr J_N(x,r)}J_v\quad\text{and}\quad  |\mathscr J_N(x,r)|\le4.
\]
For $\eta=\mu$ or $\nu$, let $w_i$ be its digit probabilities and put $w_{\min}=\min\{w_0,w_1\}$. The carry estimate gives $C_\eta>0$ such that
\[
 w_{\min}^2\eta(J_u)\le\eta(B(x,r))
 \le4\exp\bigl(C_\eta(R_N+2)\bigr)\eta(J_u).
\]
Thus, uniformly over $2^{-N-1}<r\le2^{-N}$, we have 
\[
 \begin{gathered}
 \frac{|\log\eta(B(x,r))-\log\eta(J_u)|}{N}
 \le\frac{2|\log w_{\min}|+\log4+C_\eta(R_N+2)}{N},\\
 \lim_{N\to\infty}\frac{2|\log w_{\min}|+\log4+C_\eta(R_N+2)}{N}=0.
 \end{gathered}
\]
The frequency limits therefore imply
\begin{gather*}
 \lim_{r\downarrow0}\frac{\log\mu(B(x,r))}{\log r}
  =a=-\sum_{i=0}^1 v_i\log_2p_i,\\
 \lim_{r\downarrow0}\frac{\log\nu(B(x,r))}{\log r}
  =D=-\sum_{i=0}^1 v_i\log_2v_i=2a+t.
\end{gather*}
For every $\varepsilon>0$, at $\nu$-almost every $x$ these limits give
\[
 \lim_{r\downarrow0}
 \frac{\log\bigl(\mu(B(x,r))^2(2r)^{t-\varepsilon}/\nu(B(x,r))\bigr)}
      {\log r}
 =2a+t-\varepsilon-D=-\varepsilon.
\]
Since $\log r\to-\infty$, it follows that
\[
 \lim_{r\downarrow0}\frac{\mu(B(x,r))^2(2r)^{t-\varepsilon}}
                           {\nu(B(x,r))}=\infty.
\]
For $M\ge1$, define
\[
 E_M=\{x\in K:\mu(B(x,r))^2(2r)^{t-\varepsilon}
                \ge\nu(B(x,r))\text{ for every }0<r<1/M\}.
\]
One has $E_M\subset E_{M+1}$ and $\lim_{M\to\infty}\nu(E_M)=1$. Choose $M$ with $\nu(E_M)>0$. Every centered cover $(B(x_j,r_j))_{j\in J}$ of $E_M$ with $r_j<1/M$ satisfies
\[
 \sum_{j\in J}\mu(B(x_j,r_j))^2(2r_j)^{t-\varepsilon}
       \ge\sum_{j\in J}\nu(B(x_j,r_j))\ge\nu(E_M)>0.
\]
Thus $\HH_\mu^{2,t-\varepsilon}(K)\ge\nu(E_M)>0$, giving $b_\mu(2)\ge t-\varepsilon$. Letting $\varepsilon\downarrow0$ proves $b_\mu(2)\ge t$.

For a disjoint packing $\{B_i\}_{i\in\mathscr I_N}$ with $2^{-N-1}<r_i\le2^{-N}$, let $\mathscr J_i=\{J_u:|u|=N,\ J_u\cap B_i\ne\varnothing\}$. Ignoring null endpoints, $|\mathscr J_i|\le4$. For each $J_u$, the centers of balls meeting it lie in an interval of length $3L$ and have pairwise distances greater than $L$. Thus $|\{i\in\mathscr I_N:J_u\in\mathscr J_i\}|\le5$. The inequality $(\sum_{j=1}^4a_j)^2\le4\sum_{j=1}^4a_j^2$ gives
\[
 \sum_{i\in\mathscr I_N}\mu(B_i)^2(2r_i)^{t+\varepsilon}
 \le C_\varepsilon 2^{-N(t+\varepsilon)}\sum_{u\in\{0,1\}^N}p_u^2
 =C_\varepsilon2^{-N\varepsilon}.
\]
Summing over $N\ge M$ gives that 
\[
 \overline{\PP}_{\mu,2^{-M}}^{2,t+\varepsilon}(K)
       \le C_\varepsilon\sum_{N=M}^{\infty}2^{-N\varepsilon}
       =\frac{C_\varepsilon2^{-M\varepsilon}}{1-2^{-\varepsilon}}.
\]
Let $M\to\infty$. Then $\overline{\PP}_\mu^{2,t+\varepsilon}(K)=0$, so $B_\mu(2)\le t$.

For $F\subset K$, let $\mathscr J_N(F)=\{J_u:|u|=N,\ J_u\cap F\ne\varnothing\}$ and choose $x_u\in J_u\cap F$. For every $J_u\in\mathscr J_N(F)$, the interval lengths give
\[
 \#\{v\in\{0,1\}^N:J_v\cap B(x_u,L)\ne\varnothing\}\le4,
\]
while every $v\in\{0,1\}^N$ satisfies
\[
 \#\{J_u\in\mathscr J_N(F):J_v\cap B(x_u,L)\ne\varnothing\}\le6.
\]
The balls $B(x_u,L)$ cover $F$, and these bounds give
\[
\begin{aligned}
 \sum_{J_u\in\mathscr J_N(F)}\mu(B(x_u,L))^2(2L)^{t+\varepsilon}
 \le24\,2^{|t+\varepsilon|}L^{t+\varepsilon}\sum_{v\in\{0,1\}^N}p_v^2=24\,2^{|t+\varepsilon|}2^{-N\varepsilon}.
\end{aligned}
\]
This uniform bound in $F$ proves $b_\mu(2)\le t$. At $\varepsilon=0$ it also proves
\begin{equation}\label{work90:eq:Hfinite}
 \HH_\mu^{2,t}(K)<\infty
\end{equation}
after taking the supremum over all $F\subset K$. Packing positivity at $t$, proved below, will supply $B_\mu(2)\ge t$.

For every fixed dyadic endpoint $z$, one has $\HH_\mu^{2,t}(\{z\})=\PP_\mu^{2,t}(\{z\})=0$. For $N$ beyond its fixed dyadic prefix, let $J_N^-(z)$ and $J_N^+(z)$ be the two adjacent level-$N$ intervals, omitting an interval outside $K$. Their masses satisfy $\mu(J_N^\pm(z))\le C_zp_0^N$, since their remaining digits are endpoint tails. If $2^{-N-1}<r\le2^{-N}$, then
\[
 B(z,r)\cap K\subset J_N^-(z)\cup J_N^+(z)\quad\text{and}\quad 
 \mu(B(z,r))\le2C_zp_0^N.
\]
The singleton ball cost is at most $C_z'(p_0^2/Z)^N=C_z'(16/17)^N$, and this bound tends to $0$ as $N\to\infty$. A singleton packing contains at most one ball, so the same bound proves both assertions. By countable additivity, the entire dyadic boundary set is null for both multifractal measures.

Write $\lambda=\HH_\mu^{2,t}|_K$, finite by \eqref{work90:eq:Hfinite}. Fix $u,v\in\{0,1\}^N$. For $m\ge3$ put
\[
 J_u^{(m)}=\{x\in J_u:\dist(x,\partial J_u)\ge L/m\}\quad\text{and}\quad T_{uv}(x)=x+z_v-z_u.
\]
These interior sets increase to $\operatorname{int}J_u$, and $T_{uv}(J_u^{(m)})=J_v^{(m)}$. For $x\in J_u^{(m)}$ and $0<r<L/(2m)$, both balls stay in their respective intervals. Their inverse images under $S_u$ and $S_v$ coincide, so the Bernoulli identities give
\[
 \mu(B(T_{uv}x,r))=(p_v/p_u)\mu(B(x,r)).
\]
For every Borel $E\subset J_u^{(m)}$, translation preserves radii and gives a bijection between sufficiently fine centered covers of every $F\subset E$ and of its image. The covering infima, radius limits and subset suprema therefore give
\[
 \lambda(T_{uv}E)=(p_v/p_u)^2\lambda(E).
\]
For Borel $E\subset J_u$, apply this identity to $E\cap J_u^{(m)}$, use continuity from below, and remove the null boundaries. Finite additivity over all level-$N$ intervals now gives
\[
 \lambda(J_u)=\lambda(K)\frac{p_u^2}{\sum_{|v|=N}p_v^2}
             =\lambda(K)p_u^2Z^{-N}.
\]
Uniqueness on dyadic intervals implies $\lambda=\lambda(K)\nu$, also when $\lambda(K)=0$. In particular, every subset of a $\nu$-null Borel set is $\HH_\mu^{2,t}$-null.

We next construct, for $\nu$-almost every $x\in K$, balls centered at $x$ whose radii and ratios of cost to $\nu$-mass tend to $0$. Let $a'$ be a finite binary word, take $k\ge2$, and put $u=a'01^k$, $v=a'10^k$. Their adjacent intervals are $J_u=[b-L,b]$, $J_v=[b,b+L]$, where $L=2^{-N}$ and $N=|u|=|v|$. Set $U=p_u$, $V=p_v$, $R=V/U=4^{k-1}$ and
\[
 m=\left\lceil\frac{\log R}{-\log p_0}\right\rceil.
\]
Then $p_0\le Rp_0^m\le1$ and $\lim_{k\to\infty}m=\infty$. For $x=b-L(1-y)$ with $5/8\le y<3/4$, put $\zeta=L2^{-m}$ and $r=b-x+\zeta$. For large $k$, $\zeta<L/8$, the left endpoint of $B(x,r)$ lies inside $J_u$, and its right endpoint is $b+\zeta$. Hence
\[
 \mu(B(x,r))\le U+Vp_0^m\le2U
\]
and 
\[
 \nu(B(x,r))\ge\nu(J_{v0^m})
       =(Rp_0^m)^2Z^{-m}\nu(J_u)
       \ge p_0^2Z^{-m}\nu(J_u).
\]
Since $r\ge L/4$ and $t<0$, \eqref{work90:eq:dyadiccell} gives that 
\begin{equation}\label{work90:eq:cheap}
 \frac{\mu(B(x,r))^2(2r)^t}{\nu(B(x,r))}
       \le\frac{4\,2^{-t}}{p_0^2}Z^m.
\end{equation}
The right side tends to $0$ as $k\to\infty$ because $0<Z<1$.

Let $\mathcal D$ be the countable dyadic boundary set. For $x\in K\setminus\mathcal D$, denote its unique binary digits by $d_j(x)$ and put
\[
 E=\bigcap_{k=1}^{\infty}\bigcap_{M=1}^{\infty}
       \bigcup_{j\ge M}\{x\in K\setminus\mathcal D:
                   d_{j+1}(x)\cdots d_{j+k+4}(x)=01^k101\}.
\]
For each $k$, independent disjoint blocks give infinitely many occurrences of this fixed positive-probability pattern for $\widetilde\nu$-almost every code. Thus $E$ is Borel and $\nu(E)=1$. The tail $101$ places the center at $y\in[5/8,3/4)$. For every $x\in E$ and every $\eta,\delta'>0$, first choose $k$ large enough in \eqref{work90:eq:cheap} and then an occurrence at sufficiently large depth. This gives a ball $B=B(x,r)\subset(0,1)$ with $r<\delta'$ and cost at most $\eta\nu(B)$.

To cover arbitrary subsets, use the cumulative function $G(x)=\nu([0,x])$. Full support and nonatomicity make $G$ an increasing homeomorphism of $[0,1]$, and $G_*\nu$ is Lebesgue measure on $[0,1]$. Thus $\nu^*(A)=|G(A)|^*$ for every $A\subset K$. Moreover, $G$ sends each closed interval to an interval of length equal to its $\nu$ mass. Fix $F\subset E$ and $\eta,\delta'>0$. The family
\[
 \mathscr B=\{B(x,r)\subset(0,1):x\in F,\ 0<r<\delta',
                   \mu(B(x,r))^2(2r)^t\le\eta\nu(B(x,r))\}
\]
is fine at every point of $F$. By continuity of $G$, its image is a fine interval cover of $G(F)$. The interval Vitali theorem for Lebesgue outer measure and pullback by $G$ give a finite or countable family $(B_i)_{i\in J}\subset\mathscr B$ with pairwise disjoint interiors and
\[
 R_F=F\setminus\bigcup_{i\in J}B_i,\qquad \nu^*(R_F)=0\quad\text{and}\quad 
 \sum_{i\in J}\mu(B_i)^2(2r_i)^t\le\eta\sum_{i\in J}\nu(B_i)\le\eta.
\]
Since $\nu^*(R_F)=0$, choose a Borel set $N_F\subset K$ with $R_F\subset N_F$ and $\nu(N_F)=0$. The identity $\lambda=\lambda(K)\nu$ gives
\[
 \HH_\mu^{2,t}(R_F)\le\lambda(N_F)=0.
\]
For every $\zeta'>0$, choose a centered cover $(B(y_j,s_j))_{j\in J'}$ of $R_F$, with centers in $R_F$ and $0<s_j<\delta'$, such that
\[
 \sum_{j\in J'}\mu(B(y_j,s_j))^2(2s_j)^t<\zeta'.
\]
Together these two families cover $F$, so $\overline{\HH}_{\mu,\delta'}^{2,t}(F)\le\eta+\zeta'$. Let $\zeta'\to0$ and then $\eta\to0$. Since this holds for every $\delta'>0$ and every $F\subset E$,
\[
 \HH_\mu^{2,t}(E)=
 \sup_{F\subset E}\lim_{\delta'\downarrow0}
       \overline{\HH}_{\mu,\delta'}^{2,t}(F)=0.
\]
The same finite measure identity gives $\HH_\mu^{2,t}(K\setminus E)=0$, so $\HH_\mu^{2,t}(K)=0$.

Finally put
\[
 E^+=\bigcap_{M=1}^{\infty}\bigcup_{N\ge M}
       \{x\in K\setminus\mathcal D:1/4\le2^Nx-\lfloor2^Nx\rfloor\le3/4\}.
\]
It is Borel and $\nu(E^+)=1$ by recurrence of the finite binary pattern $01$. For $x\in E^+$ and each such depth $N$, put $u=d_1(x)\cdots d_N(x)$, $u^+=d_1(x)\cdots d_{N+3}(x)$, $L=2^{-N}$ and $r=L/8$. Then $J_{u^+}\subset B(x,r)\subset J_u$. Consequently, with $p_{\min}=1/5$,
\[
 \mu(B(x,r))\ge p_up_{\min}^3\quad\text{and}\quad  \nu(B(x,r))\le\nu(J_u).
\]
Thus, with $c=p_{\min}^6\,4^{-t}>0$, one has 
\[
 \mu(B(x,r))^2(2r)^t\ge c\nu(B(x,r)).
\]
For $F\subset E^+$ and $\delta'>0$, these balls of radius below $\delta'$ form a fine interval family. Applying the same Vitali argument through $G$, and then truncating the selected family, gives $B_1,\ldots,B_m$ with pairwise disjoint interiors and
\[
 \sum_{i=1}^m\nu(B_i)\ge\nu^*(F)-\eta
\]
for every $\eta>0$. If closed intervals touch at endpoints, their contractions $B(x_i,\rho r_i)$ are disjoint for $0<\rho<1$. Nonatomicity of $\mu$ makes each cost continuous as $\rho\uparrow1$. Choose $\rho$ sufficiently close to $1$ that
\[
 \sum_{i=1}^m\mu(B(x_i,\rho r_i))^2(2\rho r_i)^t
       \ge\frac12\sum_{i=1}^m\mu(B_i)^2(2r_i)^t
       \ge\frac c2(\nu^*(F)-\eta).
\]
Let $\eta\downarrow0$ and then $\delta'\downarrow0$. This proves
\[
 \overline{\PP}_\mu^{2,t}(F)\ge(c/2)\nu^*(F).
\]
For arbitrary $E'\subset K$, $\nu^*(E'\cap E^+)=\nu^*(E')$. Monotonicity gives the same premeasure lower bound for $E'$. Every countable cover $K\subset\bigcup_{j=1}^{\infty}E_j$ consequently satisfies
\[
 \sum_{j=1}^{\infty}\overline{\PP}_\mu^{2,t}(E_j)
       \ge\frac c2\sum_{j=1}^{\infty}\nu^*(E_j)\ge c/2.
\]
Taking the infimum proves $\PP_\mu^{2,t}(K)\ge c/2>0$, and also $B_\mu(2)\ge t$. Together with the previously proved exponent bounds this completes \eqref{work90:eq:dyadicanswer}.
\end{proof}

Theorem \ref{work90:thm:dyadic} gives negative answers to both unrestricted questions already on the Borel set $K$: equality of the two exponents does not imply positivity of the critical Hausdorff measure. Under (II), Theorem \ref{work90:thm:proportional} gives exact proportionality and finite comparison on every Borel subset, with the coefficient $1$ required on the lower side.

\begin{theorem}\label{work90:thm:proportional}
Fix $q\in\R$. Assume (II) and $b_\mu(q)=B_\mu(q)$. There is $1\le c_q<\infty$ such that, for every Borel set $E\subset K$,
\begin{equation}\label{work90:eq:proportional}
\begin{gathered}
 \PP_\mu^{q,B_\mu(q)}(E)=c_q\HH_\mu^{q,b_\mu(q)}(E),\quad\text{where }
 c_q=\frac{\PP_\mu^{q,B_\mu(q)}(K)}{\HH_\mu^{q,b_\mu(q)}(K)}.
\end{gathered}
\end{equation}
In particular $\HH_\mu^{q,b_\mu(q)}(E)\le\PP_\mu^{q,B_\mu(q)}(E)$ with the coefficient $1$ required in the original question.
\end{theorem}
\begin{proof}
Put $t=b_\mu(q)=B_\mu(q)$. By \eqref{work90:eq:known}, $(R_q)$ holds. By Theorem~\ref{work90:thm:critical}, both critical measures are positive and finite on $K$.

Fix $N\ge1$. For $u,v\in I^N$, put $p_u=\prod_{j=1}^Np_{u_j}$ and $p_v=\prod_{j=1}^Np_{v_j}$. Since all maps have the same linear part, $T_{uv}=S_vS_u^{-1}$ is a translation. When $|I|>1$, let $\delta_N>0$ be the minimum distance between distinct compact length-$N$ cylinders, which is positive under (II); when $|I|=1$, choose any $\delta_N>0$. For $x\in K_u$ and $0<r<\delta_N/2$,
\begin{equation}\label{work90:eq:translationmass}
 \mu(B(T_{uv}x,r))=(p_v/p_u)\mu(B(x,r)).
\end{equation}
Each ball meets only its own cylinder, and its inverse images under $S_u$ and $S_v$ coincide. Thus the identity compares actual balls without treating a diagonal contraction as a similarity.

Translation gives a bijection of sufficiently fine centered covers of every $F\subset E\subset K_u$. Applying \eqref{work90:eq:translationmass}, taking the covering infimum and radius limit, and then the subset supremum gives
\[
 \HH_\mu^{q,t}(T_{uv}E)=(p_v/p_u)^q\HH_\mu^{q,t}(E).
\]
The packing premeasure identity follows from the same bijection for packings. For an arbitrary countable cover $E\subset\bigcup_{j=1}^{\infty}E_j$, put $F_j=E_j\cap E$. Then
\[
 E=\bigcup_{j=1}^{\infty}F_j\quad\text{and}\quad 
 \sum_{j=1}^{\infty}\overline{\PP}_\mu^{q,t}(F_j)
 \le\sum_{j=1}^{\infty}\overline{\PP}_\mu^{q,t}(E_j).
\]
Thus the packing-measure infimum may be restricted to covers by subsets of $E$. The translated sets satisfy
\[
 T_{uv}E=\bigcup_{j=1}^{\infty}T_{uv}F_j\quad\text{and}\quad 
 \sum_{j=1}^{\infty}\overline{\PP}_\mu^{q,t}(T_{uv}F_j)
 =(p_v/p_u)^q\sum_{j=1}^{\infty}\overline{\PP}_\mu^{q,t}(F_j).
\]
Taking the cover infimum and applying the inverse translation gives
\[
 \PP_\mu^{q,t}(T_{uv}E)=(p_v/p_u)^q\PP_\mu^{q,t}(E).
\]

Let $\lambda$ be either critical Borel measure restricted to $K$. The translation identity and finite additivity on the disjoint length-$N$ cylinders give
\begin{equation*}
 \frac{\lambda(K_u)}{\lambda(K)}=
 \frac{p_u^q}{(\sum_{i\in I}p_i^q)^N}.
\end{equation*}
The cylinders have diameters tending to zero and generate the Borel sets of $K$. Hence $\lambda/\lambda(K)$ is the Bernoulli image with probabilities $p_i^q/\sum_{j\in I}p_j^q$. The two normalized measures therefore coincide, proving \eqref{work90:eq:proportional}. Finally, \eqref{work90:eq:ballcell} makes $\mu$ doubling. It follows from \cite[Proposition 2.1.2]{Olsen1998} that  $\HH_\mu^{q,t}\le\PP_\mu^{q,t}$ on $K$, so $c_q\ge1$.
\end{proof}

\subsection{Answers to the original assertions}\label{work90:part:7}

Table~\ref{tab:olsen-answers} summarizes the answers.

\begin{table}[!htbp]
\centering
\caption{Answers to the questions and conjectures in \cite[Section~4]{Olsen1998}.}
\label{tab:olsen-answers}
\small
\setlength{\tabcolsep}{5pt}
\renewcommand{\arraystretch}{1.12}
\begin{tabular}{@{}>{\raggedright\arraybackslash}p{.19\linewidth}
                  >{\raggedright\arraybackslash}p{.55\linewidth}
                  >{\raggedright\arraybackslash}p{.20\linewidth}@{}}
\toprule
\textbf{Original assertion} & \textbf{Answer and hypotheses} & \textbf{Result in this paper}\\
\midrule
Conjecture~4.1.5 &
Without (II), the empty-level assertions fail in both Cases $1'$ and $2'$. &
Theorem~\ref{work90:thm:noII}\\
\addlinespace
Question~4.1.6 &
Under (II), $B_\mu^*$ is the coarse ball-counting spectrum on
$(\underline A,\underline a)\cup(\overline a,\overline A)$, where the exact
level sets are empty. &
Theorem~\ref{work90:thm:coarse} and its application\\
\addlinespace
Conjecture~4.1.7 &
Case $1''$ holds without (II). Case $2''$ fails even under (II). &
Proposition~\ref{work90:prop:uniform}, Example~\ref{work90:ex:packing}\\
\addlinespace
Conjectures 4.1.10 and 4.1.11 &
Under (II), the five conditions are equivalent with $(R_q)$ as the criterion.
Both critical measures are infinite if $(R_q)$ fails.
The printed $(O_q)$ is equivalent to $(R_q)$ for strictly increasing bases.
For repeated bases the equivalence can fail, and the moment condition
\eqref{work90:eq:equalbasemoments} restores it. &
Example~\ref{work90:ex:literal}, Theorem~\ref{work90:thm:critical},
Proposition~\ref{work90:prop:equalbasecondition}\\
\addlinespace
Remark~(4) and Question~4.1.12 &
Equality of the critical exponents alone allows counterexamples to
proportionality and finite upper comparison. Under (II) and equality, the
critical measures are proportional on every Borel subset of $K$ with
constant $1\le c_q<\infty$. &
Theorems~\ref{work90:thm:dyadic} and~\ref{work90:thm:proportional}\\
\bottomrule
\end{tabular}
\end{table}

\section*{Declarations}
\noindent\textbf{Funding.} This research received no external funding.

\smallskip
\noindent\textbf{Conflict of interest.} The authors declare that they have no conflict of interest.

\smallskip
\noindent\textbf{Use of AI tools.} The authors used AI-assisted tools for language editing and typesetting. All mathematical content, proofs, and conclusions are the authors' own.

\smallskip
\noindent\textbf{Data availability.} No external datasets were used or generated in this study.

\providecommand{\bysame}{\leavevmode\hbox to3em{\hrulefill}\thinspace}
\providecommand{\MR}{\relax\ifhmode\unskip\space\fi MR }
\providecommand{\MRhref}[2]{%
  \href{http://www.ams.org/mathscinet-getitem?mr=#1}{#2}
}
\providecommand{\href}[2]{#2}
\phantomsection

\end{document}